\documentclass[reqno, a4paper, 12pt]{amsart}
\usepackage{amsmath, amssymb, eucal, amscd, amstext, enumerate}
\usepackage{amsfonts,amsthm}
\usepackage{mathrsfs}

\usepackage[numbers,sort&compress]{natbib}
\usepackage{color,hyperref}

\theoremstyle{plain}
\newtheorem{thm}{Theorem}[section]
\newtheorem{lem}[thm]{Lemma}
\newtheorem{eg}[thm]{Example}
\newtheorem{prop}[thm]{Proposition}

\newtheorem{defn}[thm]{Definition}
\newtheorem{rem}[thm]{Remark}
\newtheorem{rem-ntn}[thm]{Remark and Notation}

\numberwithin{equation}{section}

\newcommand{\norm}[1]{\left\|#1\right\|}

\newcommand{\BR}{\mathbb{R}}

\newcommand{\BZ}{\mathbb{Z}}

\begin{document}

\title[Inverse Spectral Theory of Measure Sturm-Liouville Problems]{Inverse Spectral Theory of Measure Sturm-Liouville Problems}

\author[Min Zhao, Jiangang Qi and Xiao Chen]{ Min Zhao$^{a)}$, Jiangang Qi$^{b)}$ and Xiao Chen$^{c)}$ \\
Department of Mathematics, Shandong University, Weihai 264209, P.R. China \\
$a)$ \emph{Email}: \texttt{zhaomin215@mail.sdu.edu.cn}  \\
$b)$ \emph{Email}: \texttt{qjg816@163.com}  \\
$c)$ Author to whom correspondence should be addressed: \texttt{chenxiao@sdu.edu.cn}}


\begin{abstract}
This paper studies inverse spectral theory for Sturm-Liouville problems with finite real signed Radon measure potentials on $[0,1]$. For measures without endpoint atoms, combining the Fej\'er convergence theorem with Sobolev kernel techniques, we establish Borg-type uniqueness results: a single Dirichlet spectrum determines an even measure, whereas the Dirichlet and Neumann-Dirichlet spectra determine a general measure.
For even $L^2$ potentials, we prove uniform Lipschitz continuity of the inverse spectral mapping on sets bounded in $L^1$, without requiring an $L^2$ bound. The proof is based on an extension of the spectral mapping to measure potentials.
We also characterize the spectral sequences of even measure potentials: for any given constant $c$, a sequence $\{n^2\pi^2 + c + a_n\}_{n\ge 1}$ can be realized as a spectral sequence of a Sturm-Liouville problem with an even measure potential, if and only if it is strictly increasing and $\{a_n\}_{n\ge 1}$ is the negative partial Fourier-Stieltjes coefficient sequence of an even finite measure. The realization can be chosen to have total mass $c$, and is then unique. Its proof uses the generalized spectral shifting theorem that moves finitely many eigenvalues and yields a uniform Lipschitz bound in the $L^\infty$ norm on $L^1$-bounded sets of even $L^2$ potentials.
Furthermore, we give criteria for Fourier-Stieltjes sequences and recover their representing measures and cumulative functions via the Poisson kernel. This determines the associated spectral realization measure modulo an even $L^2$ density, while uniqueness of the realization with fixed total mass is established separately.
Finally, we discuss the generalized isospectral sets and the topological defect on spectral space. We prove the existence of a unique even measure in each isospectral set without endpoint atoms, and give two counterexamples showing that the unique even representative does not necessarily minimize the total variation norm, and that uniform convergence of eigenvalues need not imply convergence of measure potentials in total variation, even at fixed mass.

\vspace{04pt}


\end{abstract}


\maketitle

\section{Introduction}
\medskip

Inverse Sturm-Liouville spectral theory concerns two fundamental questions: which sequences can arise as spectral sequences of a differential equation problem, and how those spectral sequences uniquely determine its coefficients.
The main questions concern existence, uniqueness, stability, and reconstruction. Classical results address these questions for integrable or square-integrable potentials. Finite measure potentials provide a more general setting that also includes point interactions and singular continuous components. In this setting, the topology of the potential space and the treatment of endpoint atoms become essential parts of the inverse problem.

In this paper, we consider the Dirichlet Sturm-Liouville problem (abbreviated as SLP or S-L problem)
$$
-{\rm d}y^\bullet(x) + y(x) \mathrm{d}\mu(x) = \lambda y(x) \mathrm{d}x, \ y(0) =0=y(1),
$$
where $\mu$ belongs to the space $\mathcal{M}$ of finite real signed Radon measures on $[0, 1]$, and $y^\bullet$ denotes the generalized derivative, see Section 2 for more details. A measure is called even if it is invariant under the reflection $x \mapsto 1-x$, and the corresponding subspace is denoted by $\mathcal{M}^e$. Since endpoint atoms do not affect the Dirichlet spectrum,
we write
$$
\mathcal{M}_0 = \{\mu \in \mathcal{M} : \mu(\{0\}) = \mu(\{1\}) = 0\}, \ \mathcal{M}_0^e = \mathcal{M}_0 \cap \mathcal{M}^e.
$$
This endpoint restriction is used in the uniqueness results. For the existence problem, endpoint atoms are allowed and the total mass is given explicitly.

Compared with the direct problem, the inverse problem is considerably more difficult, and its spectral theory requires further development. One reason is that $q\in L^1[0,1]$ uniquely determines its spectral set,
but the converse is not true. It was proved in \cite{PT1987} that for a given $q_0\in L^2[0,1]$,
its Dirichlet isospectral set
\begin{equation}\label{equ-isospe-set}
\mathcal{I}(q_0):=\left\{q\in L^2[0,1]:\ \sigma(q)=\sigma(q_0)\right\}
\end{equation}
is an infinite dimensional real analytic submanifold of $L^2[0,1]$ (see \cite[p.~68]{PT1987}), and contains a unique even potential, which also minimizes the $L^2$-norm
(see \cite[Corollary~1, p.~77]{PT1987}).
Inverse spectral problems often arise in other branches of mathematics and physics
(cf. \cite{fy2001, HE2020, A1977}).

The classical results in inverse spectral theory originate from the work of Ambarzumian \cite{Ambarzumian} and Borg \cite{Borg}.
Since then, many scholars have carried out in-depth research and generalized Borg's results, employing techniques such as spectral measure method, Gelfand-Levitan integral equation, and the boundary control method (cf. \cite{marc1950, GL1951, BMK, Hostad1973, hald1978}).
The problem of recovering a potential from partial spectral data was initiated in \cite{holi1978}, where it was shown that a potential known on half of the interval can be recovered from a set of eigenvalues. For further developments, we refer the reader to \cite{lev1949, GS2000, WX2010} and the references therein.
Reconstruction from spectral functions, two spectra, or a spectrum with norming constants has been developed through several approaches, see
\cite{BB2017, GL1951, haldray1978, kre1951, lev1963, PT1987}.

\medskip

Inverse spectral theory also extends beyond integrable potentials. For S-L problems with discontinuities,
results have been obtained in \cite{hald1984, willis1985, kobay1989, kobay19892, sha2012, YY2009, FXW2012}.
Besides spectral data, the potential can also be uniquely recovered from nodal data (cf. \cite{CMX2026, m1988, wangy2016, yang2026}).
For S-L inverse problems with singular potentials in the Sobolev space $W_2^{-1}$, inverse results and reconstruction methods have been obtained in
\cite{HM2003, HM2006, fy2001, guliyev2019}.
Regarding stability, \cite{Hry2011} proved that the potential depends analytically and Lipschitz continuously on the spectral data, and \cite{SaSh2010} obtained two-sided Lipschitz continuity.
Furthermore, inverse spectral theory has been extended to non-self-adjoint problems, eigenparameter-dependent boundary conditions and generalized differential operators (cf. \cite{Ao1988, Bon2021, czheng2018, Bon2025, Bon20252, McLaughlin1986}). Our aim is to establish inverse spectral theory for S-L problems with finite real signed Radon measure potentials.

\medskip

To state the stability question, we recall the classical inverse spectral theory in $L^2$. Consider the S-L eigenvalue problem
\begin{equation}\label{pro-poten-p}
-y''+qy=\lambda y,\ y(0)=0=y(1),
\end{equation}
where $q \in L^2[0, 1]$. Let $\sigma(q)$ be the corresponding spectral set. It is known that $\sigma(q)$ belongs to the space $S$ of all strictly increasing real sequences $\sigma(q) = (\sigma_1, \sigma_2, \dots)$ of the form
\begin{equation}\label{sigman-tidlesigman}
\sigma_n = n^2\pi^2 + s + \tilde{\sigma}_n, \ n \geq 1,
\end{equation}
where $s = \int_0^1 q {\rm d}x\in \mathbb{R}$ and $\tilde{\sigma} = (\tilde{\sigma}_1, \tilde{\sigma}_2, \dots) \in \ell^2$, i.e., $\sum\limits_{i=1}^\infty \tilde{\sigma}_i^2 < \infty$ (cf. \cite[Theorem~2.4]{PT1987}).
Let
\begin{equation}\label{equ-def-E}
E=\{q\in L^2[0,1]:q(x)=q(1-x)\ a.e.\}
\end{equation} and define the spectral mapping
\begin{equation}\label{equ-def-spec-map}
T : q \in L^2[0,1] \to \sigma(q) \in S.
\end{equation}
Since the correspondence between $\sigma$ and $(s, \tilde{\sigma})$ is a one-to-one map between $S$ and an open subset of $\mathbb{R} \times \ell^2$ (cf. \cite[p.~50]{PT1987}), we shall identify $S$ with this open subset, and refer to $(s, \tilde{\sigma})$ as the standard coordinate system on $S$. Endow $S$ with the product topology of $\mathbb{R} \times \ell^2$ and define
\begin{equation}\label{equ-def-S-norm}
\| \sigma(q) - \sigma(q_0) \|_S = |s(q) - s(q_0)| + \left( \sum_{n=1}^\infty |\tilde{\sigma}_n(q) - \tilde{\sigma}_n(q_0)|^2 \right)^{1/2}.
\end{equation}
Thus the map $T$ can be written as
\begin{equation}\label{equ-spec-mapp-T}
T : q \in L^2[0,1] \to (s(q), \tilde{\sigma}(q)) \in \mathbb{R} \times \ell^2,
\end{equation}
where $s(q) = \int_0^1 q{\rm d}x$, $\tilde{\sigma}(q) =  (\tilde{\sigma}_1(q), \tilde{\sigma}_2(q), \dots)$ and $\tilde{\sigma}_n(q)=\sigma_n(q) - n^2 \pi^2 - s(q)$.

The restriction $T|_{E}$ is a real analytic isomorphism onto $S$ \cite[Theorem~6.2]{PT1987}. Therefore, for every $q_0 \in E$, there are a sufficiently small neighborhood $O(q_0)\subset E$ and a constant $L = L(q_0) > 0$ such that
$$
\| \sigma(q) - \sigma(q_0) \|_S \leq L \| q - q_0 \|_{L^2}, \ \forall\ q \in O(q_0).
$$
Consequently,
\begin{equation}
|\lambda_n(q) - \lambda_n(q_0)| \leq L \|q - q_0\|_{L^2}, \ n \geq 1, \ \forall\ q \in O(q_0),
\end{equation}
which implies that eigenvalues $\lambda_n(q)$ are Lipschitz continuous uniformly for $n \geq 1$ and locally for $q \in E$.
In fact, this property is strengthened by \cite[Theorem~2.1]{CHQ2019}, showing that for any $L^1$-bounded subset $\Omega \subset L^1[0,1]$, which is allowed to be unbounded in $L^2$, there exists a constant $C(\Omega)>0$ such that
\begin{equation}
|\lambda_n(q_1) - \lambda_n(q_2)| \leq C(\Omega) \|q_1 - q_2\|_{L^1},\ n \geq 1,\ q_1, q_2 \in \Omega.
\end{equation}
This also gives the uniform convergence of eigenvalues with respect to potentials in $L^1[0,1]$: if $q_k \to q_0$ in $L^1[0,1]$ as $k \to \infty$, then $\lambda_n(q_k) \to \lambda_n(q_0)$ as $k \to \infty$ uniformly for all $n \geq 1$.

On the other hand, the analyticity of $T^{-1}$ yields that for every $q_0\in E$ with $\sigma_0 = \sigma(q_0) \in S$, there exist a sufficiently small neighborhood $O(\sigma_0)\subset S$ and a constant $L = L(\sigma_0, O(\sigma_0)) = L(q_0, O(\sigma_0))>0$ such that
\begin{equation}\label{equ-spect-lipst}
\|q - q_0\|_{L^2} \leq L \|\sigma(q) - \sigma(q_0)\|_{S}, \ \forall\ q \in E: \sigma(q) \in O(\sigma_0).
\end{equation}
Equivalently, for every $q_0 \in E$ and a sufficiently small positive number $M:=M(q_0) > 0$, there exists $L = L(q_0, M)>0$ such that
\begin{equation}\label{equ-inverse-spec-local}
\|q - q_0\|_{L^2} \leq L \|\sigma(q) - \sigma(q_0)\|_{S}, \ \forall\ q \in E : \|\sigma(q) - \sigma(q_0)\|_{S} \leq M.
\end{equation}
This local Lipschitz continuity of the inverse mapping motivates the question whether the inverse mapping is globally Lipschitz continuous on any $L^1$-bounded set of even $L^2$ potentials, including unbounded sets in $L^2$.

\medskip

\noindent{\bf Uniqueness and uniform stability.}
We first establish the uniform local Lipschitz continuity on $L^1$-bounded sequences in $E$ (Theorem \ref{con-thm-unif-bound-unboul2}).
To prove this, we extend the spectral mapping to measure potentials, establish uniform bounds for its inverse by weak$^*$ compactness, and apply the contraction mapping principle.
Building on this local result, we then use the classical Fej\'er convergence theorem and Sobolev kernel techniques to prove that a single Dirichlet spectrum uniquely determines a measure in $\mathcal{M}_0^e$ (Theorem \ref{thm-uni}). An even extension gives uniqueness in $\mathcal{M}_0$ from the Dirichlet and Neumann-Dirichlet spectra (Theorem \ref{thm-two-spec-poten}). {\bf These are Borg-type uniqueness theorems in the framework of measure S-L problems.}

Combining Theorem \ref{thm-uni} with the properties of the spectral mapping in measure space yields the uniform Lipschitz continuity (Theorem \ref{thm-unif-bound-unboul2}): for every $L^1$-bounded set $\Omega\subset E$ (allowed to be unbounded in $L^2$), there exists a constant $L=L(\Omega)>0$ such that
$$\|q_1 - q_2\|_{L^2} \leq L \|\sigma(q_1) - \sigma(q_2)\|_{S},\ \forall\ q_1,\ q_2\in\Omega.$$
The constant is uniform on $\Omega$, whereas \eqref{equ-spect-lipst} and \eqref{equ-inverse-spec-local} are local at a given potential.
This conclusion concerns $L^2$ potentials and the $L^2$ norm.
For arbitrary measure potentials, Proposition \ref{prop:instability} shows that uniform convergence of the Dirichlet eigenvalue sequences, even with the total mass fixed, need not imply convergence in total
variation.

\medskip

\noindent{\bf Existence and spectral characterization.}
Define the set of negative partial Fourier-Stieltjes (abbreviated as F-S) coefficient sequences of even measures by
$$\mathbb{A}:=\left\{(a_n: n\geq1):a_n = -\int_0^1 \cos(2n\pi x)\mathrm{d}\upsilon_A\ \text{for some}\ \upsilon_A \in \mathcal{M}^e\right\}.$$
Let $\mathbb{A}_{\text{adm}}$ consist of those $A=(a_n:n\geq1)\in \mathbb{A}$ for which $n^2\pi^2+a_n$ is strictly increasing.
Theorem \ref{thm-exist} states that, for a given $c\in \mathbb{R}$, the sequence $\{c+ n^2\pi^2 + a_n: n \geq 1\}$ is a Dirichlet spectrum of an even measure potential in $\mathcal{M}^e$ if and only if $A \in \mathbb{A}_{\text{adm}}$. Moreover, a realization measure $\mu_A\in \mathcal{M}^e$ can be chosen with $\int_0^1 \mathrm{d}\mu_A=c$ and $\mu_A - \upsilon_A=\mu_f$ for some $f\in E$ satisfying ${\rm d}\mu_f=f{\rm d}x$. With the total mass given, this even realization is unique, as shown in Theorem \ref{thm-recove-muA}.

The existence proof combines weak$^*$ approximation by $L^2$ potentials, the $L^2$ spectral theory,
and the generalized spectral shifting theorem (Theorem \ref{thm-gene-spect-shift}). The latter allows finitely many eigenvalues to be moved to target positions and yields a uniform Lipschitz bound with respect to the $L^\infty$ norm on $L^1$-bounded sets of even $L^2$ potentials under the stated separation and lower bound conditions. This extends the classical spectral shifting result in \cite[Theorem~6.1]{PT1987}.

Theorem \ref{thm-bij} states that the map
$$
\mathcal{F}:\mu \mapsto \left( \int_0^1 \mathrm{d}\mu, \ -\int_0^1 \cos(2n\pi x)\mathrm{d}\mu(x):n \ge 1 \right)
$$
is a bijection from $\mathcal{M}^e$ onto $\mathbb{R} \times \mathbb{A}$.
This coordinate map is formed from the mass and Fourier coefficients, and it is distinct from the nonlinear map from potentials to eigenvalues.
Restricting its domain to $\mathcal{M}_0^e$ preserves injectivity but not surjectivity (Remark \ref{rem-bije-fail-m0e}).

\medskip

\noindent{\bf Fourier criteria and recovery.}
The spectral characterization leads naturally to the question of which sequences belong to $\mathbb{A}$. We give necessary and sufficient conditions for a real even sequence to be the F-S coefficients of a finite even signed measure (Theorem \ref{thm:finite-signed-measure-criterion}). A further coefficient condition detects the absence of an atom at the origin of the circle and yields the criterion for $\mathcal{M}_0^e$ (Theorem \ref{thm:M0e-criterion}). The passage from the interval to the circle is treated explicitly in Section 7, because the quotient map identifies the two endpoints.

Given the full F-S sequence, the Poisson kernel recovers the representing measure in $\mathcal{M}_0^e$ and its cumulative function (Theorem \ref{thm:reconstruction}). At a jump, the mean value cumulative function converges to the average of its left and right limits, and the right continuous version is then recovered by taking right limits (Remark \ref{rem:right-continuous}). For general even measures, endpoint masses are detected first and removed before applying the recovery formula on $\mathcal{M}_0^e$. Theorems \ref{thm-recovery-muA-diff} and \ref{thm-recove-muA} show that the
representing measure $\mu$ and the spectral realization $\mu_A$ satisfy
$$\mu_A-\mu\in\mathcal{M}_2^e,\ \mathcal{M}_2^e := \{\mu_f : {\rm d}\mu_f=f{\rm d}x,\ f \in E \},$$
i.e., $\mu_A$ and $\mu$ modulo an even $L^2$ density.
Thus, the Fourier recovery determines $[\mu_A] = [\mu]$ in the algebraic quotient $\mathcal{M}^e/\mathcal{M}_2^e$. The normalized realization itself is uniquely determined by its exact spectrum and total mass. However, the explicit Fourier procedure recovers only its equivalence class, and an explicit reconstruction formula for the normalized measure potential remains a separate open question (see problem (iv) in Section 9).

\medskip

\noindent{\bf Open questions.}
Building upon the existence result in Theorem \ref{thm-exist} and the uniqueness result in Theorem \ref{thm-uni}, Proposition \ref{cor:even-representative} shows that for any measure $\mu_0 \in \mathcal{M}_0$, its generalized isospectral set
$$\mathcal{I}(\mu_0) := \{\mu \in \mathcal{M}_0 : \sigma(\mu) = \sigma(\mu_0)\},$$
always contains a unique even representative $\mu_e \in \mathcal{M}_0^e$. However, a counterexample shows that this unique even representative does not necessarily minimize the total variation norm.
This phenomenon naturally motivates characterizing the true total variation minimizer (Problem $(i)$). In Section 9, we also explore the uniqueness conditions for a generalized separated boundary value problem involving two independent measures (Problem $(ii)$). Furthermore, since uniform convergence of eigenvalues does not imply convergence in total variation (Proposition \ref{prop:instability}), it remains to identify the appropriate topology on the spectral space to establish stability (Problem $(iii)$). Finally, constructing an explicit closed-form reconstruction formula for the normalized measure potential remains an open problem (Problem $(iv)$).

\medskip

Besides, it is worth mentioning that, classical work of P\"{o}schel and Trubowitz, \emph{Inverse Spectral Theory (1987)} \cite{PT1987},  treats inverse spectral theory geometrically, using the Hilbert-space structure of $L^2[0,1]$.
More precisely, their method is based on the fact that the isospectral set \eqref{equ-isospe-set} is an infinite-dimensional real analytic submanifold of the Hilbert space $L^2[0,1]$ (\cite[Theorem~4.1]{PT1987}).
Within this framework, they established global coordinates for each isospectral set and characterized the unique even potential as the point of minimal $L^2$-norm (\cite[Corollary~4.1]{PT1987}).
This geometric framework relies on structural properties of the Hilbert space $L^2[0,1]$, including the inner product structure and the associated notion of orthogonality, as well as the existence of a basis for the even subspace.
However, none of these structures is available in the measure space. There, the topology is the weak$^*$ topology defined in Definition \ref{def-weak-top}, rather than the strong Hilbert space topology, and the norm is the total variation norm $\|\cdot\|_{{\bf V}}$ defined in \eqref{equ-bound-var-norm}, not the $L^2$ norm.
Moreover, an orthogonal basis is no longer available.
Therefore, we adopt methods from real and functional analysis instead of the geometric approach described above.
When the potential is restricted to the $L^2$ space, the results in \cite{PT1987} are special cases of our theorems.
In fact, our Theorem \ref{thm-uni} and Theorem \ref{thm-exist} are just the generalizations of  \cite[Theorem~3.3]{PT1987} and \cite[Theorem~6.2]{PT1987}, respectively.
In particular, our stability result in Theorem \ref{thm-unif-bound-unboul2} contains and strengthens the corresponding local Lipschitz estimate in \cite{PT1987}. Namely, the Lipschitz constant of  the inverse spectral mapping in our result is uniform on $L^1$-bounded sets (not necessarily $L^2$-bounded) of potentials, whereas the constant in \cite{PT1987} is only locally valid near a given potential.

\medskip

{\bf The paper is organized as follows.} Section~\ref{sec:MSLP} introduces measures and the spectral theory for measure S-L problems used throughout the paper. Section~\ref{sec:general-spec-shift} proves the generalized spectral shifting result (Theorem \ref{thm-gene-spect-shift}). Section~\ref{sec:spec-map} develops the uniform local Lipschitz continuity of the inverse spectral mapping for spectral sequences (Theorem \ref{con-thm-unif-bound-unboul2}), and Section~\ref{sec:uniq-stab} establishes uniqueness results (Theorem \ref{thm-uni} and Theorem \ref{thm-two-spec-poten}) and global stability result (Theorem \ref{thm-unif-bound-unboul2}). Section~\ref{sec:exist} establishes the existence result (Theorem \ref{thm-exist}) and the bijective restriction of spectral mapping (Theorem \ref{thm-bij}). Section~\ref{sec:FS-coeff} provides the criteria for F-S coefficient sequences (Theorem \ref{thm:finite-signed-measure-criterion} and Theorem \ref{thm:M0e-criterion}). Section~\ref{sec:recov} derives the recovery formulas of the measure and its cumulative function (Theorem \ref{thm:reconstruction}), and explains their relation to normalized spectral realizations (Theorem \ref{thm-recove-muA}). Section~\ref{sec:oq} discusses generalized isospectral representatives, the obstruction to total variation stability, and further questions. The appendix summarizes the properties of Sobolev kernels used in the proof of Theorem \ref{thm-uni}.

\bigskip

\bigskip
\section{Measure and measure Sturm-Liouville problems}\label{sec:MSLP}
\medskip

In this section, we first recall some known results on bounded variation functions and measures, and then introduce the notion of distributional derivative and the concepts of even and odd measures. Finally, we present some properties of measure S-L problems. The reader may refer to \cite{ZWMQX2018, Rudin1971, MZ2013, ZQC2025} and the references therein.

For a real function $F: [0,1]\rightarrow \mathbb{R}$,  the {\bf total variation} of $F$ on $[0,1]$ is defined as
\begin{equation}\label{equ-bound-var-norm}
\norm F_{\bf V}=\sup \left\{\sum\limits_{i=0}\limits^{n-1}|F(x_{i+1})-F(x_{i})| :\ 0=x_{0}<\cdots<x_{n}=1,n\in\mathbb{N}\right\}.
\end{equation}
The space of {\bf normalized real-valued functions of bounded variation (NBV)} on $[0,1]$ is defined as
\begin{equation}
NBV:=\left\{F: [0,1]\rightarrow \BR :\ F(0^+)=0,\ F(x^+)=F(x),\ \forall\ x\in (0,1),\  \norm{F}_{\bf V}<\infty\right\}.
\end{equation}
Here $F(x^+):=\lim_{s\rightarrow x^+}F(s)$ is the right-limit for any $x\in [0,1)$, and the word ``normalized" means the condition $F(0^+)=0$.
Define
\begin{equation}\label{equ-meaas-spce}
\mathcal{M}:=\left\{\mu: \mu\ \text{is a finite real-valued signed Radon measure on } [0,1] \right\}.
\end{equation}
Every $F\in NBV$ induces a unique real-valued Borel measure $\mu\in\mathcal{M}$ on $[0,1]$ such that $F(x)=\mu((0,x])$ for any $x\in(0,1]$ and $F(0)=-\mu\{0\}$, and vice versa. We call $F$ {\bf the  cumulative function} of $\mu$.

Obviously, the Lebesgue measure on $[0,1]$ corresponds to $\ell(s)=s\in NBV$, i.e., ${\rm d}\ell={\rm d}s$. For convenience, the Lebesgue measure will still be written as $\ell$ when there is no risk of confusion. And every $f\in L^1[0,1]$ defines an absolutely continuous measure $\mu_f\in \mathcal{M}$ with ${\rm d}\mu_f=f{\rm d}x$, and an absolutely continuous function $F_f\in NBV$ by
\begin{equation}\label{equ-def-ac-mea}
F_{f}(x):=\mu_f((0,x])=\int_{[0,x]}f(s){\rm d}s,\ x\in[0,1].
\end{equation}
The Heaviside function at $a = 0$ is defined by
\begin{equation}\label{heaviside-0}
H_0(x)=\left\{
\begin{array}{cl}
-1, &  x=0, \\
0,  &  x\in(0,1]. \\
\end{array} \right.
\end{equation}
The corresponding measure $\Delta_0\in \mathcal{M}$ satisfies $\Delta_0(\{0\}) = 1$ and $\Delta_0((0,x]) = 0$ for all $x \in (0,1]$.
For $a\in(0,1]$, the Heaviside function is defined by
\begin{equation}\label{heaviside}
H_a(x)=\left\{
\begin{array}{cl}
0, &  x\in[0,a), \\
1,  &  x\in[a,1], \\
\end{array} \right.
\end{equation}
and the corresponding measure $\Delta_a\in \mathcal{M}$ satisfies
\begin{equation}\label{heaviside-mu}
\Delta_a((0,x])=\left\{
\begin{array}{cl}
0, &  x\in[0,a), \\
1,  &  x\in[a,1].
\end{array} \right.
\end{equation}

We now introduce the distributional derivative and discuss even and odd measures.

\begin{defn}\label{def-dens-dis}

Let $\rho$ be the derivative of a function $F \in NBV$ in the sense of distributions, denoted by $\rho=DF$. That is, for every test function $\upsilon \in C_c^\infty(0,1)$, there holds
\begin{equation}\label{equ-dis-der-def}
\langle\rho,\upsilon\rangle:=\int_{[0,1]} \upsilon\rho{\rm d}x=-\int_{[0,1]} \upsilon'(x)F(x){\rm d}x
:=-\langle F,\upsilon'\rangle.
\end{equation}
Here, $C_c^\infty$ denotes the space of infinitely differentiable functions with compact support (cf. \cite[Section~6.12]{Rudin1971}).
We also refer to $\rho$ as the derivative of the measure $\mu \in \mathcal M$ in the sense of distributions, denoted by $\rho=\mu'$, where $F(x)=\mu((0,x])$. We emphasize that $\mu'$ is merely a formal notation given by the authors, and it does not represent the classical first derivative of the measure $\mu$ in the usual sense.

\end{defn}

\begin{rem}\label{rem-ext-point-mass-endpo}
It should be noted that test functions in $C_{c}^{\infty}(0,1)$ vanish near the endpoints. Consequently, the dual space $( C_c^\infty(0,1))^*$ cannot detect the Dirac masses concentrated at $0$ or $1$.
If one wishes to retain the full interval measure in the distributional sense, one may extend $F$ to $\mathbb{R}$ by
$$
\widehat{F}(x) = \begin{cases}
F(0), & x \leq 0, \\
F(x), & 0 < x < 1, \\
F(1), & x \geq 1.
\end{cases}
$$
Then
\begin{equation}\label{eq:2.3}
D\widehat{F} = \rho \ \text{in } ( C_c^\infty(\mathbb{R}))^*,
\end{equation}
where $\rho$ is naturally regarded as a measure supported on $[0,1]$.
\end{rem}

\begin{eg}\label{eg-dens-dis}
\smallskip
\noindent
$(i)$ If $f\in L^1[0,1]$ and $F_f\in NBV$ defined as in \eqref{equ-def-ac-mea}, then
$DF_f=\mu_f'=f$ and ${\rm d}\mu_f=f{\rm d}x$.
In fact, by Fubini's theorem (cf. \cite[Theorem~1.23]{EG2015})
\begin{align*}
\langle DF_f, \upsilon \rangle &= -\int_{[0,1]} \left( \int_0^x f(s) {\rm d}s \right) \upsilon'(x) {\rm d}x
= -\int_{[0,1]} f(s) \left( \int_s^1 \upsilon'(x) {\rm d}x \right) {\rm d}s \\
&= -\int_{[0,1]} f(s) (\upsilon(1) - \upsilon(s)) {\rm d}s
= \int_{[0,1]} f(s) \upsilon(s) {\rm d}s = \langle f, \upsilon \rangle,\ \forall\ \upsilon \in C_c^\infty(0,1).
\end{align*}

\smallskip
\noindent
$(ii)$ For $a \in (0,1)$ and Heaviside function defined as in \eqref{heaviside}, we have $DH_a = \Delta_a'=\delta_a$, where $\delta_a$ is the Dirac delta function at $a$.

\smallskip
\noindent
$(iii)$ The Cantor function is continuous and monotone, and its classical derivative is zero almost everywhere. However, its distributional derivative is not zero but rather the Cantor measure. This example shows that the classical derivative cannot fully describe the variation of a $BV$ function.
\end{eg}

\begin{defn}\label{def-ref-R}
For $\mu\in\mathcal M$, define its reflection $R\mu$ (cf. \cite[Definition~6.29]{Rudin1971}) by
\begin{equation}\label{equ-def-ref-mu}
\int_{[0,1]} v(x){\rm d}(R\mu)(x)
:=\int_{[0,1]} v(1-x){\rm d}\mu(x),\ \forall\ v\in C[0,1].
\end{equation}
We call $\mu$ \textbf{even} with respect to $1/2$ if $R\mu=\mu$,
and \textbf{odd} if $R\mu=-\mu$.
Equivalently, $\mu$ is odd if
\begin{equation}\label{equ-def-odd}
\langle \mu,v(x)\rangle:=\int_{[0,1]} v(x){\rm d}\mu=-\int_{[0,1]} v(1-x) {\rm d}\mu:=
-\langle \mu,v(1-x)\rangle,\ \forall\ v\in C[0,1].
\end{equation}

\end{defn}

\begin{lem}\label{lem-even-odd-F-mu-rho}
For the distributional derivative $\rho=\mu'=DF$, we have $R(DF)=-D(RF)$ (cf. \cite[p.~156 (1)]{Rudin1971}), and $R\mu=-D(RF)$. Consequently, if $F$ is odd, then both $\rho$ and $\mu$ are even, and if $F$ is even, then both $\rho$ and $\mu$ are odd. Here, $F$ and $\mu$ are understood as their extensions to $\mathbb{R}$ to detect possible endpoint masses.
\end{lem}
\begin{proof}
We extend $F$ to $\mathbb{R}$ by $\widehat{F}$ as defined in Remark \ref{rem-ext-point-mass-endpo}, and extend the measure $\mu$ to $\mathbb{R}$ by $\widehat{\mu}$ with support in $[0,1]$.
For any $v \in C_c^\infty(\mathbb{R})$, since $R(Dv) = -D(Rv)$, we have
$$
\begin{aligned}
\langle R(D\widehat{F}), v \rangle &= \langle D\widehat{F}, Rv \rangle = -\langle \widehat{F}, D(Rv) \rangle \\
&= \langle \widehat{F}, R(Dv) \rangle = \langle R\widehat{F}, Dv \rangle = -\langle D(R\widehat{F}), v \rangle.
\end{aligned}
$$
Thus,
$
R(D\widehat{F}) = -D(R\widehat{F})
$
holds on $\mathbb{R}$.

By \eqref{equ-def-ref-mu} and integration by parts, it holds that
$$
\langle R\widehat{\mu}, v \rangle = \int_{\mathbb{R}} v(1-x) \,\mathrm{d}\widehat{\mu}(x) = \int_{\mathbb{R}} \widehat{F}(x) v'(1-x) \,\mathrm{d}x.
$$
On the other hand, by the definition of the distributional derivative \eqref{equ-dis-der-def}  and making the change of variable $y=1-x$, we obtain
$$
\langle -D(R\widehat{F}), v \rangle=
\int_{\mathbb{R}} (R\widehat{F})(x) v'(x) \,\mathrm{d}x = \int_{\mathbb{R}} \widehat{F}(1-x) v'(x) \,\mathrm{d}x = \int_{\mathbb{R}} \widehat{F}(y) v'(1-y) \,\mathrm{d}y.
$$
Therefore,
$
\langle R\widehat{\mu},v\rangle
= \langle -D(R\widehat{F}),v\rangle,
$
and hence $R\widehat{\mu}=-D(R\widehat{F})$.

Consequently, if $F$ is odd, then $R\widehat{F}(x) = \widehat{F}(1-x) = -\widehat{F}(x)$. By $R\widehat{\mu} = -D(R\widehat{F})$ and \eqref{equ-dis-der-def}, we have
$$
\langle R\widehat{\mu}, v \rangle = \langle -D(R\widehat{F}), v \rangle = \int_{\mathbb{R}} \widehat{F}(1-x) v'(x) \,\mathrm{d}x = -\int_{\mathbb{R}} \widehat{F}(x) v'(x) \,\mathrm{d}x
=\langle \widehat{\mu}, v \rangle.
$$
Therefore, $R\widehat{\mu} = \widehat{\mu}$, i.e., $\mu$ is even. $\rho = D F$ is also even because $D$ and $R$ commute up to a sign.
The case for even $F$ is completely analogous.
\end{proof}

The Riesz representation theorem tells us that $(\mathcal{M}, \norm{\cdot}_{\bf V})$ is isometrically isomorphic to the dual space $(C[0,1], \norm{\cdot}_\infty)^*$.
In fact, for every $\mu\in\mathcal{M}$, we can define a bounded linear functional on $C[0,1]$ by the Riemann-Stieltjes integral
$$\mu^*(u):=\int_{[0,1]} u(x)\,{\rm d}\mu(x),\ \forall\ u\in C[0,1],$$
which induces the weak$^*$ ($w^*$) topology on $\mathcal{M}$.

\begin{defn}\cite[Definition~2.2]{MZ2013}\label{def-weak-top}
Let $\{\mu_k\}_{k \in \mathbb{N}}$, $\mu_0 \in \mathcal{M}$. Then $\mu_k$ is said to converge weakly$^{*}$ to $\mu_0$, denoted as $\mu_k \xrightarrow{w^*} \mu_0$ in $(\mathcal{M}, w^*)$, if
$$
\lim_{k \to \infty} \int_{[0,1]} f(t)\,\mathrm{d}\mu_k(t) = \int_{[0,1]} f(t)\,\mathrm{d}\mu_0(t), \ \forall\ f \in C[0,1],
$$
where $C[0,1]$ denotes the space of all continuous functions on $[0,1]$.
\end{defn}

\begin{rem}\label{rem-l1-dense-meau}\cite[Remark~2.2]{ZQC2025}
$L^1[0,1]$ is dense in $(\mathcal{M}, w^*)$, that is, for any $\mu \in \mathcal{M}$, there exists $\{f_k\}_{k\in\BZ^+}$ such that $\mu_{f_k} \xrightarrow{w^*} \mu$.
\end{rem}

Based on Banach-Alaoglu Theorem\ \cite[Theorem~IV.21]{RS1978}, we have the following lemma.
\begin{lem}\label{lem-bana-alo}
A subset $V \subset (\mathcal{M},\ w^*)$ is relatively sequentially compact, that is every sequence has a weak$^*$ convergent subsequence, if and only if $V$ is norm-bounded.
\end{lem}

The corresponding Cauchy problem of measure differential equation (abbreviated as MDE) is defined as
\begin{equation}\label{eqn:mde}
\left\{\aligned
&-{\rm d}y^{\bullet}(x)+y(x)\,{\rm d}\mu(x)=0,\ x\in [0,1],\\
&(y(0),y^{\bullet}(0))=(y_0, z_0):=u_0\in\mathbb{R}^2.
\endaligned\right.
\end{equation}
The solution $y(x):=y(x,u_0,\mu)\in C[0,1]$ and its generalized derivative $y^{\bullet}(x):=y^{\bullet}(x,u_0,\mu)$ are defined by the following integral system:
\begin{equation}\label{eqn:solution-mde}
\left\{\aligned
&y(x)=y_0+\int_{[0,x]} y^\bullet(t)\,{\rm d}t,\ x\in [0,1],\\
&y^\bullet(x)=\left\{\aligned
& z_0,\ x=0,\\
& z_0+\int_{[0,x]} y(t)\,{\rm d}\mu(t),\ x\in(0,1].
\endaligned\right.
\endaligned\right.
\end{equation}
Here the first integral is Lebesgue integral, and the second one is Lebesgue-Stieltjes integral. For any $(y_0, z_0)\in\BR^2$, there exists a unique solution $y$ of the initial value problem \eqref{eqn:mde}. The derivative $y^\bullet$ is a function of bounded variation on $[0,1]$, while $y$ is actually absolutely continuous.
Moreover, the derivative $y^\bullet$ is just the classical right-derivative $y'_+(x)$ on $(0,1)$, and $y^\bullet=y'$ a.e. on $[0,1]$. For more details, refer to \cite[Definition~3.1-Corollary~3.4]{MZ2013}. For the convenience of the reader, we list some properties of solutions of the linear second order MDE \eqref{eqn:mde}.

\begin{lem}\label{lem-pro-sul-mde}
For \eqref{eqn:mde}, we have the following properties:

\smallskip
\noindent
$(i)$ If $y(x)$ is a non-trivial solution of \eqref{eqn:mde} and $y(x_0) = 0$, $x_0 \in [0,1)$, then $y^{\prime}(x_0)$ exists and $y^{\prime}(x_0) \neq 0$. This implies that every zero of a non-trivial solution is simple (see \cite[Definition~3.1]{MZ2013});

\smallskip
\noindent
$(ii)$ Let $y_1(x)=y_1(x,u_1,\mu)$ and $y_2(x)=y_2(x,u_2,\mu)$, where $u_1\neq u_2,\ u_1,\ u_2\in \mathbb{R}^2$, and the Wronskian of $y_1, y_2$ is defined as
\begin{equation}
W(x) := [y_1, y_2] = y_1(x)y^{\bullet}_2(x) - y_2(x)y^{\bullet}_1(x),\ x \in [0,1].
\end{equation}
Then $W(x)$ is continuously differentiable and $W^{\prime}(x) \equiv 0$ on $[0,1)$ (see \cite[Lemma~3.5]{MZ2013});

\smallskip
\noindent
$(iii)$ If $\{\mu_k\}_{k\in \mathbb{N}} \subset \mathcal{M}$ and $\mu_k \xrightarrow{w^*} \mu_0$, then $y(x,u_0,\mu_k)$ converges uniformly to $y(x,u_0,\mu_0)$ on $[0,1]$ and
$$
y^{\bullet}(1,u_0,\mu_k) \to y^{\bullet}(1,u_0,\mu_0),\ k\to \infty
$$
(see \ \cite[Theorem~1.1]{MZ2013}).

\end{lem}

Consider an eigenvalue problem of MDE with the given measure $\mu \in \mathcal{M}$
\begin{equation}\label{equ-mde-eigenva}
\left\{
\begin{array}{ll}
- \mathrm{d}y^{\bullet}(x) + y(x)\,\mathrm{d}\mu(x) = \lambda y\,\mathrm{d}x, & x \in [0,1], \\
y(0) = 0 = y(1),
\end{array}
\right.
\end{equation}
where $\lambda$ is the spectral parameter. Let $\lambda_n(\mu)$ be the $n$-th eigenvalue of \eqref{equ-mde-eigenva}. The following lemma shows the properties of  eigenvalues and solutions for \eqref{equ-mde-eigenva}.

\begin{lem}\label{lem-mde-eigen-pro}

\smallskip
\noindent
$(i)$ There exist countably many eigenvalues of \eqref{equ-mde-eigenva}, which are simple and isolated. Moreover,
$$
-\infty < \lambda_1(\mu) < \dots < \lambda_n(\mu) \to \infty,\ n \to \infty
$$
(see \ \cite[Theorem~A.6]{ZQC2025}).

\smallskip
\noindent
$(ii)$ If $\mu_k \in \mathcal{M},\ k\in \mathbb{N}$ and $\mu_k \xrightarrow{w^*} \mu_0$, then
$$
\lambda_n(\mu_k) \to \lambda_n(\mu_0), \ n \geq 1, \ k \to \infty.
$$
(see \cite[Theorem~1.3]{MZ2013}).

\smallskip
\noindent
$(iii)$
If $q_n\in L^1[0,1]$ and $\mu_{q_n} \xrightarrow{w^*} \mu_0$, then $y(x,u_0,\mu_{q_n}-\lambda \ell)$ and $y^{\bullet}(1,u_0,\mu_{q_n}-\lambda \ell)$ respectively converge uniformly to $y(x,u_0,\mu_0-\lambda \ell)$ and $y^{\bullet}(1,u_0,\mu_0-\lambda \ell)$ with respect to $\lambda$ on any compact subset $K$ of $\Omega$, as $n$ tends to $+\infty$, where $\Omega\subset \mathbb{C}$ is any bounded domain (see \cite[Theorem~A.3]{ZQC2025}).

\smallskip
\noindent
$(iv)$ As a function of $\lambda$, $y(x,u_0,\mu-\lambda \ell)$ is analytic.
\end{lem}

\begin{proof}
Since the limit of a uniformly convergent sequence of analytic functions on a bounded domain is also analytic, we can easily obtain $(iv)$ by Remark \ref{rem-l1-dense-meau} and $(iii)$.
\end{proof}

We shall use the following asymptotic formulas for the eigenvalues and normalized eigenfunctions.

\begin{lem}\label{lem-asym-eigenpair}
For \eqref{equ-mde-eigenva}, the $n$-th eigenvalue $\lambda_n(\mu)$  has the following asymptotic formula
$$\lambda_{n}(\mu)=n^{2}\pi^{2}+\int_{[0,1]}[1-\cos(2n\pi x)]{\rm d}\mu(x)+O\left(\frac{1}{n}\right),\ n\to \infty,$$
where  $\left|O\left(\frac{1}{n}\right)\right|\leq\frac{M}{n},\ M=M(\|\mu\|_{\bf V})$ (cf. \cite[Proposition~1]{SS2001}).
And the normalized eigenfunction $\phi_{n}(x,\mu)$ satisfies
\begin{equation}\label{equ-prop-unm-boun}
\phi_n(x,\mu) = \sqrt{2}\sin(n\pi x) + O\left(\frac{1}{n}\right),\
\left|O\left(\frac{1}{n}\right)\right|\leq \frac{M(\|\mu\|_{\bf V})}{n},
\end{equation}
(cf. \cite[Theorem~3.14]{SS2003}).

For problem \eqref{pro-poten-p}, the normalized eigenfunction $\phi_{n}(x,q)$ has the following asymptotic estimates
\begin{equation}\label{equ-prop-unm-boun-L2}
 \phi_{n}(x,q)=\sqrt{2}\sin n\pi x+O\left(\frac{1}{n}\right),\ \left|O\left(\frac{1}{n}\right)\right|\leq\frac{M(\|q\|_{L^2})}{n},
\end{equation}
(cf. \cite[Theorem~2.4]{PT1987}).
\end{lem}

\bigskip

\bigskip
\section{The generalized spectral shifting Theorem}\label{sec:general-spec-shift}
\medskip

In this section, we generalize the spectral shifting result  \cite[Theorem~6.1]{PT1987} to Theorem \ref{thm-gene-spect-shift}, which will be used to prove the existence result in Section 6. We first prepare some preliminary knowledge.

{\bf Notation}: when there is no risk of confusion, we simply denote $\lambda_n(\mu_f)$ by $\lambda_n(f)$, where $\mu_f$ is defined as in \eqref{equ-def-ac-mea}.

\begin{lem}\label{lem-bound-bel-above}
Consider S-L problem \eqref{pro-poten-p},
where $q\in\Omega\subset L^{1}[0,1]$, and  $\Omega$ is bounded in $L^{1}[0,1]$. Then the following statements hold:

\smallskip
\noindent
$(i)$ there exists $M=M(\Omega)$  such that
\begin{equation}
|\lambda_{n}(q)-n^{2}\pi^{2}|\leq M,\ \forall\ n\geq 1,\ \forall\ q\in\Omega;
\end{equation}

\smallskip
\noindent
$(ii)$ there exists $\varepsilon_{0}>0$  such that
$$\lambda_{n+1}(q)-\lambda_{n}(q)\geq\varepsilon_{0},\ \forall\ n\geq 1,\ \forall\ q\in \Omega.$$
\end{lem}
\begin{proof}
Let $\lambda_n(\alpha)$ be the $n$-th eigenvalue of the problem
$$-y''+\alpha qy=\lambda y,\ y(0)=0=y(1),$$
and $\phi_{n,\alpha}$ be the corresponding eigenfunction. According to \cite[Proposition~3.5]{CHQ2019}, there exists $C=C(\Omega)$ such that $\| \phi_{n,\alpha} \|_{\infty}\leq C$. According to  the derivative formula for eigenvalues with respect to the potential \cite[Theorem~3.6.1]{Zettl2005}, there holds
$$\lambda'_n(\alpha)=\int_0^1 |\phi_{n,\alpha}|^2 q{\rm d}x,$$
and hence
$$|\lambda_{n}(q)-n^{2}\pi^{2}|=|\lambda_{n}(1)-\lambda_{n}(0)|\leq \max_{\alpha\in[0,1]}|\lambda'_n(\alpha)| \leq C^2\int_0^1 |q|{\rm d}x:=M,\ \forall\ n\geq 1,\ \forall\ q\in\Omega.$$

For the proof of $(ii)$, note that for sufficiently large $N>0$, it follows from $(i)$ that $\lambda_{n+1}(q)-\lambda_{n}(q)\geq 1$ for all $n>N$ and $q\in\Omega$. Thus, if the conclusion $(ii)$ does not hold,  then there exist a fixed $1\leq n_0\leq N$ and $\{q_{k}\}_{k\geq 1}\subset\Omega$ such that
\begin{equation}\label{equ-boun-below-lamdn01-lamdan0}
\lambda_{n_0+1}(q_{k})-\lambda_{n_0}(q_{k})\to 0,\ k\to\infty.
\end{equation}
Since $\Omega$  is bounded in $L^{1}[0,1]$, it follows from Lemma \ref{lem-bana-alo}  that there exists a subsequence of $\{q_{k}\}_{k\geq 1}$ such that $\mu_{q_k}$ converges weakly$^*$ to $\mu_{0}\in\mathcal{M}$ as $k\to\infty$. For convenience, we denote the subsequence again by $\{q_{k}\}_{k\geq 1}$. Hence, by Lemma \ref{lem-mde-eigen-pro} $(ii)$, there holds  $\lambda_{n}(\mu_{0})=\lim\limits_{k\to\infty}\lambda_{n}(\mu_{q_k})$ for $n\geq 1$.  Then \eqref{equ-boun-below-lamdn01-lamdan0} means that $\lambda_{n_0+1}(\mu_{0})=\lambda_{n_0}(\mu_{0})$, which contradicts the simplicity of eigenvalues in Lemma \ref{lem-mde-eigen-pro} $(i)$.
\end{proof}

In the following, to generalize the spectral shifting Theorem, we firstly give some notations.
Let $\mu\in\mathcal{M}$. Denote by $\varphi(x,\lambda,\mu)$ and $\phi(x,\lambda,\mu)$ the
solutions of the equation in \eqref{equ-mde-eigenva} with initial conditions
$$
\varphi(0,\lambda,\mu)=1,\ \varphi^{\bullet}(0,\lambda,\mu)=0\ \text{and}\  \phi(0,\lambda,\mu)=0,\ \phi^{\bullet}(0,\lambda,\mu)=1,
$$
respectively. For fixed $n\geq 1$, set
\begin{equation}\label{equ-w-def-uni}
\begin{cases}
w(x,\lambda,\mu)=\varphi(x,\lambda,\mu)+C(\lambda,\mu)\phi(x,\lambda,\mu),\\
C(\lambda,\mu)=
\frac{\varphi(1,\lambda_{n}(\mu),\mu)-\varphi(1,\lambda,\mu)}{\phi(1,\lambda,\mu)}.
\end{cases}
\end{equation}
It is known that for $\lambda\neq\lambda_n(\mu)$, $w(x,\lambda,\mu)$ is the unique solution of the equation in \eqref{equ-mde-eigenva} satisfying the boundary conditions
\begin{equation}\label{equ-w-bound-qun}
w(0,\lambda,\mu)=1, \quad w(1,\lambda,\mu)=\varphi(1,\lambda_{n}(\mu),\mu).
\end{equation}
For $\lambda=\lambda_n(\mu)$, the boundary value problem no longer has a unique solution, since any multiple of the corresponding eigenfunction can be added to a given solution. To select a unique representative, we define $w(x,\lambda_n(\mu),\mu)$ as the limit of $w(x,\lambda,\mu)$ as $\lambda \to \lambda_n(\mu)$ from $\lambda\neq\lambda_n(\mu)$.
As a function of $\lambda$, from Lemma \ref{lem-mde-eigen-pro} $(iv)$, we can see that $w$ is analytic on the interval $(\lambda_{n-1}(\mu),\lambda_{n+1}(\mu))$ with a removable singularity at $\lambda=\lambda_{n}(\mu)$. According to l'Hospital's rule and the analytic property of $\varphi$ and $\phi$, there holds
\begin{equation}
C(\lambda_{n}(\mu), \mu)=-\frac{\frac{\partial\varphi}{\partial\lambda}(1,\lambda_{n}(\mu),\mu)}{\frac{\partial\phi}{\partial\lambda}(1,\lambda_{n}(\mu),\mu)}.
\end{equation}
Furthermore, write
\begin{equation}\label{equ-h-def-uni}
h(x,\mu)=\phi(x,\lambda_{n}(\mu),\mu),
\end{equation}
which is the eigenfunction associated with the eigenvalue $\lambda_{n}(\mu)$.

The following lemma generalizes \cite[Lemma~6.1]{PT1987} to MDEs. While the overall structure of the proof is similar to that of \cite[Lemma~6.1]{PT1987}, some properties of solutions to the MDE differ from those of the classical S-L equations studied in \cite{PT1987},  which leads to certain differences in the proof. Therefore, for the completeness and rigorousness of our paper, as well as the convenience for readers, we will provide a self-contained and explicit proof.

\begin{lem}\label{lem-R-posi}
For any $\mu\in\mathcal{M}$, the function
\begin{equation}\label{equ-R-def-uni}
R(x,\lambda,\mu)=[w,h]=wh^{\bullet}-w^{\bullet}h
\end{equation}
is strictly positive on $[0,1]\times(\lambda_{n-1}(\mu),\lambda_{n+1}(\mu))$, where $\lambda_0(\mu) := -\infty$.
\end{lem}
\begin{proof}
Since  $w$ and $h$ are respectively the solutions of the equation
$$-{\rm d}y^{\bullet}(x)+y(x){\rm d}\mu(x)=\xi y(x){\rm d}x,\ x\in[0,1]$$
with $\xi=\lambda$ and $\xi=\lambda_{n}(\mu)$, it holds that
$$\int_{[0,x]}[w{\rm d}h^{\bullet}-h{\rm d}w^{\bullet}]=(\lambda-\lambda_{n}(\mu))\int_{[0,x]}wh{\rm d}x.$$
By the definition \eqref{eqn:solution-mde} of solutions of MDEs, both $w$ and $h$  are absolutely continuous, while both $w^{\bullet}$ and $h^{\bullet}$ are functions of bounded variation, then it holds that
$$\int_{[0,x]}[w{\rm d}h^{\bullet}-h{\rm d}w^{\bullet}]=[wh^{\bullet}-hw^{\bullet}]{\Big |}_{0}^{x }=R(x,\lambda,\mu)-R(0,\lambda,\mu),$$
which means that $R(x,\lambda,\mu)$  is differentiable with respect to $x$ and
\begin{equation}\label{equ-R-der}
R'(x,\lambda,\mu)=(\lambda-\lambda_{n}(\mu))w(x,\lambda,\mu)h(x,\mu).
\end{equation}
Hence $R$ is continuously differentiable on $[0,1]\times(\lambda_{n-1}(\mu),\lambda_{n+1}(\mu))$.

Suppose the conclusion does not hold. We may assume that $R$ has a root in $ [0,1]\times[\lambda_{n}(\mu),\lambda_{n+1}(\mu))$. The case of a root in $[0,1]\times(\lambda_{n-1}(\mu),\lambda_{n}(\mu)]$ is handled analogously. For the sake of simplicity, we denote  $\varphi(x,\lambda,\mu)$ and $\phi(x,\lambda,\mu)$ by $\varphi(x,\lambda)$ and $\phi(x,\lambda)$,  respectively, and write
$$\lambda_{n}=\lambda_{n}(\mu),\ w(x,\lambda)=w(x,\lambda,\mu),\  R(x,\lambda)=R (x,\lambda,\mu).$$
Consider the set
$$\Lambda=\{\gamma\in[\lambda_{n},\lambda_{n+1}):\ R>0,\ (x,\lambda)\in[0,1]\times[ \lambda_{n},\gamma]\}.$$
Clearly, $\Lambda\neq\emptyset$. In fact, due to
$$R(x,\lambda_{n})=[\varphi,\phi]\Big{|}_{\lambda=\lambda_{n}}\equiv 1,\ x\in [0,1],$$
there holds $\lambda_{n}\in\Lambda$. Since we have assumed that $R$ has a root in $[0,1]\times[\lambda_{n},\lambda_{n+1})$, the supremum $\overline{\lambda}=\sup\Lambda$ satisfies $\lambda_{n}<\overline{\lambda}<\lambda_{n+1}$.

Now consider the function
$$\overline{R}(x):=R(x,\overline{\lambda}),\ x\in[0,1].$$
Since $\overline{\lambda}=\sup\Lambda$, we know that $\overline{R}(x)$ is non-negative on $[0,1]$. And we claim that there exists $\overline{x}\in[0,1]$ such that $\overline{R}(\overline{x})=0$.
Suppose on the contrary that $\overline{R}(x) > 0$ for all $x \in [0,1]$. Since $\overline{R}$ is continuous on $[0,1]$, there exists a sufficiently small $\delta > 0$ such that $\overline{R}(x) \ge \delta$. By the joint continuity of $R$ in $(x,\lambda)$, there exists a sufficiently small $\epsilon > 0$ such that $R(x, \lambda) > 0$ in $ [0,1] \times [\overline{\lambda}, \overline{\lambda} + \epsilon]$, which contradicts the fact that $\overline{\lambda}$ is the supremum of $\Lambda$.
Moreover, by \eqref{equ-w-bound-qun}, $h(0)=h(1)=0$, $W[\varphi,\phi]\equiv 1$, and Lemma \ref{lem-pro-sul-mde} $(ii)$, we have $$\overline{R}(0)=\varphi(0,\overline{\lambda})h^{\bullet}(0)=1,\ \overline{R}(1)=\varphi(1,\lambda_n(\mu))h^{\bullet}(1)=1.$$
Therefore, $\overline{x}$ must lie in the interior of $[0,1]$, i.e., $\overline{x}\in(0,1)$. Hence, $\overline{R}$ has a local minimum at the interior point $\overline{x}$. By \eqref{equ-R-der}, we have
$$0=\overline{R}'(\overline{x})
=(\overline{\lambda}-\lambda_{n})\overline{w}(\overline{x })h(\overline{x}),$$
where $\overline{w}(x)=w(x,\overline{\lambda})$. Since $\overline{\lambda}\neq\lambda_{n}$,
we have $\overline{w}(\overline{x})h(\overline{x})=0$.  Furthermore, $\overline{R}(\overline{x})=0$ implies
\begin{equation}
\overline{w}(\overline{x})h^{\bullet}(\overline{x})=w^{\bullet}(\overline{x})h( \overline{x}).
\end{equation}
Since the roots of $\overline{w}(x)$ and $h(x)$ are simple, and their derivatives at the roots exist and are nonzero by Lemma \ref{lem-pro-sul-mde} $(i)$, then both $\overline{w}(\overline{x})$ and $h(\overline{x})$ are $0$. By Taylor's formula, we have
$$\overline{w}(x)=(x-\overline{x})r(x),\ h(x)=(x-\overline{x})s(x),$$
where $r$ and $s$ are continuous functions that are nonzero in a neighborhood of $\overline{x}$. Since $\overline{w}'(\overline{x})h'(\overline{x})\neq 0$, we must have that both $r(x)$ and $s(x)$ do not change sign in the neighborhood of $\overline{x}$. Hence
$$\overline{R}'(x)=(\overline{\lambda}-\lambda_{n})\overline{w}(x)h(x)
=(\overline{\lambda}-\lambda_{n})(x-\overline{x})^{2}s(x)r(x)$$
does not change its sign in a punctured neighborhood of $\overline{x}$, which  contradicts the fact that $\overline{x}$ is a local minimum point of $\overline{R}$.
\end{proof}

\begin{lem}\label{lem-wh-above-R-below}
Let $\Omega$ be a bounded subset in $L^{1}[0,1]$, $w,\ h$ and $R$ be defined as \eqref{equ-w-def-uni}, \eqref{equ-h-def-uni} and \eqref{equ-R-def-uni}, respectively, with $\mu\in\mathcal{M}$ replaced by $q\in\Omega$. Set sufficiently small $\varepsilon_{1}>0$, then for any $ q\in\Omega$, any fixed $n\geq 1$ and any $\lambda\in[\lambda_{n-1}(q)+\varepsilon_{1},\lambda_{n+1}(q)-\varepsilon_{1}]$, where $\lambda_0(q):=-M$ and $M>0$ is sufficiently large, the following statements hold:

\smallskip
\noindent
$(i)$  there exists $C_{1}=C_{1}(\Omega,\varepsilon_{1},n,M)<\infty$ such that
\begin{equation}
\|w\|_{\infty},\ \|w'\|_{\infty},\ \|h\|_{\infty},\ \|h'\|_{\infty}\leq C_{1};
\end{equation}

\smallskip
\noindent
$(ii)$ there exists $C_{2}=C_{2}(\Omega,\varepsilon_{1},n,M)>0$ such that
\begin{equation}\label{equ-R-bound-posi}
R(x,\lambda,q)\geq C_{2},\ x\in[0,1].
\end{equation}
\end{lem}
\begin{proof}
Based on the boundedness of $\Omega$, $\lambda_{n-1}(q)$ and $\lambda_{n+1}(q)$ are bounded for $q\in\Omega$ by Lemma \ref{lem-bound-bel-above} $(i)$, and hence, $\varphi(x,\lambda,q),\ \phi(x,\lambda,q)$ and $\varphi'(x,\lambda,q),\ \phi'(x,\lambda,q)$ are uniformly bounded on $[0,1]\times[\lambda_{n-1}(q)+\varepsilon_{1},\lambda_{n+1}(q)-\varepsilon_{1}] $ with respect to $q\in\Omega$.

In the following, we prove that $C(\lambda,q)$ is uniformly bounded with respect to $q$ on $[\lambda_{n-1}(q)+\varepsilon_{1},\lambda_{n+1}(q)-\varepsilon_{1}]$, where $C(\lambda,q)$ is defined as in \eqref{equ-w-def-uni}.
First, we prove the uniform boundedness of $C(\lambda_n(q),q)$ with respect to $q$, that is,  $\left|\frac{\partial\phi}{\partial\lambda}(1,\lambda_{n}(q),q)\right|$ has a uniformly positive lower bound with respect to $q$. For otherwise, there exists $q_{k}\in\Omega$ such that
$$\left|\frac{\partial\phi}{\partial\lambda}(1,\lambda_{n}(q_{k}),q_{k})\right|\to 0,\ k\to\infty.$$
By Lemma \ref{lem-bana-alo}, without loss of generality, we may assume that $\mu_{q_{k}}\overset{w^{*}}{\longrightarrow}\mu_{0}$.
And Lemma \ref{lem-mde-eigen-pro} $(ii)$ gives that $\lambda_{n}(q_{k})\to \lambda_{n}(\mu_{0})$ as $ k\to\infty$.
Then by Lemma \ref{lem-mde-eigen-pro} $(iii)$ and $(iv)$,
we have $\frac{\partial\phi}{\partial\lambda}(1,\lambda_{n}(\mu_{0}),\mu_{0})=0$, which contradicts the simplicity of the eigenvalue stated in Lemma \ref{lem-mde-eigen-pro} $(i)$.

By Lemma \ref{lem-bound-bel-above} $(ii)$, there exist $\varepsilon_2,\ \varepsilon_3>0$ such that for all $n \ge 2$ and $q \in \Omega$,
$$\lambda_{n+1}(q)-\lambda_{n}(q)\geq\varepsilon_{2},\ \lambda_{n}(q)-\lambda_{n-1}(q)\geq\varepsilon_{3}.$$
For $n = 1$, since $\lambda_1(q)$ is uniformly bounded below on $\Omega$ by Lemma \ref{lem-bound-bel-above} $(i)$, we can choose $M > 0$ sufficiently large such that $\lambda_1(q) - \lambda_0(q) \ge \varepsilon_3$ for all $q \in \Omega$.
Set $\varepsilon=\min\{\varepsilon_1,\ \varepsilon_2,\ \varepsilon_3\}$.
Next, we prove the uniform boundedness of $C(\lambda,q)$ with respect to $q$ on $[\lambda_{n}(q)-\varepsilon,\lambda_{n}(q)+\varepsilon]$. For each $q$, there exists $\xi_q\in [\lambda_{n}(q)-\varepsilon,\lambda_{n}(q)+\varepsilon] \setminus \{\lambda_{n}(q)\}$ such that
$$C(\lambda,q)=\frac{\varphi(1,\lambda_{n}(q),q)-\varphi(1,\lambda,q)}{\phi(1,\lambda,q)}
=-\frac{ \frac{\partial\varphi}{\partial\lambda}(1,\xi_q,q) }{ \frac{\partial\phi}{\partial\lambda}(1,\xi_q,q) }.$$
Since $\left|\frac{\partial\phi}{\partial\lambda}(1,\xi_q,q)\right|$ is uniformly continuous with respect to $q$ on $[\lambda_{n}(q)-\varepsilon,\lambda_{n}(q)+\varepsilon]$, there exists a sufficiently small $0<\delta\leq \varepsilon$ such that $\left|\frac{\partial\phi}{\partial\lambda}(1,\xi_q,q)\right|$ has a uniformly positive lower bound with respect to $q$ on $[\lambda_{n}(q)-\delta,\lambda_{n}(q)+\delta]$. Therefore, $C(\lambda,q)$ is uniformly bounded with respect to $q$ on $[\lambda_{n}(q)-\delta,\lambda_{n}(q)+\delta]$.

Finally, we prove the uniform boundedness of $C(\lambda,q)$ with respect to $q$ on the remaining interval
$[\lambda_{n-1}(q)+\varepsilon_{1},\lambda_{n+1}(q)-\varepsilon_{1}] \setminus (\lambda_{n}(q)-\delta,\lambda_{n}(q)+\delta)$, that is, $|\phi(1,\lambda,q)|$ has a uniformly positive lower bound. If this does not hold, then there exist $q_k\in\Omega$ and
$\lambda_k\in [\lambda_{n-1}(q_k)+\varepsilon_{1},\lambda_{n+1}(q_k)-\varepsilon_{1}] \setminus (\lambda_{n}(q_k)-\delta,\lambda_{n}(q_k)+\delta)$ such that
$|\phi(1,\lambda_k,q_k)|\rightarrow 0$ as $k\to\infty$. By Lemma \ref{lem-bana-alo}, we may assume that $q_{k}\overset{w^{*}}{\longrightarrow}q_{0}$ and $\lambda_k \to \lambda_0$. Then again by Lemma \ref{lem-pro-sul-mde} $(iii)$ and Lemma \ref{lem-mde-eigen-pro} $(ii)$, we have $\phi(1,\lambda_0,q_0)=0$.
Since $\lambda_0\in (\lambda_{n-1}(q_0),\lambda_{n+1}(q_0)) \setminus \{\lambda_{n}(q_0)\}$, this interval contains no eigenvalue of $q_0$, contradicting $\phi(1,\lambda_0,q_0)=0$.

For the proof of  $(ii)$, suppose on the contrary that \eqref{equ-R-bound-posi} does not hold, that is, there exists $q_{k}\in\Omega$, $\lambda_k \in [\lambda_{n-1}(q_k) + \varepsilon_1, \lambda_{n+1}(q_k) - \varepsilon_1]$ and $x_{k}\in[0,1]$ such that
\begin{equation}\label{equ-Rn-0}
R(x_{k},\lambda_k,q_{k})\to 0,\ k\to\infty.
\end{equation}
It follows from Lemma \ref{lem-bana-alo} that there exists a subsequence of $\{q_{k}\}_{k\geq 1}$, denoted by $\{q_{k}\}_{k\geq 1}$ for convenience, such that $\mu_{q_k}\overset{w^{*}}{\longrightarrow}\mu_{0}\in\mathcal{M}$.
And by Lemma \ref{lem-mde-eigen-pro} $(ii)$, there holds
$\lambda_{n}(q_{k})\to\lambda_{n}(\mu_{0}),\ n\geq 1$, and hence $\{\lambda_k\}_{k\geq 1}$ is bounded.
We may assume that $\lambda_k \to \lambda_0 \in [\lambda_{n-1}(\mu_0)+\varepsilon_1,\ \lambda_{n+1}(\mu_0)-\varepsilon_1]$.
By Lemma \ref{lem-pro-sul-mde} $(iii)$, $w(x,\lambda_k,q_{k})$ and $h(x,q_{k})$ uniformly converge to $w(x,\lambda_0,\mu_{0})$ and $h(x,\mu_{0})$ on $[0,1]$, respectively.
Furthermore, one concludes from \eqref{equ-R-der} that
$$R(x,\lambda_k,q_{k})=1+(\lambda_k-\lambda_{n}(q_{k}))
\int_{0}^{x}w(s,\lambda_k,q_{k})h(s,q_{k}){\rm d}s,$$
so $R(x,\lambda_k,q_{k})$  converges uniformly to $R(x,\lambda_0,\mu_{0})$. Letting $x_{k}\to x_{0}\in[0,1]$, we obtain $R(x_{0},\lambda_0,\mu_{0})=0$ from \eqref{equ-Rn-0}, which contradicts Lemma \ref{lem-R-posi}.
\end{proof}

In the sequel, we introduce \cite[Theorem~6.1]{PT1987}, which indicates that we can shift one eigenvalue $\lambda_k(q)$ to the desired position $\lambda_k(p)$,
as long as $\lambda_{k-1}(q)< \lambda_{k}(p)< \lambda_{k+1}(q)$, while the other eigenvalues remain unchanged. Accordingly, we refer to Theorem \ref{lem28} as ``the spectral shifting theorem''.

\begin{thm}\label{lem28}(The spectral shifting theorem, cf. \cite[Theorem~6.1]{PT1987})
Let $q\in E$ and $\lambda_{k-1}(q)< \lambda_{k}(q)+t<\lambda_{k+1}(q)$ for fixed $k$, where $E$ is an even subspace in $L^{2}[0,1]$, $\lambda_{k}(q)$ is the $k$-th eigenvalue of the problem \eqref{pro-poten-p}, and $\lambda_0(q) := -\infty$. Then the potential
\begin{equation}\label{equ-shift-poten}
p=q-2\frac{{\rm d}^{2}}{{\rm d}x^{2}}\log R(x,\lambda_{k}(q)+t,q),
\end{equation}
satisfies $p\in E$ and
$$
\lambda_{n}(p)=\lambda_{n}(q),\ n\neq k,\ 1\leq n \in \mathbb{N};\ \lambda_{k}(p)=\lambda_{k}(q)+t,
$$
where $\lambda_{n}(p)$ is the $n$-th eigenvalue of the problem \eqref{pro-poten-p} with $q=p$, and $R(x,\lambda,q)$ is defined as in \eqref{equ-R-def-uni} with $q=\mu_q'$.
\end{thm}

We extend the above result from a single potential to an $L^1$-bounded set subset of $E$, and obtain uniform Lipschitz continuity with respect to the $L^\infty$ norm.

\begin{lem}\label{lem-spec-shif-impr}
Let $\Omega\subset E$ be bounded in $L^{1}[0,1]$. Set $q\in\Omega$ and fix small enough $\varepsilon_1>0$. Suppose that for fixed $k\geq 1$, $\lambda_{k-1}(q)+\varepsilon_1\leq\lambda_{k}\leq\lambda_{k+1}(q)-\varepsilon_1$, and $\lambda_0(q):=-M$, where $M>0$ is sufficiently large. Then there exists $L=L(\Omega,\varepsilon_1,k,M)$ such that the potential $p$, which is given by \eqref{equ-shift-poten}, satisfies
$$\lambda_{n}(p)=\lambda_{n}(q),\ n\neq k,\ 1\leq n \in \mathbb{N};\ \lambda_{k}(p)=\lambda_{k},$$ and
\begin{equation}
\|p-q\|_{\infty}\leq L\left|\lambda_{k}(q)-\lambda_{k}\right|.
\end{equation}
\end{lem}
\begin{proof}
Note that $p\in E$ is given by
$$p=q-2\left(\frac{R^{\prime}(x,\lambda_{k},q)}{R(x,\lambda_{k},q)}\right)'.$$
It follows from \eqref{equ-R-der} that
$$R'(x,\lambda_{k},q)=tw(x,\lambda_{k},q)h(x,q),$$
where $t=\lambda_{k}-\lambda_{k}(q)$. Therefore,
\begin{equation}\label{equ-p-q}
q-p=2t\left[\frac{w'h+wh'}{R}-t\frac{(wh)^{2}}{R^{2}}\right].
\end{equation}
By Lemma \ref{lem-wh-above-R-below}, there exist $C_{1}=C_{1}(\Omega,\varepsilon_1,k,M)>0$ and $C_{2}=C_{2}(\Omega,\varepsilon_1,k,M)>0$ such that
$$\|w\|_{\infty},\ \|w'\|_{\infty},\ \|h\|_{\infty},\ \|h'\|_{\infty}\leq C_{1},\ |R(x,\lambda_{k},q)|\geq C_{2}.$$
This together with \eqref{equ-p-q} yields
$$\|q-p\|_{\infty}\leq L \left|\lambda_{k}-\lambda_{k}(q)\right|,\ L=L(\Omega,\varepsilon_1,k,M):=2\left(\frac{2C_{1}^{2}}{C_{2}}+|t|\frac{C_{1}^{4}}{C_{2}^{2}}\right).$$
\end{proof}

We now establish a new spectral shifting theorem on an $L^{1}$-bounded subset of $E$. It allows one to shift any finite number of eigenvalues simultaneously and yields a uniform Lipschitz continuity.

\begin{thm}\label{thm-gene-spect-shift}
Let $\Omega\subset E$ be bounded in $L^{1}[0,1]$. Fix an integer $N\geq 1$, a sufficiently small $\delta_{0}>0$ and a sufficiently large $M>0$.
Then there exists $L=L(\Omega,\delta_{0},N,M)>0$ such that for any $q\in\Omega$ and any
real sequence $\lambda_{1}<\cdots<\lambda_{N}$ satisfying
\begin{equation}\label{equ-cond-after-shif}
\lambda_{n+1}-\lambda_{n}\geq\delta_{0},\ 1\leq n\leq N-1,\ \lambda_{N}\leq\lambda_{N+1}(q)-\delta_{0},\ \lambda_1\geq -M,
\end{equation}
there exists unique $p\in E$ such that
$$
\lambda_{n}(p)=\lambda_{n}(q),\ n>N;\ \lambda_{n}(p)=\lambda_{n},\ 1\leq n\leq N,
$$
and
\begin{equation}\label{equ-gen-spec-shif-lip}
\|p-q\|_{\infty}\leq L\sum_{n=1}^{N}\left|\lambda_{n}-\lambda_{n}(q)\right|.
\end{equation}
\end{thm}
\begin{proof}
If $N=1$, the condition \eqref{equ-cond-after-shif} reduces to $-M \leq \lambda_1 \leq \lambda_2(q) - \delta_0$.
Set $M_* = M + 1$ and $\varepsilon_* = \min\{\delta_0/2, 1\}$. Then $-M_* + \varepsilon_*  \leq \lambda_1\leq \lambda_2(q)-\varepsilon_*$.
We can directly apply Lemma \ref{lem-spec-shif-impr} to shift $\lambda_1(q)$ to $\lambda_1$, and obtain \eqref{equ-gen-spec-shif-lip}.

Now, we consider $N \ge 2$.
The main idea of the proof is to apply Lemma \ref{lem-spec-shif-impr}. However, we must avoid the crossing of eigenvalues at each shift. To this end, we divide the proof into two steps. In the first step, we shift $\sigma(q)$ to
\begin{equation}\label{equ-spec-shi-step1}
\sigma_{1}=(\widetilde{\lambda}_{1},\cdots,\widetilde{\lambda}_{N},\lambda_{m}(q),m>N),\ \widetilde{\lambda}_{n}=\lambda_{n}-C,\ 1\leq n\leq N,
\end{equation}
where $C=\max\{0,\lambda_{n}-\lambda_{n}(q):\ 1\leq n\leq N\}$.
By Lemma \ref{lem-bound-bel-above} $(i)$ and \eqref{equ-cond-after-shif}, $C$ is bounded.
In the second step, we shift $\sigma_{1}$ to
$$
\sigma_{2}=(\lambda_{1},\cdots,\lambda_{N},\lambda_{m}(q),m>N).
$$
Choose $\varepsilon_{0}=\varepsilon_{0}(\Omega)>0$ such that Lemma \ref{lem-bound-bel-above} $(ii)$ holds.
Let $\varepsilon_{1}=\min\{\delta_{0},\varepsilon_{0}\}$. Then, we have
\begin{equation}\label{equ-bond-blow-proof-thm36}
\lambda_{n+1}(q)-\lambda_{n}(q)\geq\varepsilon_{1},\ \forall\ n\geq 1,\ \forall\ q\in\Omega.
\end{equation}

Let $B=\sup_{q\in\Omega}\|q\|_{L^1}$. By Lemma \ref{lem-bound-bel-above} $(i)$, there exists $K=K(B,N)>0$ such that
$$
|\lambda_n(q)|\leq K,\ 1\leq n\leq N+1,\ \forall\ q\in\Omega.
$$
Without loss of generality, we choose $M > K$ sufficiently large so that $\lambda_n(q)\in(-M,K)$ for $1\leq n\leq N$ and $q\in\Omega$.
Since $\lambda_1>-M$ and $\lambda_N<\lambda_{N+1}(q)-\delta_0\leq K$, we also have $\lambda_n\in(-M,K)$ for $1\leq n\leq N$. Define
$$
D=2(K+M+1).
$$
Since $C$ defined in \eqref{equ-spec-shi-step1} satisfies $0 \le C < K +M < D$, the distance of each shift is bounded by $D$.
We construct a sequence of positive radii $R_j$ recursively as follows. Set $R_0:=B$ and define the balls $\mathbb{B}_j:=\{p\in E:\|p\|_{L^1}\leq R_j\}$ for $j=0,1,\ldots,2N$. Let $\widetilde{M}>M+D+\varepsilon_1+1$.
For $j=0,1,\ldots,2N-1$, assuming the first $j$ shifts have landed in $\mathbb{B}_j$,  we obtain the constants $L(\mathbb{B}_j,\varepsilon_1,k,\widetilde{M})$ from Lemma \ref{lem-spec-shif-impr} for $1\leq k\leq N$. Define
\begin{equation}\label{equ-Lj-recursion}
L_j=\max\left\{L(\mathbb{B}_j,\varepsilon_1,k,\widetilde{M}):1\leq k\leq N\right\},
\end{equation}
and $R_{j+1}=R_j+D L_j$.
By Lemma \ref{lem-spec-shif-impr} and the fact that $\|\cdot\|_{L^1}\leq \|\cdot\|_{\infty}$, the subsequent shift remains in $\mathbb{B}_{j+1}$.
Let
$$
L = \max_{0\leq j<2N} L_j.
$$
Thus, all intermediate potentials are contained in the corresponding balls $\mathbb{B}_j$, and the same constant $L$ can be used in all Lipschitz bounds.

For the first step, by the definition of $C$ in \eqref{equ-spec-shi-step1}, we have
\begin{equation}\label{equ-prof-firs-step}
\widetilde{\lambda}_{n}\leq\lambda_{n}(q),\quad 1\leq n\leq N.
\end{equation}
Then \eqref{equ-cond-after-shif} implies that $\widetilde{\lambda}_{1}\leq\widetilde{\lambda}_{2}-\delta_{0}\leq\lambda_{2}(q)-\delta_{0}$,
and hence $\widetilde{\lambda}_{1}$ satisfies
$$
-M-C\leq\lambda_1-C=\widetilde{\lambda}_{1}\leq\lambda_{2}(q)-\varepsilon_{1}.
$$
Therefore, Lemma \ref{lem-spec-shif-impr} yields that there exists $p_{1}\in \mathbb{B}_1$ such that
$$
\lambda_{1}(p_{1})=\widetilde{\lambda}_{1},\ \lambda_{n}(p_{1})=\lambda_{n}(q),\ n\geq 2,\ \|p_{1}-q\|_{\infty}\leq L\left|\widetilde{\lambda}_{1}-\lambda_{1}(q)\right|.
$$
It follows from \eqref{equ-cond-after-shif}, \eqref{equ-bond-blow-proof-thm36} and \eqref{equ-prof-firs-step} that
$$
\lambda_{1}(p_{1})+\varepsilon_{1}=\widetilde{\lambda}_{1}+\varepsilon_{1}\leq
\widetilde{\lambda}_{2}\leq\lambda_{2}(q)\leq\lambda_{3}(q)-\varepsilon_{1}
=\lambda_{3}(p_{1})-\varepsilon_{1},
$$
and hence, again applying Lemma \ref{lem-spec-shif-impr} to $\mathbb{B}_1$, there exists $p_{2}\in \mathbb{B}_2$ such that
$$
\lambda_{n}(p_{2})=\widetilde{\lambda}_{n},\ 1\leq n\leq 2,\ \ \lambda_{n}(p_{2})=\lambda_{n}(q),\ n\geq 3,\ \|p_{2}-p_{1}\|_{\infty}\leq L\left|\widetilde{\lambda}_{2}-\lambda_{2}(q)\right|,
$$
that is,
$$
\lambda_{n}(p_{2})=\left\{\aligned
&\lambda_{1}(p_{1})=\widetilde{\lambda}_{1},\ && n=1,\\
&\widetilde{\lambda}_{2},\ && n=2,\\
&\lambda_{n}(q),\ &&  n\geq 3.
\endaligned\right.
$$
Note that, after \(k\) shifts, there exists $p_{k}\in \mathbb{B}_k,\ 1\leq k<N$ such that
\begin{equation}\label{pro-thm36-qk}
\lambda_{n}(p_{k})=\widetilde{\lambda}_{n},\ 1\leq n\leq k,\ \ \lambda_{n}(p_{k})=\lambda_{n}(q),\ n>k,\ \|p_{k}-p_{k-1}\|_{\infty}\leq L\left|\widetilde{\lambda}_{k}-\lambda_{k}(q)\right|,
\end{equation}
and by \eqref{equ-cond-after-shif}, \eqref{equ-bond-blow-proof-thm36} and \eqref{equ-prof-firs-step} again, we have
$$
\lambda_{k}(p_{k})+\varepsilon_{1}=\widetilde{\lambda}_{k}+\varepsilon_{1}\leq
\widetilde{\lambda}_{k+1}\leq\lambda_{k+1}(q)\leq\lambda_{k+2}(q)-\varepsilon_{1}=\lambda_{k+2}(p_{k})-\varepsilon_{1}.
$$
Then, the above shifting process can be repeated \(N\) times. Applying Lemma \ref{lem-spec-shif-impr} to $\mathbb{B}_{N-1}$, there exists $p_{N}\in \mathbb{B}_N$ such that
\begin{equation}\label{pro-thm36-sgmqN-sigm1}
\sigma(p_{N})=\sigma_{1},\quad \|p_{N}-q\|_{\infty}\leq \sum_{n=1}^{N}L\left|\widetilde{\lambda}_{n}-\lambda_{n}(q)\right|.
\end{equation}

For the second step, we apply Lemma \ref{lem-spec-shif-impr} to shift $\sigma(p_{N})$ to
$$
\sigma(p)=(\lambda_{1},\cdots,\lambda_{N},\lambda_{m}(q):m>N)=:\sigma_{2}.
$$
By the definitions of $\sigma_{1}$, $C$, $p_{N}$ and condition \eqref{equ-cond-after-shif}, we have
\begin{align*}
\lambda_{N-1}(p_{N})+C+\delta_{0}&=\widetilde{\lambda}_{N-1}+C+\delta_{0}=\lambda_{N-1}+\delta_{0}\\
&\leq\lambda_{N}\leq\lambda_{N+1}(q)-\delta_{0}=\lambda_{N+1}(p_{N})-\delta_{0},
\end{align*}
i.e.,
$$
\lambda_{N-1}(p_{N})+\varepsilon_{1}\leq\lambda_{N}\leq\lambda_{N+1}(p_{N})-\varepsilon_{1}.
$$
So, applying Lemma \ref{lem-spec-shif-impr} to $\mathbb{B}_N$, there exists $g_{N}\in \mathbb{B}_{N+1}$ such that
$$
\lambda_{n}(g_{N})=\widetilde{\lambda}_{n},\ 1\leq n\leq N-1,\ \lambda_{N}(g_{N})=\lambda_{N},\ \lambda_{n}(g_{N})=\lambda_{n}(q),\ n>N,\ \|p_{N}-g_{N}\|_{\infty}\leq L \cdot C.
$$
Now, we inductively shift the remaining eigenvalues. For $0\leq k \leq N-2$, suppose that there exists $g_{N-k}\in \mathbb{B}_{N+k+1}$ such that
$$
\lambda_{n}(g_{N-k}) =
\begin{cases}
\widetilde{\lambda}_{n}, & 1 \le n \le N-k-1, \\
\lambda_{n}, & N-k \le n \le N, \\
\lambda_{n}(q), & n > N.
\end{cases}
$$
Then for $n=N-k-1$,
if $n \ge 2$, we have
$$\lambda_{n}\geq \lambda_{n-1}+\delta_{0}=\widetilde{\lambda}_{n-1}+C+\delta_{0}=\lambda_{n-1}(g_{N-k})+C+\delta_{0}.$$
If $n=1$, which corresponds to $k=N-2$, we have
$\lambda_1\geq\lambda_0(g_2)+\delta_0$, where $\lambda_0(g_2):=-D$. In both cases, we obtain
$$
\lambda_{n-1}(g_{N-k})+\varepsilon_{1}\leq\lambda_{n}\leq\lambda_{n+1}-\delta_{0}=\lambda_{n+1}(g_{N-k})
-\delta_{0}\leq\lambda_{n+1}(g_{N-k})-\varepsilon_{1}.
$$
Thus, applying Lemma \ref{lem-spec-shif-impr} yields the existence of $g_{N-k-1} \in \mathbb{B}_{N+k+2}$ such that
$$
\lambda_{n}(g_{N-k-1}) = \begin{cases}
\widetilde{\lambda}_{n}, & 1 \le n \le N-k-2, \\
\lambda_{n}, & N-k-1 \le n \le N, \\
\lambda_{n}(q), & n > N,
\end{cases}
$$
where the first condition is vacuous when $k=N-2$, and $\|g_{N-k-1}-g_{N-k}\|_{\infty}\leq L \cdot C$.
After applying the above shifting procedure $N$ times in total, there exists $p=g_{1}\in \mathbb{B}_{2N}\subset E$ such that
\begin{equation}\label{equ-sigm-sigm2}
\sigma(p)=\sigma_{2},\ \|p-p_{N}\|_{\infty}\leq NLC.
\end{equation}
Combining \eqref{equ-sigm-sigm2} with \eqref{pro-thm36-sgmqN-sigm1} yields
\begin{equation}
\|q-p\|_{\infty}\leq NLC+L\sum_{n=1}^{N}\left|\lambda_{n}(q)-\widetilde{\lambda}_{n}\right|.
\end{equation}
Since $\left|\lambda_{n}(q)-\widetilde{\lambda}_{n}\right|=\lambda_{n}(q)-\lambda_{n}+C$ and $C\leq\max\limits_{1\leq n\leq N}\left|\lambda_{n}(q)-\lambda_{n}\right|$, we have
$$
\|p-q\|_{\infty}\leq \widetilde{L}\sum_{n=1}^{N}\left|\lambda_{n}(q)-\lambda_{n}\right|,
$$
where $\widetilde{L}=L(2N+1)$.
The uniqueness follows from \cite[Theorem~3.3]{PT1987}.
\end{proof}

\begin{rem}
$(i)$ The theorem also holds for any finite $k\in \mathbb{N}$ eigenvalues. Specifically,  there exists $L=L(\Omega,\delta_{0},k,m)>0$ such that for any $q\in\Omega$ and any
real sequence $\lambda_{m+1}<\cdots<\lambda_{m+k}$ satisfying
\begin{equation}
\lambda_{m}(q)\leq\lambda_{m+1}-\delta_{0},\
\lambda_{n+1}-\lambda_{n}\geq\delta_{0},\ m+1\leq n\leq m+k-1,\ \lambda_{m+k}\leq\lambda_{m+k+1}(q)-\delta_{0},
\end{equation}
there exists $p\in E$ such that
$$
\lambda_{n}(p) =
\begin{cases}
\lambda_{n}(q), & n < m+1 \text{ or } n > m+k, \\
\lambda_{n}, & m+1 \leq n \leq m+k,
\end{cases}
$$
and
\begin{equation}
\|p-q\|_{\infty}\leq L\sum_{n=m+1}^{m+k}\left|\lambda_{n}-\lambda_{n}(q)\right|,
\end{equation}
where $\Omega\subset E$  is bounded in $L^{1}[0,1]$.

$(ii)$ The theorem remains valid for any finite set of eigenvalues, whether consecutive or not. This is achieved by shifting one eigenvalue at a time as in Lemma \ref{lem-spec-shif-impr} and case $(i)$.
\end{rem}

\bigskip

\bigskip
\section{The spectral mapping and its inverse}\label{sec:spec-map}
\medskip

This section is devoted to the uniform local Lipschitz stability result for $L^1$-bounded sequences in $E$ (Theorem \ref{con-thm-unif-bound-unboul2}), which will be used to establish the uniqueness results in Section 5. The core idea is to extend the (inverse) spectral mapping of \cite{PT1987} to the measure space.

We begin by recalling some facts from the inverse spectral theory in $L^2[0,1]$.
\begin{lem}
$(i)$ The spectral mapping $T(q)=\sigma(q)$ defined as in \eqref{equ-spec-mapp-T} is a mapping from $L^{2}[0,1]$ to $\mathbb{R}\times \ell^{2}$, and the Fr\'{e}chet derivative ${\rm d}T_q$ is the linear map from $L^2[0,1]$ to $\mathbb{R}\times \ell^{2}$ given by
$$v\in L^{2}[0,1]\to\left(\int_{0}^{1}v{\rm d}x,\langle\phi_{n}^{2}(q)-1,v\rangle:\ n\geq 1\right)=(\langle 1,v\rangle,\langle\phi_{n}^{2}(q)-1,v\rangle:\ n\geq 1),$$
i.e.,
\begin{equation}
{\rm d}T_{q}(v)=(\langle 1,v\rangle,\langle\phi_{n}^{2}(q)-1,v\rangle:\ n\geq 1),
\end{equation}
where $\phi_{n}(q):=\phi_n(x,q)$  is the $n$-th normalized eigenfunction of \eqref{pro-poten-p} $(\int_0^1 |\phi_{n}(q)|^2{\rm d}x=1)$ satisfying $\phi_{n}'(0,q)>0$ (see \cite[Theorem~3.1]{PT1987}). Here $\langle\cdot,\cdot\rangle$ denotes the usual $L^2(0,1)$ inner product, that is, $\langle\phi_{n}^{2}(q)-1,v\rangle=\int_0^1 (\phi_{n}^{2}(q)-1)v{\rm d}x$.

\smallskip
\noindent
$(ii)$ $\{1,\ \phi_{n}^{2}(q)-1,\ n\geq 1\}$ forms a basis of $E$ at any point $q\in E$, but not an orthonormal basis (see \cite[Theorem~2.9]{PT1987}), where $E$ denotes the even subspace of $L^2[0,1]$ defined in \eqref{equ-def-E}.
\end{lem}

Following the above lemma, we introduce the basis
$$e_{0}(q)=1,\ e_{j}(q)=\sqrt{2}(\phi^{2}_{j}(q)-1),\ j\geq 1.$$
In particular, $\{e_j(0): j\ge0\}$ is an orthonormal basis of $E$.
For any $v\in E$, its coordinates with respect to this basis are given by
$$\eta_j := \langle e_j(0), v\rangle,\ j\ge0.$$
That is,
$$\eta_0 = \langle 1, v\rangle,\
\eta_j = \sqrt{2}\langle \phi_j^2(0)-1, v\rangle,\ j\ge1.$$
Since the basis is orthonormal, we have the expansion
$v = \sum_{j=0}^{\infty} \eta_j e_j(0).
$

Let $A(q)=(a_{ij}(q))_{i,j\ge0}$ be the transition matrix from the basis $\{e_j(0):j\ge0\}$ to the basis $\{e_j(q):j\ge0\}$, defined by
\begin{equation}\label{equ-Aq}
\{e_j(q): j\ge0\}^T = A(q)\{e_j(0): j\ge0\}^T.
\end{equation}
Since $\{e_j(0)\}$ is orthonormal, the entries of $A(q)$ are given by
\[
a_{ij}(q) = \langle e_i(q), e_j(0)\rangle,\ i,j\ge0.
\]
In particular, we have
$A(0) = (\langle e_i(0), e_j(0)\rangle)_{i,j\ge0} = I.$
Let $\mathscr{A}_q: E \to E$ be the linear transformation whose matrix with respect to the basis $\{e_j(0)\}$ is $A(q)^T$.
Thus, for $v = \sum_{j=0}^{\infty} \eta_j e_j(0)$, we have
\begin{equation}\label{equ-w-re}
w=\mathscr{A}_q v =\sum\limits_{i=0}\limits^{\infty}\eta_i e_i(q).
\end{equation}

Let $\mathscr{B}_q: \ell^2 \to \ell^2$ be the linear transformation that maps
$${\rm d}T_{0}(v)^T=(\langle 1,v\rangle,\langle\phi_{j}^{2}(0)-1,v\rangle:\ j\geq 1)^T,$$
to
$${\rm d}T_{q}(w)^T=(\langle 1,w\rangle,\langle\phi_{j}^{2}(q)-1,w\rangle:\ j\geq 1)^T.$$
Let $\mathscr{\widetilde{B}}_q: \mathbb{R}\times\ell^2\to \mathbb{R}\times\ell^2$ be the corresponding linear transformation on $\mathbb{R}\times\ell^2$, defined by
$$\widetilde{\mathscr{B}}_q := \mathscr{D}^{-1} \mathscr{B}_q \mathscr{D},$$
where \(\mathscr{D}: \mathbb{R}\times\ell^2 \to \ell^2\) is an isomorphism from \(\mathbb{R}\times\ell^2\) onto \(\ell^2\), and
$$\|\mathscr{D}\|=1,\ \|\mathscr{D}^{-1}\|=\sqrt{2}.$$
Consequently, the following relation holds:
\begin{equation}\label{equ-dTq}
\mathrm{d}T_q(w)
= \widetilde{\mathscr{B}}_q \mathrm{d}T_0 \mathscr{A}_q^{-1}w
=\mathscr{D}^{-1}\mathscr{B}_q \mathscr{D}  \mathrm{d}T_0 \mathscr{A}_q^{-1}w.
\end{equation}

Next, we analyze the matrices $A(q)$ and $B(q)$ corresponding to $\mathscr{A}_q$ and $\mathscr{B}_q$, respectively.

\begin{lem}\label{lem-def-Lij}
The matrix $B(q)=(b_{ij}(q))_{i,j\geq 0}$ corresponding to the linear transformation $\mathscr{B}_q$ is given by
\[
b_{ij}(q)=
\begin{cases}
\langle e_i(q),e_j(q)\rangle, & i,j\geq 1,\\[2mm]
\sqrt{2}\,\langle e_0(q),e_j(q)\rangle, & i=0,\ j\geq 1,\\[2mm]
\dfrac{1}{\sqrt{2}}\,\langle e_i(q),e_0(q)\rangle, & i\geq 1,\ j=0,\\[2mm]
\langle e_0(q),e_0(q)\rangle, & i=j=0.
\end{cases}
\]
Equivalently, we have
\[
b_{00}(q)=1,\qquad
b_{0j}(q)=\sqrt{2}\,\langle 1,e_j(q)\rangle,\ j\geq 1,
\]
\[
b_{i0}(q)=\frac{1}{\sqrt{2}}\,\langle e_i(q),1\rangle,\ i\geq 1,\qquad
b_{ij}(q)=\langle e_i(q),e_j(q)\rangle,\ i,j\geq 1.
\]
\end{lem}

\begin{proof}

For $i=0$,
from the definition of $B(q)$,
\[
\langle 1,w\rangle
=b_{00}(q)\eta_0+\sum_{j=1}^\infty b_{0j}(q)\frac{1}{\sqrt{2}}\eta_j.
\]
On the other hand, by \eqref{equ-w-re},  we have
\[
\langle 1,w\rangle
=\sum_{j=0}^\infty \eta_j \langle e_0(q),e_j(q)\rangle.
\]
Comparing the coefficients yields
\[
b_{00}(q)=\langle e_0(q),e_0(q)\rangle,\
b_{0j}(q)=\sqrt{2}\,\langle e_0(q),e_j(q)\rangle,\ j\geq 1.
\]

For $i\geq 1$,  again by the definition of $B(q)$,
\[
\langle \phi_i^2(q)-1,w\rangle
=b_{i0}(q)\eta_0+\sum_{j=1}^\infty b_{ij}(q)\frac{1}{\sqrt{2}}\eta_j.
\]
On the other hand, \[
\langle \phi_i^2(q)-1,w\rangle
=\frac{1}{\sqrt{2}}\sum_{j=0}^\infty \eta_j \langle e_i(q),e_j(q)\rangle.
\]
Comparing the coefficients gives
\[
b_{i0}(q)=\frac{1}{\sqrt{2}}\,\langle e_i(q),e_0(q)\rangle,\
b_{ij}(q)=\langle e_i(q),e_j(q)\rangle,\ i,j\geq 1.
\]

\end{proof}

\begin{lem}\label{lem-Aq-unif-cont}
The transition matrix $A(q)$ defined by \eqref{equ-Aq} is uniformly continuous in the operator norm. More precisely,
if $\Omega \subset E$ is bounded in $L^1[0,1]$ and
$\mu_{q_n} \xrightarrow{w^*} \mu \in \mathcal{M}$ with $q_n \in \Omega$,
then
$$
\|A(q_n) - A(q_0)\| \to 0,\ n \to \infty,
$$
where
\begin{equation}\label{equ-def-ej}
A(q_0):=A(\mu)=(\langle e_i(\mu), e_j(0)\rangle)_{i,j\ge0},\ e_{0}(\mu)=1,\ e_{j}(\mu)=\sqrt{2}(\phi^{2}_{j}(\mu)-1),\ j\geq 1,
\end{equation}
$q_0=\mu'$ in the sense of distributions, and $\phi_j(\mu):=\phi_j(x,\mu)$ is the $j$-th normalized eigenfunction of \eqref{equ-mde-eigenva}.
\end{lem}
\begin{proof}
First, we analyze the asymptotic behavior of each entry of the matrix $A(q)$ for any $q\in\Omega$. Let $M = \sup_{q\in\Omega}\|q\|_{L^1}$ and $N>0$ be sufficiently large.
If $0\leq j\leq N$ and $i>N$, it follows from \eqref{equ-prop-unm-boun} that
\begin{equation}\label{equ-coe-1jN-iN}
a_{ij}(q)=\langle e_{i}(q),e_{j}(0)\rangle=\langle e_{i}(0)+O(1/i),e_{j}(0)\rangle =O\left(\frac{1}{i}\right),
\end{equation}
where $\left|O\left(\frac{1}{i}\right)\right|$ depends only on $M$.
If $0\leq i\leq N$ and $j>N$, then
\begin{equation}\label{equ-coe-1iN-jN}
a_{ij}(q)=\langle e_{i}(q),e_{j}(0)\rangle=-\sqrt{2}\int_{0}^{1}e_{i}(q)\cos(2j\pi x){\rm d}x=\frac{\sqrt{2}}{2\pi j}\int_{0}^{1}e^{\prime}_{i}(q)\sin(2j\pi x){\rm d}x.
\end{equation}
For every $n\geq 1$, $\phi_{n}(0,q)=\phi_{n}(1,q)=0$ implies that there exists $x_{n}\in(0,1)$ such that $\phi'_{n}(x_{n},q)=0$, and hence
$$\phi'_{n}(x,q)=\int_{x_{n}}^{x}\phi^{\prime\prime}_{n}(x,q){\rm d}x=\int_{x_{n}}^{x}(q-\lambda_{n})\phi_{n}{\rm d}x.$$
By Lemma \ref{lem-bound-bel-above} $(i)$ and \cite[Proposition~3.5]{CHQ2019}, there exists a constant  $C=C(\Omega)>0$ such that
$$|\lambda_{n}(q)|,\ \|\phi_{n}(q)\|_{\infty}\leq C,\ 1\leq n\leq N,\ \forall\ q\in\Omega.$$
As a result, there exists $C_{1}=C_{1}(\Omega)>0$ such that
$$\|\phi'_{n}(q)\|_{\infty}\leq\int_{0}^{1}|(q-\lambda_{n})\phi_{n}|{\rm d}x\leq C_{1},\ 1\leq n\leq N,\ \forall\ q\in\Omega.$$
Since $e'_{n}(q)=2\sqrt{2}\phi_{n}\phi^{\prime}_{n}$, one sees that there exists $C_{2}=C_{2}(\Omega)>0$ such that
$$\|e'_{i}(q)\|_{\infty}\leq C_{2},\ 0\leq i\leq N,\ \forall\ q\in\Omega.$$
Together with \eqref{equ-coe-1iN-jN}, this yields
\begin{equation}\label{equ-coe-1iN-jN-clu}
|a_{ij}(q)|\leq\frac{\sqrt{2}}{2\pi j}\int_{0}^{1}\|e^{\prime}_{i}(q)\|_{\infty}{\rm d}x=O\left(\frac{1}{j}\right),\ 0\leq i\leq N,\ j>N;
\end{equation}
If $i,\ j>N$, by \eqref{equ-prop-unm-boun}, there exists $C_3(M)$ such that
\begin{equation}\label{equ-tail-est}
\sum_{i>N} \|e_i(q) - e_i(0)\|_2^2 \le C_3(M) \sum_{i>N} \frac{1}{i^2},\  \forall\ q\in\Omega.
\end{equation}

Now fix $N$ sufficiently large and decompose the transition matrix
$$A(q)=\left(\begin{array}[]{cc}A_{N}(q)&A_{1}(q)\\ A_{2}(q)&A_{\infty}(q)\end{array}\right),$$
where
$$A_N(q)=(a_{ij}(q))_{0\le i,j\le N},\
A_1(q)=(a_{ij}(q))_{0\le i\le N,\ j>N},$$
$$A_2(q)=(a_{ij}(q))_{i>N,\ 0\le j\le N},\
A_\infty(q)=(a_{ij}(q))_{i,j>N}.$$
For $\|V\|_{\ell^2}=1$, write
$$V=V_{N}+V_{\infty},\ V_{N}=(v_{0},\cdots,v_{N},0,\cdots)^{T},\ V_{\infty}=V-V_{N}.$$
Set $\Delta_{N}(n)=A_{N}(q_{n})-A_{N}(q_0)$ and
$$\Delta_{1}(n)=A_{1}(q_{n})-A_{1}(q_0),\ \Delta_{2}(n)=A_{2}(q_{n})-A_{2}(q_0),\ \Delta(n)=A_{\infty}(q_{n})-A_{\infty}(q_0).$$
Then
$$\|(A(q_{n})-A(q_0))V\|_{\ell^2}^{2}\leq 4\left(
\|\Delta_{N}(n)V_{N}\|_{\ell^2}^{2}+\|\Delta_{1}(n)V_{\infty}\|_{\ell^2}^{2}
+\|\Delta_{2}(n)V_{N}\|_{\ell^2}^{2}+\|\Delta(n)V_{\infty}\|_{\ell^2}^2\right).$$
Since
\begin{equation}\label{equ-deln}
\begin{aligned}
\|\Delta(n)V_{\infty}\|_{\ell^2}^2
&= \sum_{i>N} \left|\sum_{j>N} (a_{ij}(q_n)-a_{ij}(q_0)) V_j\right|^2
\le \sum_{i>N} \sum_{j>N} |a_{ij}(q_n)-a_{ij}(q_0)|^2 \\
&= \sum_{i>N} \sum_{j>N} |\langle e_i(q_n)-e_i(q_0), e_j(0)\rangle|^2
\le \sum_{i>N} \|e_i(q_n)-e_i(q_0)\|_2^2\\
&\le 2\sum_{i>N} \|e_i(q_n)-e_i(0)\|_2^2+2\sum_{i>N} \|e_i(q_0)-e_i(0)\|_2^2,
\end{aligned}
\end{equation}
we conclude that $\|\Delta(n)V_{\infty}\|_{\ell^2}^2$ is sufficiently small for sufficiently large $N$ by \eqref{equ-prop-unm-boun} and \eqref{equ-tail-est}.
For $\Delta_2(n)=A_2(q_n)-A_2(q_0)$, similarly,
\begin{equation}\label{equ-del2n}
\begin{aligned}
\|\Delta_2(n)V_N\|_{\ell^2}^2
&\leq \sum_{i>N}\sum_{j=0}^N |a_{ij}(q_n)-a_{ij}(q_0)|^2
= \sum_{i>N}\sum_{j=0}^N |\langle e_i(q_n)-e_i(q_0), e_j(0)\rangle|^2 \\
&\le \sum_{i>N} \|e_i(q_n)-e_i(q_0)\|_2^2,
\end{aligned}
\end{equation}
and $\|\Delta_2(n)V_N\|_{\ell^2}^2$ is sufficiently small for sufficiently large $N$.
For $\Delta_1(n)=A_1(q_n)-A_1(q_0)$, by Lemma \ref{lem-pro-sul-mde} $(iii)$,
\[
\|e_i(q_n)-e_i(q_0)\|_2 \to 0,\ n\to\infty,
\]
for each fixed $i$. Hence
\begin{equation}\label{equ-del1n}
\begin{aligned}
\|\Delta_1(n)V_\infty\|_{\ell^2}^2
&\leq \sum_{i=0}^N \sum_{j>N} |a_{ij}(q_n)-a_{ij}(q_0)|^2
= \sum_{i=0}^N \sum_{j>N} |\langle e_i(q_n)-e_i(q_0), e_j(0)\rangle|^2 \\
&\le \sum_{i=0}^N \|e_i(q_n)-e_i(q_0)\|_2^2 \to 0,\ n\to\infty.
\end{aligned}
\end{equation}
Again by Lemma \ref{lem-pro-sul-mde} $(iii)$, for each fixed $0\le i,j\le N$,
$$
a_{ij}(q_n)=\langle e_i(q_n), e_j(0)\rangle \to \langle e_i(q_0), e_j(0)\rangle=a_{ij}(q_0),\
n\to\infty.
$$
Since $A_N$ is finite-dimensional, this implies
\begin{equation}\label{equ-delNn}
\|\Delta_N(n)\|\to 0,\ n\to\infty.
\end{equation}

Finally, we prove the continuity of $A(q)$. On one hand, choose sufficiently large $N$  such that the terms in \eqref{equ-deln} and \eqref{equ-del2n} are all sufficiently small uniformly
for $q_n\in\Omega$. On the other hand, for this fixed $N$, combining with \eqref{equ-del1n} and
\eqref{equ-delNn}, we can get
$$\|(A(q_{n})-A(q_0))V\|_{\ell^2}\to 0,\ n\to\infty.$$
uniformly for $V\in \ell^{2}$ such that $\|V\|_{\ell^2}=1$, that is,
$$\|A(q_{n})-A(q_0)\|\to 0,\ n\to\infty.$$
This proves the lemma.
\end{proof}

\begin{lem}\label{lem-Lij-unif-bound}
The matrix $B(q):=(b_{ij}(q))_{ i,\ j\geq 0}$ is also uniformly continuous in the sense of operator norm. More precisely,
if $\Omega \subset E$ is bounded in $L^1[0,1]$ and
$\mu_{q_n} \xrightarrow{w^*} \mu \in \mathcal{M}$ with $q_n \in \Omega$,
then
$$
\|B(q_n) - B(q_0)\| \to 0,\ n \to \infty,
$$
where
$B(q_0):=B(\mu)$, and $B(\mu)$ is defined as in Lemma \ref{lem-def-Lij} with $q$ replacing by $\mu$.
\end{lem}

\begin{proof}
Set
$$
F:=\operatorname{diag}\Bigl(1,\tfrac{1}{\sqrt2},\tfrac{1}{\sqrt2},\dots\Bigr).
$$
Then $\|F\|=1$ and
$\|F^{-1}\|=\sqrt2$.
On one hand, from the definition of $B(q)$ in Lemma \ref{lem-def-Lij}, the matrix $\widehat B(q):=(\langle
e_i(q),e_j(q)\rangle)_{i,j\ge0}$ is related to $B(q)$ by
\begin{equation}\label{equ-widehatBq}
B(q)= F \widehat{B}(q) F^{-1}.
\end{equation}
On the other hand, for every $i,j\ge0$, by the definition of the transition matrix $A(q)$,
$$
e_i(q)=\sum_{k\ge0}a_{ik}(q)\,e_k(0),
\
e_j(q)=\sum_{l\ge0}a_{jl}(q)\,e_l(0).
$$
Since $\{e_k(0)\}_{k\ge0}$ is an orthonormal basis of $E$,
\begin{equation}\label{equ-AqAqT}
\langle e_i(q),e_j(q)\rangle
=\sum_{k\ge0}a_{ik}(q)\,a_{jk}(q)
=\bigl(A(q)A(q)^T\bigr)_{ij}.
\end{equation}
Combining \eqref{equ-widehatBq} and \eqref{equ-AqAqT}, we have
\begin{equation}\label{eq-Bq-Aq}
B(q)=F\,A(q)\,A(q)^T\,F^{-1}.
\end{equation}

By Lemma \ref{lem-Aq-unif-cont}, there exists a constant $C=C(\Omega)>0$ such that
$\|A(q_n)\|\le C$ and $\|A(q_0)\|\le C$.
By \eqref{eq-Bq-Aq},
$$
B(q_n)-B(q_0)
=F\bigl(A(q_n)A(q_n)^T-A(q_0)A(q_0)^T\bigr)F^{-1}.
$$
Write
$$
A(q_n)A(q_n)^T-A(q_0)A(q_0)^T
=(A(q_n)-A(q_0))A(q_n)^T+A(q_0)(A(q_n)^T-A(q_0)^T).
$$
Since the operator norm is submultiplicative and
$\|F\|=1$, $\|F^{-1}\|=\sqrt2$, $\|A(q_n)\|\le C$, we obtain
$$
\|B(q_n)-B(q_0)\|
\le \sqrt2\,\|A(q_n)-A(q_0)\|
\bigl(\|A(q_n)\|+\|A(q_0)\|\bigr)
\le 2\sqrt2\,C\,\|A(q_n)-A(q_0)\|.
$$
By Lemma \ref{lem-Aq-unif-cont},
$$
\|A(q_n)-A(q_0)\|\to 0,\ n\to\infty.
$$
Therefore
$$
\|B(q_n)-B(q_0)\|\to 0,\ n\to\infty.
$$
This proves the lemma.
\end{proof}

The invertibility of $B(\mu)$ is established in Theorem \ref{lem-inve-Lmu}.
We consider {\bf even measure space $\mathcal{M}^e$, i.e.,
\begin{equation}\label{equ-def-wide-match-M0e}
\mathcal{M}^e:=\{\mu\in\mathcal{M}:\ \mu\ \text{is\ even}\}.
\end{equation}}
The following lemma extends the classical result \cite[Theorem~2.9]{PT1987} from $L^2$ to measure setting. For the completeness and rigorousness of our paper, as well as the convenience for readers, we will give a self-contained and explicit proof.

\begin{lem}\label{lem:wt}
Let $\mu\in\mathcal{M}^e$, and $\lambda_n(\mu)$ and $\phi_n(\cdot,\mu)$ denote the $n$-th eigenvalue and the corresponding normalized eigenfunction of \eqref{equ-mde-eigenva}, respectively.
Let $y_1(\cdot,\lambda)$ and $y_2(\cdot,\lambda)$ be the fundamental solutions of \eqref{equ-mde-eigenva} satisfying
$$
y_1(0,\lambda)=1,\ y_1^\bullet(0,\lambda)=0,\
y_2(0,\lambda)=0,\ y_2^\bullet(0,\lambda)=1.
$$
Define
$$
h_n(x,\mu):= y_1(x,\lambda_n(\mu))\, y_2(x,\lambda_n(\mu)),\ n\ge 1.
$$
Then, for all $m,n\ge 1$, the following orthogonality relations hold:
\begin{equation}
\left\langle \phi_m^2,\; h_n^\bullet \right\rangle = 0 \quad (m\ne n),\qquad
\left\langle \phi_n^2,\; h_n^\bullet \right\rangle = -\frac12.
\end{equation}

\end{lem}

\begin{proof}
For $m\ne n$, integrating by parts yields
$$
\langle \phi_m^2, h_n^\bullet \rangle
= \int_0^1 \phi_m^2 (y_1 y_2)^\bullet \,{\rm d}x
= \int_0^1 \phi_m^2 (y_1^\bullet y_2 + y_1 y_2^\bullet) {\rm d}x.
$$
Using the Wronskian identities
$$
[y_1,\phi_m]'=(\lambda_n-\lambda_m)y_1\phi_m,\
[y_2,\phi_m]'=(\lambda_n-\lambda_m)y_2\phi_m,
$$
a direct computation gives
\begin{equation}\label{equ-y1phim-y2phim}
\int_0^1 \bigl([y_1,\phi_m][y_2,\phi_m]\bigr)^\bullet {\rm d}x
= (\lambda_n-\lambda_m)\int_0^1 \bigl[2y_1y_2\phi_m\phi_m^\bullet
-(y_1y_2^\bullet+y_2y_1^\bullet)\phi_m^2\bigr] {\rm d}x.
\end{equation}
Noting that the boundary terms vanish because
$\phi_m(0)=\phi_m(1)=y_2(0)=y_2(1)=0$, integration by parts gives
$$
\int_0^1 2y_1y_2\phi_m\phi_m^\bullet {\rm d}x
= -\int_0^1 (y_1y_2)^\bullet \phi_m^2 {\rm d}x.
$$
Substituting this into \eqref{equ-y1phim-y2phim} yields
$$
0 = (\lambda_n-\lambda_m)\int_0^1 \bigl[-(y_1y_2)^\bullet
-(y_1y_2^\bullet+y_2y_1^\bullet)\bigr]\phi_m^2 \,{\rm d}x
= -2(\lambda_n-\lambda_m)\int_0^1 (y_1y_2^\bullet+y_2y_1^\bullet)\phi_m^2 \,{\rm d}x.
$$
Since $\lambda_n\ne\lambda_m$, we conclude
$$
\langle \phi_m^2, h_n^\bullet \rangle
= \int_0^1 (y_1y_2^\bullet+y_2y_1^\bullet)\phi_m^2 \,{\rm d}x = 0.
$$

For $m=n$, write $y_2 = c\,\phi_n$, where $c = \|y_2\|_{L^2} > 0$. By the Wronskian identity $[y_1,y_2]\equiv 1$ (cf. \cite[Lemma~3.5]{MZ2013}), we have
\begin{equation}\label{equ-y1gn}
y_1 \phi_n^\bullet - y_1^\bullet \phi_n = \frac{1}{c}.
\end{equation}
Then we obtain
$$
h_n^\bullet =  c\,(y_1^\bullet \phi_n + y_1 \phi_n^\bullet)=c\left(2y_1 \phi_n^\bullet - \frac{1}{c}\right) = 2c\,y_1 \phi_n^\bullet - 1.
$$
Hence
\begin{equation}\label{equ-phin^2h_nbullet}
\langle \phi_n^2, h_n^\bullet \rangle
= c\int_0^1 \phi_n^2 (y_1^\bullet \phi_n + y_1 \phi_n^\bullet){\rm d}x.
= \int_0^1 \phi_n^2 (2c\,y_1 \phi_n^\bullet - 1){\rm d}x
= 2c\,I - 1,
\end{equation}
where
$
I := \int_0^1 y_1 \phi_n^2 \phi_n^\bullet{\rm d}x.
$
We now compute $I$.
Since $\phi_n(0)=\phi_n(1)=0$, we have
\begin{equation}\label{equ-I-13y1gn3}
I = \frac{1}{3}\int_0^1 y_1 (\phi_n^3)^\bullet{\rm d}x
= -\frac{1}{3}\int_0^1 y_1^\bullet \phi_n^3{\rm d}x.
\end{equation}
Multiplying \eqref{equ-y1gn} by $\phi_n^2$,
integrating over $[0,1]$, and using $\|\phi_n\|_{L^2}=1$, we obtain
\begin{equation}\label{equ-I-y1gn3}
I - \int_0^1 y_1^\bullet \phi_n^3{\rm d}x = \frac{1}{c}.
\end{equation}
Substituting \eqref{equ-I-13y1gn3} into \eqref{equ-I-y1gn3} yields $I = \frac{1}{4c}$. Hence, by \eqref{equ-phin^2h_nbullet},
$\langle \phi_n^2, h_n^\bullet \rangle = -\frac12.$

\end{proof}

\begin{thm}\label{lem-inve-Lmu}
For every $\mu\in \mathcal{M}^e$, $\{1,\, e_n(\mu): n\ge 1\}$ is a Riesz basis for $E$. Moreover, $B(\mu)$ is invertible.
\end{thm}

\begin{proof}
By \eqref{equ-prop-unm-boun}, there exists $M>0$ such that $\|\phi_{n}(\mu)\|_{\infty}\leq M,\ \forall\ n\geq  1$.
Let $r_n(x) := \phi_n(x,\mu) - \sqrt{2}\sin(n\pi x)$ denote the remainder of the eigenfunction. Then
$$
e_n(\mu) - e_n(0) = \sqrt{2}(\phi_n^2(\mu) - 1) - \sqrt{2}(2\sin^2(n\pi x) - 1)
= \sqrt{2} r_n(x) (\phi_n(\mu) + \sqrt{2}\sin(n\pi x)).
$$
Therefore, for sufficiently large $n \ge N$, we obtain
$$
\sum_{n=N}^{\infty} \|e_n(\mu) - e_n(0)\|_{L^2}^2
\le (\sqrt{2}M+2)^2 \sum_{n=N}^{\infty} \|r_n\|_{C[0,1]}^2
< \infty.
$$
Since the first $N-1$ terms are finite, we have
$$
\sum_{n=1}^{\infty} \|e_n(\mu) - e_n(0)\|_{L^2}^2 < \infty.
$$
This is precisely the statement that the family $\{1, e_n(\mu):n\ge1\}$ is quadratically close to the standard orthonormal basis $\{1, e_n(0):n\ge1\}$.

We show that for each $n\ge1$, $e_n(\mu)$ is not in the closed linear span
of $\{1,\,e_m(\mu):m\ne n\}$. Suppose, on the contrary, that
$$
e_n(\mu)\in \overline{\operatorname{span}}\{1,\,e_m(\mu):m\ne n\}.
$$
Then there exists a sequence of finite linear combinations
$$
g_K=c_0^{(K)}\cdot1+\sum_{\substack{m\ne n\\ m\le K}}c_m^{(K)}e_m(\mu)
$$
such that $g_K\to e_n(\mu)$ in $E$. By Lemma~\ref{lem:wt},
$$
\langle 1,h_n^\bullet\rangle=0,\
\langle e_m(\mu),h_n^\bullet\rangle=0,\ m\ne n.
$$
Hence
$
\langle g_K,h_n^\bullet\rangle=0
$
for every $K$. Letting $K\to\infty$ yields
$$
\langle e_n(\mu),h_n^\bullet\rangle=0.
$$
On the other hand, by Lemma~\ref{lem:wt},
$$
\langle e_n(\mu),h_n^\bullet\rangle
=
\sqrt2\,\langle \phi_n^2-1,h_n^\bullet\rangle
=
-\frac{\sqrt2}{2}\ne0.
$$
This is a contradiction. Therefore
$$
e_n(\mu)\notin \overline{\operatorname{span}}\{1,\,e_m(\mu):m\ne n\}.
$$
Since this holds for every $n$, and $1$ is orthogonal to all $e_m(\mu)$,
the family $\{1,e_n(\mu): n\ge1\}$ forms a minimal system in $E$.

Finally, Bari Theorem \cite[Theorem~10.15]{young1980} shows that $\{1,\, e_n(\mu):n\ge1\}$ is a Riesz basis for $E$. Moreover, the invertibility of $B(\mu)$ follows from  \cite[Theorem~9 (4)]{young1980}.

\end{proof}

The following lemma prove that the inverse of the derivative of the spectral mapping is uniformly bounded on $L^1$-bounded subsets of $E$.

\begin{lem}\label{lem-dTq-uniform-bound}
$({\rm d}T_{q})^{-1}$ is uniformly bounded for $q\in \Omega$, where \(\Omega\subset E\) is bounded in \(L^{1}[0,1]\).
\end{lem}
\begin{proof}
Since \eqref{equ-dTq} gives
${\rm d}T_{q}(w)= \mathscr{D}^{-1}\mathscr{B}_q \mathscr{D}  \mathrm{d}T_0 \mathscr{A}_q^{-1}w$, we only need to prove the uniform boundedness of $\mathscr{A}_q$ and $\mathscr{B}_q^{-1}$.

First, we prove that there exists $C= C(\Omega)$ such that
\begin{equation}
\|B^{-1}(q)\|\leq C(\Omega),\ \forall\ q\in\Omega,
\end{equation}
or equivalently, there exists $\varepsilon_{0}>0$ such that
\begin{equation}\label{equ-BqV-var0}
\inf\{\|B(q)V\|:\ q\in\Omega,\ V\in \ell^{2},\ \|V\|_{\ell^2}=1\}\geq\varepsilon_{0}.
\end{equation}
Define
\[
m(\mu):=\inf_{\|V\|_{\ell^2}=1}\|B(\mu)V\|_{\ell^2},\ \mu\in\mathcal{M}^e .
\]
By Theorem \ref{lem-inve-Lmu}, \(m(\mu)>0\) for every \(\mu\). By Lemma \ref{lem-Lij-unif-bound}, \(\mu\mapsto B(\mu)\) is continuous in the operator norm.
Since \(\Omega\) is bounded in \(L^1[0,1]\), the set
\[
\widetilde\Omega:=\{\mu_q:q\in\Omega\}\subset\mathcal{M}^e
\]
is bounded in total variation. By the Banach-Alaoglu theorem \cite[Theorem~IV.21]{RS1978}, its weak\(^*\) closure
$\overline{\widetilde\Omega}^{\,w^*}\subset\mathcal{M}^e$
is compact in the weak\(^*\) topology.
Therefore, there exists (cf. \cite[Theorem~26.5]{Mun2000})
$\varepsilon_0:=\min_{\mu\in\overline{\widetilde\Omega}^{\,w^*}}m(\mu)>0$
such that
\[
\inf_{\|V\|_{\ell^2}=1}\|B(q)V\|_{\ell^2}\ge\varepsilon_0,\ \forall\ q\in\Omega .
\]

Next, we prove that $A(q)$ is uniformly bounded for $q\in\Omega$.
Suppose on the contrary that there exist $\{q_{n}\}\subset\Omega$ and $V_{n}\in \ell^2$ such that
\begin{equation}\label{equ-cont-lipstict}
\|A(q_n)V_{n}\|\to \infty,\ n\to\infty,\ \|V_{n}\|_{\ell^2}=1.
\end{equation}
By Lemma \ref{lem-bana-alo}, we may assume that $\mu_{q_{n}} \xrightarrow{w^*} \mu_0\in\mathcal{M}$. Since$$\|A(q_0)V_n\|\geq\|A(q_{n})V_n\|-\|A(q_0)V_n-A(q_{n})V_n\|\geq\|A(q_{n})V_n\|-\|A(q_0)-A(q_{n})\|,$$
it follows from \eqref{equ-cont-lipstict} and Lemma \ref{lem-Aq-unif-cont} that $\|A(q_0)V_{n}\|\to \infty$ as  $n\to\infty$, which is a contradiction.

\end{proof}

By Lemma \ref{lem-Aq-unif-cont} and Lemma \ref{lem-Lij-unif-bound}, we can continuously extend ${\rm d}T_q$ to measure potentials $\mu \in \mathcal{M}$. The extended operator ${\rm D}T_{\mu}$ is defined by replacing $q$ with $\mu$ of ${\rm d}T_q$
\begin{equation}\label{equ-extended-op}
{\rm D}T_{\mu}v=\left(\int_{0}^{1}v(x)\mathrm{d}x,\int_{0}^{1}\left(\phi_{n}(x,\mu)^{2}-1\right)v(x)\mathrm{d}x
:n\geq 1\right),\ v\in E,\ \mu\in\mathcal{M}.
\end{equation}
When $\mu=\mu_q$ with $q\in E$ and ${\rm d}\mu_q=q{\rm d}x$, we have ${\rm D}T_{\mu}={\rm d}T_{q}$. By Theorem \ref{lem-inve-Lmu} and Lemma \ref{lem-dTq-uniform-bound}, for any $\mu\in\mathcal{M}^{e}$, the operator ${\rm D}T_{\mu}:E\to \mathbb{R}\times \ell^{2}$ is a bounded isomorphism.

\begin{lem}\label{lem-Dmu-properties}
Let $\widetilde{\Omega} = \{\mu \in \mathcal{M}^e : \|\mu\|_{{\bf V}} \le M\}$ for $M>0$. The mapping
$$
\mu \in (\widetilde{\Omega}, w^*) \longmapsto {\rm D}T_\mu \in \mathcal{L}(E, \mathbb{R}\times \ell^{2})
$$
is continuous with respect to the weak$^*$ topology on $\widetilde{\Omega}$, where $\mathcal{L}(E, \mathbb{R}\times \ell^{2})$ is the space of bounded operator from $E$ to $\mathbb{R}\times \ell^{2}$. Moreover, the following properties hold:

\smallskip
\noindent
$(i)$ The mapping $\mu \mapsto {\rm D}T_\mu$ is uniformly continuous on $\widetilde{\Omega}$ with respect to the total variation norm. That is, for any $\zeta > 0$, there exists $\delta > 0$ such that for any $\mu_1, \mu_2 \in \widetilde{\Omega}$ satisfying $\|\mu_1 - \mu_2\|_{{\bf V}} < \delta$, we have
\begin{equation}
\|{\rm D}T_{\mu_1} - {\rm D}T_{\mu_2}\| \le \zeta.
\end{equation}

\smallskip
\noindent
$(ii)$ The inverse operator $({\rm D}T_\mu)^{-1}$ is uniformly bounded on $\widetilde{\Omega}$, i.e., there exists a constant $K > 0$ such that
$$
\sup_{\mu \in \widetilde{\Omega}} \|({\rm D}T_\mu)^{-1}\| \le K < \infty.
$$

\end{lem}

\begin{proof}
First, we prove that if $\mu_j \xrightarrow{w^*} \mu_0 \in \widetilde{\Omega}$, then $\|{\rm D}T_{\mu_j} - {\rm D}T_{\mu_0}\| \to 0$. By Lemma \ref{lem-asym-eigenpair}, there exists $C_M>0$ such that for any $\mu\in \widetilde{\Omega}$, we have $\|e_n(\mu) - e_n(0)\|_{L^2} \le C_M n^{-1}$ for $n>N$ with sufficiently large $N$. Hence, for any $v\in E $ with $\|v\|_2\leq 1$, we have
\begin{equation}\label{equ-unform-cont-dmu}
\sum_{n>N} \left| \langle e_n(\mu_j) - e_n(\mu_0), v \rangle \right|^2
\leq \sum_{n>N}\|e_n(\mu_j) - e_n(\mu_0)\|_2^2
\leq 4C_M^2 \sum_{n>N} n^{-2}.
\end{equation}
Since this series converges, we can make \eqref{equ-unform-cont-dmu} arbitrarily small by choosing $N$ large enough.
For $1\leq n \le N$, $e_n(\mu_j) \to e_n(\mu_0)$ strongly in $L^2$ by Lemma \ref{lem-pro-sul-mde}. Hence, the finite sum
$
\sum_{n=1}^N \left| \langle e_n(\mu_j) - e_n(\mu_0), v \rangle \right|^2
$
can also be made arbitrarily small for all sufficiently large \(j\). Combining both parts yields $\|{\rm D}T_{\mu_j} - {\rm D}T_{\mu_0}\| \to 0$.

Next, we prove the uniform continuity on $\widetilde{\Omega}$. Suppose on the contrary, there exist a constant $c > 0$ and sequences $\{\mu_n\}, \{\nu_n\} \subset \widetilde{\Omega}$ such that
$$
\|\mu_n - \nu_n\|_{{\bf V}} < \frac{1}{n}, \quad \text{but} \quad \|{\rm D}T_{\mu_n} - {\rm D}T_{\nu_n}\| \ge c.
$$
By Lemma \ref{lem-bana-alo}, there exists a subsequence of $\{\mu_n\}$ such that $\mu_n$ converges weakly$^*$ to $\mu\in \widetilde{\Omega}$. For convenience, we denote the subsequence again by $\{\mu_n\}$.
Since $\|\mu_n - \nu_n\|_{{\bf V}} \to 0$ implies $\nu_n \xrightarrow{w^*} \mu$ as well, we have $\|{\rm D}T_{\mu_n} - {\rm D}T_{\nu_n}\|\to 0$, which is a contradiction.

Finally, we prove the uniform boundedness of $({\rm D}T_\mu)^{-1}$ on $\widetilde{\Omega}$. By Lemma \ref{lem-dTq-uniform-bound}, it is uniformly bounded on the dense absolutely continuous \(L^1\)-ball. Due to the continuity and invertibility of \(\mu \mapsto {\rm D}T_\mu\) in the operator norm, $\|({\rm D}T_\mu)^{-1}\|$ is locally bounded on $\widetilde{\Omega}$. Together with the weak$^*$ compactness of $\widetilde{\Omega}$ (Lemma \ref{lem-bana-alo}), this implies that $\|({\rm D}T_\mu)^{-1}\|$ attains its maximum. Thus, there exists $K > 0$ such that $\sup_{\mu\in \widetilde{\Omega}} \|({\rm D}T_\mu)^{-1}\| \le K < \infty$.

\end{proof}

Finally, we give the uniform local Lipschitz stability result for $L^1$-bounded sequences in $E$.

\begin{thm}\label{con-thm-unif-bound-unboul2}
Let $\Omega:=\{q_k\}\subset E$ be bounded in $L^1[0,1]$ and $\{p_k\}\subset E$. There exist uniform constants $r=r(\Omega)>0$ and $L=L(\Omega)>0$ such that if
\begin{equation}\label{equ-pk-qk-suf-small}
\|\sigma(p_k) - \sigma(q_k)\|_{S} < r,\ \forall\ k\geq 1,
\end{equation}
then
$$
\|p_k - q_k\|_{L^2}\leq L \|\sigma(p_k) - \sigma(q_k)\|_{S},\ \forall\ k \ge 1
$$
and $\{p_k\}$ is bounded in $L^1[0,1]$.
\end{thm}

\begin{proof}
Since $\{q_k\}$ is bounded in $L^1[0,1]$, there exists a constant $M>0$ such that $\|q_k\|_{L^1} \leq M$ for all $k$.
Define the enlarged weak$^*$ compact set
$$
\widetilde{\Omega} := \{\mu \in \mathcal{M}^e : \|\mu\|_{{\bf V}} \le M + 1\}.
$$
By Lemma \ref{lem-Dmu-properties}, there exists a constant $K > 0$ such that
$
\sup_{\mu \in \widetilde{\Omega}} \|{\rm D}T_\mu^{-1}\| \le K.
$
And there exists a constant $\delta > 0$ such that for any $\mu_1, \mu_2 \in \widetilde{\Omega}$ satisfying $\|\mu_1-\mu_2\|_{\bf V} < \delta$, we have
\begin{equation}\label{equ-unform-cons-dTmu}
\|{\rm D}T_{\mu_1} - {\rm D}T_{\mu_2}\| \le (2K)^{-1}.
\end{equation}
Now, let $\rho_0 := \min\{\delta/2, 1\}$. For any $\eta \in E$ with $\|\eta\|_{L^2} \le \rho_0$, since $\|\eta\|_{L^1} \le \|\eta\|_{L^2} \le \rho_0 < \delta$, we have
$$
\|\mu_{q_k + \eta} - \mu_{q_k}\|_{\bf V} = \|\mu_{\eta}\|_{\bf V} = \|\eta\|_{L^1} <\delta,
$$
where ${\rm d}\mu_{q_k + \eta}=(q_k + \eta){\rm d}x$, ${\rm d}\mu_{q_k}=q_k{\rm d}x$ and ${\rm d}\mu_{\eta}=\eta{\rm d}x$. Thus, both measures $\mu_{q_k + \eta}$ and $\mu_{q_k}$ belong to $\widetilde{\Omega}$. Applying \eqref{equ-unform-cons-dTmu}, we obtain
\begin{equation}\label{eq:proof-uni-cont}
\|{\rm D}T_{\mu_{q_k+\eta}} - {\rm D}T_{\mu_{q_k}}\|=\|{\rm d}T_{q_k+\eta} - {\rm d}T_{q_k}\| \le (2K)^{-1}, \ \forall\ k \geq 1.
\end{equation}

Let
\begin{equation}\label{equ-Tqkteak-Tpk}
T(q_k + \eta_k) = T(p_k) = T(q_k) + \xi_k,
\end{equation}
where $\eta_k = p_k - q_k$ and $\xi_k = \sigma(p_k) - \sigma(q_k)$.
By the differentiability of $T$, the Taylor expansion at $q_k$ gives
$$
T(q_k + \eta) = T(q_k) + \mathrm{d}T_{q_k}\eta + N_{q_k}(\eta),
$$
where
$
N_{q_k}(\eta)= \int_0^1 (\mathrm{d}T_{q_k+t\eta} - \mathrm{d}T_{q_k})\eta \,\mathrm{d}t
$
is the remainder term. Therefore, \eqref{equ-Tqkteak-Tpk} is equivalent to the fixed-point problem
$$
\eta = (\mathrm{d}T_{q_k})^{-1}\xi_k - (\mathrm{d}T_{q_k})^{-1}N_{q_k}(\eta) := \Upsilon_k(\eta).
$$
Set $r = \rho_0/(2K)$. By \eqref{equ-pk-qk-suf-small}, we have $\|\xi_k\|_S \le \rho_0/(2K)$ uniformly for all $k \ge 1$. Then for any $\eta \in B_{\rho_0} := \{\eta \in E : \|\eta\|_{L^2} \le \rho_0\}$, by the Mean Value Inequality and \eqref{eq:proof-uni-cont},
\begin{align*}
\|\Upsilon_k(\eta)\| &\leq K \|\xi_k\|_S + K \sup_{0<t<1} \|\mathrm{d}T_{q_k+t\eta} - \mathrm{d}T_{q_k}\| \cdot \|\eta\|_{L^2}\\
&\leq K \frac{\rho_0}{2K} + K \frac{1}{2K} \rho_0 = \rho_0.
\end{align*}
Thus $\Upsilon_k$ maps $B_{\rho_0}$ into itself. Moreover, for any $\eta_1, \eta_2 \in B_{\rho_0}$, again by \eqref{eq:proof-uni-cont},
\begin{align*}
\|\Upsilon_k(\eta_1) - \Upsilon_k(\eta_2)\|
&= \| (\mathrm{d}T_{q_k})^{-1} (N_{q_k}(\eta_1) - N_{q_k}(\eta_2)) \| \\
&\leq K \sup_{0<t<1} \|\mathrm{d}T_{q_k+t\eta_1+(1-t)\eta_2} - \mathrm{d}T_{q_k}\| \cdot \|\eta_1 - \eta_2\|_{L^2} \\
&\leq K \cdot \frac{1}{2K} \|\eta_1 - \eta_2\|_{L^2} = \frac{1}{2}\|\eta_1 - \eta_2\|_{L^2}.
\end{align*}
Hence, $\Upsilon_k$ is a strict contraction mapping on $B_{\rho_0}$. By the Banach fixed-point theorem, there exists a unique $\eta^*_k \in B_{\rho_0}$ solving $T(q_k + \eta) = T(q_k) + \xi_k$, and it satisfies $\|\eta^*_k\|_{L^2} \leq 2K \|\xi_k\|_S$.

Since $T$ is injective on the even subspace $E$, the global solution to $T(x) = T(q_k) + \xi_k$ is unique. Since $p_k = q_k + \eta_k$ is a global solution and $q_k + \eta^*_k$ is a local solution, we must have $\eta_k = \eta^*_k$. Therefore,
\begin{equation}\label{equ-pk-qk-unfor-bound}
\|p_k - q_k\|_{L^2} = \|\eta_k\|_{L^2} \leq 2K \|\xi_k\|_S=2K\|\sigma(p_k) - \sigma(q_k)\|_{S}, \ \forall\ k\geq 1.
\end{equation}
Setting $L = 2K$, we obtain the desired inequality.
Moreover, since $\|p_k\|_{L^1} \leq \|p_k - q_k\|_{L^1} + \|q_k\|_{L^1} \leq \|p_k - q_k\|_{L^2} + M$, the sequence $\{p_k\}$ is uniformly bounded in $L^1[0,1]$.
\end{proof}

\bigskip

\bigskip
\section{The uniqueness and stability result}\label{sec:uniq-stab}
\medskip

This section establishes the uniqueness result Theorem \ref{thm-uni} for the eigenvalue problem of MDE \eqref{equ-mde-eigenva} with even potentials.
Based on Theorem \ref{thm-uni}, we further obtain Theorem  \ref{thm-two-spec-poten}, which shows that two spectral sets uniquely determine the general potential of S-L problems in the measure space.
We also establish the uniform Lipschitz continuity of the inverse spectral mapping (Theorem \ref{thm-unif-bound-unboul2}), which is an improvement of Theorem \ref{con-thm-unif-bound-unboul2}.

For any $\mu\in\mathcal{M}$, under the Dirichlet boundary condition, we have $\sigma(\mu)=\sigma(\mu+c_1\Delta_0+c_2\Delta_1)$, where $c_1,\ c_2\in \mathbb{R}$, and both $\Delta_0$ and $\Delta_1$ are defined in \eqref{heaviside-0} and \eqref{heaviside-mu}, respectively. Therefore, we consider only those measures that have no point mass at the endpoints. That is, we consider \eqref{equ-mde-eigenva} with
$\mu\in\mathcal{M}_{0}$ defined as
\begin{equation}\label{def-mathM0}
\mathcal{M}_{0}:=\{\mu\in\mathcal{M}:\ \mu(\{0\})=\mu(\{1\})=0\}.
\end{equation}
We first consider even measures without point mass at the endpoints, i.e.,
 $\mu\in\mathcal{M}_{0}^e$ defined as
\begin{equation}\label{def-mathM0E}
\mathcal{M}_{0}^e:=\{\mu\in\mathcal{M}:\ \mu\ \text{is\ even},\ \mu(\{0\})=\mu(\{1\})=0\}.
\end{equation}

\begin{lem}\label{lem-unique-du}
Let $\mu_{1},\ \mu_{2}\in \mathcal{M}_{0}^e$. If $\sigma(\mu_{1})=\sigma(\mu_{2}),$ then
$\int_0^1 \mathrm{d}(\mu_{1}-\mu_{2})(x)=0$ and $\rho_1-\rho_2=(\mu_1-\mu_2)'\in E,$ where $E$ denotes the even subspace of $L^2[0,1]$ defined in \eqref{equ-def-E}.

\end{lem}

\begin{proof}

According to Lemma \ref{lem-asym-eigenpair}, the $n$-th eigenvalue of  \eqref{equ-mde-eigenva} with potential $\mu_{j}$ has the following asymptotic expansion
\begin{equation}\label{equ-asy-eigenv-meas}
\lambda_{n}(\mu_{j})=n^{2}\pi^{2}+\int_{0}^{1}[1-\cos(2n\pi x)]{\rm d}\mu_{j}(x)+O\left(\frac{1}{n}\right),\ n\to \infty,\ j=1,\ 2,
\end{equation}
where  $\left|O\left(\frac{1}{n}\right)\right|\leq\frac{M}{n},\ M=M(\|\mu_{1}\|_{\bf V},\|\mu_{2}\|_{\bf V}).$

Set $\mu=\mu_{1}-\mu_{2}$ and $a_n=\int_0^1\cos(2n\pi x) {\rm d}\mu(x),\ n=0,\ 1,\cdots$.
Since $\sigma(\mu_{1})=\sigma(\mu_{2})$, it follows from \eqref{equ-asy-eigenv-meas} that for sufficiently large $n>N_0$,
\begin{equation}\label{equ-ays-meas-res}
\int_0^1 [\cos(2n\pi x) - 1] {\rm d}\mu(x) = O\left(\frac{1}{n}\right),
\end{equation}
i.e., $a_0-a_n=O\Bigl(\frac1n\Bigr):=\varepsilon_n$ for $n\ge N_0$.

Let $K_N$ be the standard Fej\'er kernel of period $1$ (see \cite[p.~12]{Kat2004}):
$$K_N(x)=\sum_{j=-N}^N\Bigl(1-\frac{|j|}{N+1}\Bigr)e^{2\pi ijx}
      =\frac{1}{N+1}\left(\frac{\sin((N+1)\pi x)}{\sin(\pi x)}\right)^2.$$
It satisfies
$K_N(x)\ge0,\ \int_0^1K_N(x)dx=1$ and $K_N(0)=N+1.$
On one hand, by the classical Fej\'er convergence theorem for measures (see \cite[Theorem~2]{mor2004}), and the fact that $\mu(\{0\})=\mu(\{1\})=0$, we have 
\begin{equation}\label{equ-fej-con}
\lim_{N\to\infty}\int_0^1\frac{K_N(x)}{N}{\rm d}\mu(x)=\mu(\{0\})+\mu(\{1\})=0.
\end{equation}
On the other hand, for the even measure $\mu$ we have $\widehat\mu(j)=a_j$ and $a_{-j}=a_j$, where $\widehat\mu(j)$ denotes the F-S coefficient of $\mu$.  Hence,
\begin{equation}\label{equ-int-fejer-ker-mu}
\begin{aligned}
\int_0^1K_N(x){\rm d}\mu(x)
&=\sum_{j=-N}^N\Bigl(1-\frac{|j|}{N+1}\Bigr)a_j
 = a_0+2\sum_{j=1}^N\Bigl(1-\frac{j}{N+1}\Bigr)a_j\\
&= a_0+2\sum_{j=1}^{N_0-1}\Bigl(1-\frac{j}{N+1}\Bigr)a_j
+2\sum_{j=N_0}^N\Bigl(1-\frac{j}{N+1}\Bigr)a_0
 -2\sum_{j=N_0}^N\Bigl(1-\frac{j}{N+1}\Bigr)\varepsilon_j.
\end{aligned}
\end{equation}
The third term equals
$$2a_0\sum_{j=N_0}^N \left(1-\frac{j}{N+1}\right)
      =2a_0\cdot\frac{(N-N_0+1)(N+2-N_0)}{2(N+1)} = a_0N + O(1).$$
The fourth term is bounded by $2\sum_{j=N_0}^N\frac{M}{j}=O(\log N)$.
Thus,
\begin{equation}\label{equ-int-Phi-mu}
\int_0^1K_N(x){\rm d}\mu(x)= a_0+2\sum_{j=1}^{N_0-1}\Bigl(1-\frac{j}{N+1}\Bigr)a_j+a_0N+O(\log N)+O(1).
\end{equation}
Dividing \eqref{equ-int-Phi-mu} by $N$ and letting $N\to\infty$ gives
\begin{equation}\label{equ-int-fejer-dmu}
\frac{1}{N}\int_0^1K_N(x){\rm d}\mu(x)\to a_0.
\end{equation}
Comparing \eqref{equ-int-fejer-dmu} with \eqref{equ-fej-con} yields $a_0=0$, i.e.,
$
\int_0^1 {\rm d}\mu_1 = \int_0^1 {\rm d}\mu_2.
$

Together with \eqref{equ-ays-meas-res}, by the Riesz-Fischer theorem (see \cite[Theorem~9.3.2]{CB2000}), there exists $f \in E$ such that
$$f(x) = 2\sum_{n=1}^\infty a_n \cos(2n\pi x).$$
Define $\widetilde{\mu}=\mu-\mu_f$, where ${\rm d}\mu_f=f{\rm d}x$.
Then $\widetilde{\mu}$ is an even measure and satisfies $\widetilde{\mu}(\{0\})=\widetilde{\mu}(\{1\})=0$. Furthermore, it holds that
$$
\int_0^1\cos(2n\pi x){\rm d}\widetilde{\mu}(x)=a_n-\int_0^1\cos(2n\pi x)f(x){\rm d}x=a_n-a_n=0,\ n\ge1,$$
and $\int_0^1 {\rm d}\widetilde{\mu}=a_0-\int_0^1 f(x){\rm d}x=0$.
Since $\widetilde{\mu}$ is even, its sine coefficients vanish as well. Hence all exponential F-S coefficients of $\widetilde{\mu}$ are zero.
Since $\widetilde{\mu}(\{0\}) = \widetilde{\mu}(\{1\}) = 0$, we can identify $\widetilde{\mu}$ with a measure on the circle $\mathbb{T}$ with no mass at the origin, see Section 7 for more detail. By the uniqueness theorem for F-S transforms of finite Borel measures on the circle and  the evenness of $\mu$, we conclude that $\widetilde{\mu}=0$, i.e., $\mu=\mu_f$. Therefore $\rho_1-\rho_2\in E$.

\end{proof}

We now prove that, in the measure space $\mathcal{M}_{0}^e$, an even potential without atom at endpoints is uniquely determined by a single Dirichlet spectrum.

\begin{thm}\label{thm-uni}
Let $\mu_{1},\ \mu_{2}\in\mathcal{M}_{0}^e$ be such that $\sigma(\mu_{1})=\sigma(\mu_{2})$ for \eqref{equ-mde-eigenva}, where $\mathcal{M}_{0}^e$ is defined as in \eqref{def-mathM0E}. Then $\mu_{1}=\mu_{2}$.
\end{thm}
\begin{proof}
Without loss of generality we assume that
$ \int_{0}^{1}{\rm d}\mu_{1}=\int_{0}^{1}{\rm d}\mu_{2}=0.$
Otherwise, replace
$\mu_j $ by $ \tilde{\mu}_j = \mu_j - \ell\int_0^1 {\rm d}\mu_j,\ j=1,2 $. By Lemma \ref{lem-unique-du}, we still have
$$
\sigma(\tilde{\mu}_1) = \sigma(\tilde{\mu}_2).
$$
Therefore, in the sequel we assume that
\begin{equation}
\mu_{1},\ \mu_{2}\in\mathcal{M}_{0}^e,\ \sigma(\mu_{1})=\sigma(\mu_{2}),\
\int_{0}^{1}{\rm d}\mu_{1}=\int_{0}^{1}{\rm d}\mu_{2}=0.
\end{equation}

Let $H(x,t)$ be the standard Sobolev kernel on $[0,1]\times(0,1)$, i.e.,
$$H(x,t)=\frac{c}{t}\left\{\aligned
& \exp\left({\frac{x^{2}}{x^{2}-t^{2}}}\right),\qquad& |x|<t,\\
& 0,\qquad& |x|\geq t.
\endaligned\right.$$
where $c$ is a constant such that $\int_{\mathbb{R}}H(x,t) {\rm d}x=1$.
Define
$$p(x,t)=(H*\mu_{1})(x,t),\ q(x,t)=(H*\mu_{2})(x,t).$$
Then $p(\cdot,t)$ and $q(\cdot,t)$ are continuous and even functions on $[0,1]$. Taking $t_{n}=1/n$, denote $p_{n}$ and $q_{n}$ by
$$p_{n}(x)=p(x,t_n)\ \text{and}\ q_{n}(x)=q(x,t_n),\ n\geq 1,$$
respectively. By property $(ii)$ in Appendix, $\mu_{p(\cdot,t)}$ and $\mu_{q(\cdot,t)}$ converge weakly$^*$ to $\mu_1$ and $\mu_2$, respectively, as $t \to 0^+$. Hence, by Lemma \ref{lem-mde-eigen-pro} $(ii)$, it holds that
\begin{equation}\label{equ-con-lam-pq-mu12}
\lambda_{n}^p(t) \to \lambda_n(\mu_1), \ \lambda_{n}^q(t) \to \lambda_n(\mu_2), \ t \to 0^+,\ n \geq 1,
\end{equation}
where $\lambda_{n}^p(t)$ and $\lambda_{n}^q(t)$ are the $n$-th eigenvalues of \eqref{equ-mde-eigenva} with potentials $\mu_{p(\cdot,t)}$ and $\mu_{q(\cdot,t)}$, respectively.

Set $d(x,t) = p(x,t) - q(x,t)$ for $t > 0$, $ d(x,0) = \rho_1 -\rho_2$, and
\begin{equation}\label{def-alphn-unq}
\alpha_n(t) = \int_0^1 d(x,t) \cos(2n\pi x) {\rm d}x,\ n \geq 0,\ t \in [0, 1],
\end{equation}
where $\rho_1=\mu_1'$ and $\rho_2=\mu'_2$.
By property $(v)$ in Appendix, $\alpha_n(t)$ is continuous on $(0,\infty)$. Since Lemma \ref{lem-unique-du} and property $(iv)$ in Appendix imply that $d(\cdot,t)\to d(\cdot,0)$ in $L^2[0,1]$, we have $\alpha_n(t)\rightarrow \alpha_n(0)$. Hence $\alpha_n(t)$ is continuous on $[0,1]$.
Since $d(\cdot, t) \in L^2[0,1]$ and is even for all $t \geq 0$, Parseval's identity yields
\begin{equation}
|\alpha_0(t)|^2+2\sum_{n=1}^\infty |\alpha_n(t)|^2 = \int_0^1 |d(x, t)|^2 {\rm d}x =: D(t),\ t \geq 0.
\end{equation}
Since $d_0 = d(x, 0) \in L^2[0, 1]$, we have $H * d_0 \to d_0$ in $L^2[0, 1]$ by property $(iv)$ in Appendix. Hence
$$D(t) = \int_0^1 |H * d_0|^2 {\rm d}x = \|d(\cdot, t)\|_{2}^2 \to \|d_0\|_{2}^2 = D(0),\ t \to 0^+.$$
By property $(v)$ in Appendix, \(D(t)\) is continuous on \((0,\infty)\).
Therefore, $D(t)$ is continuous on $[0, 1]$. Then, it follows from Dini Theorem that the function series $\sum\limits_{n=1}^\infty |\alpha_n(t)|^2$ converges uniformly on $[0, 1]$.

Replace $p$ and $q$ by $\widetilde{p} = p - \int_0^1 p{\rm d}x$ and $\widetilde{q} = q - \int_0^1 q{\rm d}x$, respectively. Since
$$\int_0^1 p(x, t){\rm d}x \to \int_0^1 {\rm d}\mu_1 = 0,\ \int_0^1 q(x, t){\rm d}x \to \int_0^1 {\rm d}\mu_2 = 0$$
as $t \to 0^+$, we have $\widetilde{p} ,\ \widetilde{q} \in E \subset L^2[0, 1]$ converging weakly$^*$ to $\rho_1$ and $\rho_2$, respectively. Therefore, without loss of generality, we may assume that $p(\cdot, t),\ q(\cdot, t) \in E \subset L^2[0, 1]$ with $\int_0^1 p(x, t){\rm d}x = \int_0^1 q(x, t){\rm d}x = 0$ converge weakly$^*$ to $\rho_1,\ \rho_2$ as $t \to 0^+$, respectively.

Again by Lemma \ref{lem-asym-eigenpair}, for sufficiently large $N$ and $n>N$, we have
\begin{align*}
\lambda^p_{n}(t) &= n^2 \pi^2 - \int_0^1 p(x, t) \cos(2n\pi x) {\rm d}x + O \left( \frac{1}{n} \right),\\
\lambda^q_{n}(t) &= n^2 \pi^2 - \int_0^1 q(x, t) \cos(2n\pi x) {\rm d}x + O \left( \frac{1}{n} \right),
\end{align*}
where $\left|O(1/n)\right|\leq \frac{M}{n},\ M=M(\|\mu_{1}\|_{\bf V},\|\mu_{2}\|_{\bf V})$.
Hence, by the definition \eqref{def-alphn-unq} of $\alpha_n(t)$, there holds
\begin{equation}\label{equ-lam1n-lam2n-asy}
\lambda^p_{n}(t)-\lambda^q_{n}(t)=\int_{0}^{1}(q-p)\cos(2n\pi x){\rm d}x+O\left(\frac{1}{n}\right)=-\alpha_n(t)+O\left(\frac{1}{n}\right).
\end{equation}
Given arbitrary $\varepsilon>0$, since $\sum\limits_{n=1}^{\infty}|\alpha_n(t)|^{2}$  converges uniformly on $t\in[0,1]$, there exists sufficiently large $N$ such that
$\sum\limits_{n\geq N}|\alpha_n(t)|^{2}<\varepsilon$ for all $t\in[0,1]$ and $\sum\limits_{n\geq N}^{\infty}\left(\frac{M}{n}\right)^2<\varepsilon$.

Since $\int_{\mathbb R}H(x,t)\,{\rm d}x=1$, we have
$$
\|p(\cdot,t)\|_{L^1}\le2\|\mu_1\|_{\bf V},\
\|q(\cdot,t)\|_{L^1}\le2\|\mu_2\|_{\bf V},\ \forall\ t>0.
$$
Set
$$
\Omega:=\{w\in E:\|w\|_{L^1}\le2(\|\mu_1\|_{\bf V}+\|\mu_2\|_{\bf V})\}.
$$
Then $\Omega$ is bounded in $L^1[0,1]$, and
$p(\cdot,t),q(\cdot,t)\in\Omega$ for all $t\in(0,1)$.
Let $$\|\sigma_1(t)-\sigma_2(t)\|_{S}^{2}=\sum_{n<N}|\lambda^p_{n}(t)-\lambda^q_{n}(t)|^{2}+\sum_{n\geq N}|\lambda^p_{n}(t)-\lambda^q_{n}(t)|^{2},$$ where $\sigma_1(t)=\sigma(p(\cdot,t))$ and $\sigma_2(t)=\sigma(q(\cdot,t))$. By \eqref{equ-lam1n-lam2n-asy}, the second term satisfies
\begin{equation}
\sum\limits_{n\geq N}|\lambda^p_{n}(t)-\lambda^q_{n}(t)|^{2}\leq 2\sum\limits_{n\geq N}^{\infty}|\alpha_n(t)|^{2}+2\sum\limits_{n\geq N}^{\infty}\left(\frac{M}{n}\right)^2,
\end{equation}
which is sufficiently small.
And by \eqref{equ-con-lam-pq-mu12}, there exists sufficiently small $\delta>0$ such that the first term, namely $\sum\limits_{n<N}|\lambda^p_{n}(t)-\lambda^q_{n}(t)|^{2}$,
is sufficiently small for $t\in(0,\delta)$.
Applying Theorem \ref{con-thm-unif-bound-unboul2} to $\Omega$, for all sufficiently small $t>0$, there exists $L=L(\Omega)$ such that
\begin{equation}\label{equ-pt-qt-l2-norm}
\begin{split}
&\|p(\cdot,t)-q(\cdot,t)\|_{L^{2}}^{2}\leq L\|\sigma_1(t)-\sigma_2(t)\|_{S}^{2}\\
&=L\sum_{n<N}|\lambda^p_{n}(t)-\lambda^q_{n}(t)|^{2}+L\sum_{n\geq N}|\lambda^p_{n}(t)-\lambda^q_{n}(t)|^{2}.
\end{split}
\end{equation}
Therefore, \eqref{equ-pt-qt-l2-norm} implies
$$\|p(\cdot,t)-q(\cdot,t)\|_{L^{2}}\to 0,\ t\to 0^+.$$
Since $\mu_p$ and $\mu_q$ respectively converge weakly$^{*}$ to $\mu_1$ and $\mu_2$, it follows that $\mu_1=\mu_2$.
\end{proof}

We now prove that  Dirichlet and Neumann-Dirichlet spectra can determine the potential of S-L problems in $\mathcal{M}_0$.

\begin{thm}\label{thm-two-spec-poten}
Let $\mu_1, \mu_2 \in \mathcal{M}_0$, where $\mathcal{M}_0$ is defined as in \eqref{def-mathM0}. If
\begin{equation}\label{equ-singD-singmaND}
\sigma_D(\mu_1) = \sigma_D(\mu_2), \quad \sigma_{ND}(\mu_1) = \sigma_{ND}(\mu_2),
\end{equation}
then $\mu_1 = \mu_2$. Here $\sigma_D(\mu)$ and $\sigma_{ND}(\mu)$ respectively denote the spectra of
$$
- {\rm d}y^{\bullet} + y\mathrm{d}\mu = \lambda y\,\mathrm{d}x, \ y(0) = 0 = y(1),
$$
and
$$
- {\rm d}y^{\bullet} + y\mathrm{d}\mu = \gamma y\,\mathrm{d}x, \ y^{\bullet}(0) = 0 = y(1).
$$
\end{thm}
\begin{proof}
For $\mu$, we define its even extension \(\tilde{\mu}\) to \([-1,1]\) as follows
\[
\tilde{\mu}(Y):=
\mu(Y\cap(0,1])+\mu\bigl((-Y)\cap(0,1]\bigr)
+\mu(\{0\})\,\Delta_0(Y),\
\Delta_0(Y) =
\begin{cases}
1, & 0 \in Y, \\
0, & 0 \notin Y,
\end{cases}
\]
where $Y\subset[-1,1]$ is a Borel set.
Since $\mu(\{0\})=0$, the extension $\tilde{\mu}$ has no point mass
at $x=0$. Hence,
the Dirichlet spectrum of $\tilde{\mu}$ is given by
$$
\sigma_D(\tilde{\mu}) = \{\sigma_{ND}(\mu), \sigma_D(\mu)\}.
$$
Therefore, the condition \eqref{equ-singD-singmaND} implies
$$
\sigma_D(\tilde{\mu}_1) = \sigma_D(\tilde{\mu}_2).
$$

To apply Theorem \ref{thm-uni}, which is established on the interval $[0,1]$, we use the affine transformation $\tau(x) = \frac{x+1}{2}$ to map $[-1,1]$ onto $[0,1]$. Under this transformation, $\tilde{\mu}_j$ ($j=1,2$) become the pushforward measures $\nu_j = 2\tau_{\#}\tilde{\mu}_j$, where $\tau_{\#}$ denotes the pushforward of a measure under $\tau$, and the corresponding eigenvalues are multiplied by $4$, i.e., $\sigma_D(\nu_j) = 4\sigma_D(\tilde{\mu}_j)$. Then applying Theorem \ref{thm-uni} gives $\tau_{\#}\tilde{\mu}_1 = \tau_{\#}\tilde{\mu}_2$. Since $\tau_{\#}$ is injective, it follows that $\tilde{\mu}_1 = \tilde{\mu}_2$, i.e., $\mu_1 = \mu_2$.

\end{proof}

\begin{rem}
If $\mu_1, \mu_2 \in \mathcal{M}$ are absolutely continuous measures as defined in \eqref{equ-def-ac-mea}, Theorem \ref{thm-uni} and Theorem \ref{thm-two-spec-poten} are precisely the classical Borg results \cite[Satz~P]{Borg} and \cite[p.~69]{Borg}, respectively. Moreover, when $\mu_1'=\rho_1,\ \mu_2'=\rho_2$ and $\rho_1,\ \rho_2\in L^2$, Theorem \ref{thm-uni} coincides with \cite[Theorem~3.3]{PT1987}.
\end{rem}

Finally, using Theorem \ref{thm-uni}, we extend the result of Theorem \ref{con-thm-unif-bound-unboul2} to the following uniform Lipschitz continuity.

\begin{thm}\label{thm-unif-bound-unboul2}
Let $\Omega\subset E$ be bounded in $L^{1}[0,1]$, which is allowed to be unbounded in $L^{2}[0,1]$. Then there exists $L=L(\Omega)>0$ such that
$$
\|q_{2}-q_{1}\|_{L^{2}}\leq L\|\sigma(q_{2})-\sigma(q_{1})\|_{S},\ q_{1},\ q_{2} \in\Omega.
$$
\end{thm}

\begin{proof}
Define the nonlinear remainder $R(\mu)$ for $\mu \in \mathcal{M}^e$ as
$$
R(\mu) := \left(0, r_n(\mu): n\ge1\right), \quad r_n(\mu) = \lambda_n(\mu) - n^2\pi^2 - \int_0^1 \mathrm{d}\mu + \int_0^1 \cos(2n\pi x) \,\mathrm{d}\mu(x).
$$
By Lemma \ref{lem-asym-eigenpair}, for sufficiently large $N$ and $n>N$, there exists $C(B)>0$ such that $|r_n(\mu)| \le C(B)/n$ on $K_B = \{\mu \in \mathcal{M}^e: \|\mu\|_{\mathbf{V}} \le B\}$, where $B$ is the $L^1$-bound of $\Omega$.
By Lemma \ref{lem-mde-eigen-pro} $(ii)$, for $n\leq N$, $r_n(\mu)$ is continuous with respect to the weakly$^*$ topology. Thus $R: K_B \to \mathbb{R} \times \ell^2$ is continuous with respect to the weakly$^*$
topology and uniformly bounded on the $L^1$-bounded set $\Omega$. For $\mu_q$ with $q \in E$ and $\mu_q'=q$, we have
\begin{equation}\label{eq:7}
T(q) = \mathrm{d}T_0 q + R(\mu_q).
\end{equation}

Suppose, on the contrary, that the statement fails. Then we can choose sequences $\{q_j\}, \{p_j\} \subset \Omega$, and let $h_j = q_j - p_j \neq 0$, such that
\begin{equation}\label{equ-Tqjpj-hj}
\varepsilon_j := \frac{\|T(q_j) - T(p_j)\|_S}{\|h_j\|_{L^2}} \longrightarrow 0.
\end{equation}
Applying \eqref{eq:7}, we obtain
$$
T(q_j) - T(p_j) = \mathrm{d}T_0 h_j + R(\mu_{q_j}) - R(\mu_{p_j}).
$$
Hence
$$
h_j = (\mathrm{d}T_0)^{-1}(T(q_j) - T(p_j)) - (\mathrm{d}T_0)^{-1}(R(\mu_{q_j}) - R(\mu_{p_j})),
$$
and
\begin{equation}\label{inequ-hj-dT0}
\|h_j\|_{L^2}
\le \|(\mathrm{d}T_0)^{-1}\| \left( \|T(q_j) - T(p_j)\|_S
+ \|R(\mu_{q_j}) - R(\mu_{p_j})\|_S \right).
\end{equation}
Since $\mu_{q_j}, \mu_{p_j} \in K_B$, we have $\|R(\mu_{q_j}) - R(\mu_{p_j})\|_S \le 2\sup_{\mu_q \in K_B}\|R(\mu_q)\|_S$, which is bounded due to $|r_n(\mu)| \le C(B)/n$. This, together with \eqref{equ-Tqjpj-hj}, yields
$$
\|h_j\|_{L^2} \le \|(\mathrm{d}T_0)^{-1}\| \left( \varepsilon_j \|h_j\|_{L^2} + 2\sup_{\mu_q \in K_B}\|R(\mu_q)\|_S \right).
$$
Hence $\{h_j\}$ is bounded in $L^2$, which implies $T(q_j) - T(p_j) \to 0$ in $S$ by \eqref{equ-Tqjpj-hj}. Set $\mu_{q_j} \xrightarrow{w^*} \mu_0$ and $\mu_{p_j} \xrightarrow{w^*} \nu_0$ in $K_B$, then we obtain $\sigma(\mu_0) = \sigma(\nu_0)$ by Lemma \ref{lem-mde-eigen-pro} $(ii)$.
Since $\{h_j\}$ is bounded in $L^2$, there exists a subsequence converging weakly in $L^2$ to some $h \in L^2[0,1]$.
For convenience, we denote the subsequence again by  $h_j$. Hence $(\mu_0 - \nu_0)' = h$. This implies $\mu_0(\{0\}) = \nu_0(\{0\})$ and $\mu_0(\{1\}) = \nu_0(\{1\})$.
Let $\tilde{\mu}_0 = \mu_0 - \mu_0(\{0\})\Delta_0 - \mu_0(\{1\})\Delta_1$  and $\tilde{\nu}_0 = \nu_0 - \nu_0(\{0\})\Delta_0 -\nu_0(\{1\})\Delta_1$. Then $\tilde{\mu}_0, \tilde{\nu}_0 \in \mathcal{M}_0^e$. Since point masses at endpoints do not affect the Dirichlet spectrum, we have $\sigma(\tilde{\mu}_0) = \sigma(\mu_0) = \sigma(\nu_0) = \sigma(\tilde{\nu}_0)$. Therefore, Theorem \ref{thm-uni} yields $\tilde{\mu}_0 = \tilde{\nu}_0$, which consequently implies $\mu_0 = \nu_0$.

Consequently, by the weak$^*$ continuity of $R$, we have $R(\mu_{q_j}) - R(\mu_{p_j}) \to 0$. Using \eqref{inequ-hj-dT0} yields $h_j \to 0$ in $L^2$. More importantly, by Lemma \ref{lem-Dmu-properties}, it holds that
\begin{equation}\label{equ-pj+thj-mu-conti-unf}
\sup_{0 \le t \le 1} \|{\rm D}T_{\mu_{p_j+th_j}} - {\rm D}T_{\mu_0}\| \longrightarrow 0,
\end{equation}
where $\mu_{p_j + th_j} = (1-t)\mu_{p_j} + t\mu_{q_j}$.
Together with the Taylor expansion at $p_j$, we have
$$
T(q_j) - T(p_j) = {\rm D}T_{\mu_0} h_j + o(\|h_j\|_{L^2}).
$$
Since the extended operator ${\rm D}T_{\mu_0}: E \to \mathbb{R}\times\ell^2$ is a bounded linear isomorphism by Lemma \ref{lem-Dmu-properties}, we have
$$
\| T(q_{j}) - T(p_{j})\|_{S}\geq \left(\| {\rm D}T_{\mu_0}^{-1}\|^{-1} - o(1)\right)\| h_{j}\|_{L^{2}},
$$
which strictly contradicts $\varepsilon_{j}\to 0$.

\end{proof}

\bigskip

\bigskip

\section{The existence of measure potential}\label{sec:exist}
\medskip

In this section, we study the following problem: for which sequence $A :=\{a_n : n \geq 1\}$ of real numbers does
\begin{equation}\label{equ-sigama}
\sigma = \{c+ n^2\pi^2 + a_n: n \geq 1\}
\end{equation}
form a spectral sequence, or equivalently, for which $\{a_n\}$ does there exist a measure potential $\mu_A$ of \eqref{equ-mde-eigenva} such that $\sigma(\mu_A) = \sigma$, where $c \in \mathbb{R}$ is a fixed constant? We refer to such a sequence as a {\bf spectral component sequence}. Clearly, a necessary condition for such a sequence to be spectral is
\begin{equation}\label{equ-an-an1}
n^2\pi^2 + a_n < (n+1)^2\pi^2 + a_{n+1}, \ n \geq 1.
\end{equation}
Hence, we only consider the sequence $A := \{a_n : n \geq 1\}$ satisfying \eqref{equ-an-an1}.
Denote by $\mathfrak{F}[\mu]$ the F-S coefficient sequence $\{\widehat{\mu}(k)\}_{k \in \mathbb{Z}}$ of $\mu \in \mathcal{M}$, defined by
$$\widehat{\mu}(k) = \int_0^1 e^{-2\pi i k x} \, \mathrm{d}\mu(x), \ k \in \mathbb{Z}.$$
For $\mu \in \mathcal{M}^e$ defined as in \eqref{equ-def-wide-match-M0e}, its negative partial F-S coefficient sequence is given by
\begin{equation}
\widetilde{\mathfrak{F}}[\mu] = \{a_n : n \geq 1\}, \ a_n = -\langle \mathrm{d}\mu, \cos(2n\pi x) \rangle=-\int_0^1 \cos(2n\pi x)\mathrm{d}\mu.
\end{equation}
Define
\begin{equation}\label{equ-def-mathbbA}
\mathbb{A} := \{A : \exists\ \upsilon_A \in \mathcal{M}^e,\ A = \widetilde{\mathfrak{F}}[\upsilon_A]\},
\end{equation}
and
\begin{equation}\label{equ-A-adm-def}
\mathbb{A}_{\text{adm}} := \{A \in \mathbb{A} : n^2\pi^2 + a_n < (n+1)^2\pi^2 + a_{n+1}, \ n \geq 1\}.
\end{equation}

The main results of this section are twofold. First, we establish the existence of the measure potential, showing the necessary and sufficient condition (Theorem \ref{thm-exist}). This existence result applies to $\mathbb{A}_{\text{adm}}$. Second, we prove that the mapping from $\mathcal{M}^e$ to $\mathbb{R} \times \mathbb{A}$ is a bijection (Theorem \ref{thm-bij}).

\begin{thm}\label{thm-exist}
A number sequence $A := \{a_n : n \geq 1\}$ satisfying \eqref{equ-an-an1} is a spectral component sequence if and only if $A \in \mathbb{A}_{\text{adm}}$. More precisely, for every $A \in \mathbb{A}_{\text{adm}}$ and $c \in \mathbb{R}$, there exists $\mu_A \in \mathcal{M}^e$ such that $\sigma(\mu_A) = \{c + n^2\pi^2 + a_n : n \geq 1\}$, $c = \int_0^1 \mathrm{d}\mu_A$ and $(\mu_A - \upsilon_A)' \in E$.
Conversely, if $\{c + n^2\pi^2 + a_n : n \geq 1\}$ is a spectral sequence, then $A = \{a_n : n \geq 1\} \in \mathbb{A}_{\text{adm}}$.
\end{thm}

\begin{proof}
Without loss of generality, we may assume that $a_0:=\int_0^1 {\rm d}\upsilon_A=0$.  Otherwise, replace $\upsilon_A$ by $\upsilon_A-\ell\int_0^1 {\rm d}\upsilon_A$. Let
\begin{equation}
a_n = -\int_0^1 \cos(2n\pi x)\,\mathrm{d}\upsilon_A(x), \ n \geq 1.
\end{equation}
By Lemma \ref{lem-asym-eigenpair}, for sufficiently large $n$, there holds
\begin{equation}\label{equ-lamdn-upsilon-asym}
\lambda_n(\upsilon_A) = n^2\pi^2 + a_n + O\left(\frac{1}{n}\right),\
\left|O\left(\frac{1}{n}\right)\right| \leq \frac{M(\|\upsilon_A\|_{\bf V})}{n}.
\end{equation}
By Remark \ref{rem-l1-dense-meau}, we can choose $q_k \in E$ such that $\mu_k:= \mu_{q_k}=\int_0^x q_k{\rm d}x$ converges weakly$^*$
to $\upsilon_A$ as $k \to \infty$. Since $\int_0^1 q_k {\rm d}x \to \int_0^1 {\rm d}\upsilon_A = 0$, we may assume without loss of generality that $\int_0^1 q_k(x){\rm d}x = 0$ for all $k$, because we can replace $q_k$ by $q_k - \int_0^1 q_k(x){\rm d}x$. Therefore,
\begin{equation}\label{equ-lamd-qk-upsilon}
\lambda_n(q_k) = n^2\pi^2 + a_n^k + O_k\left(\frac{1}{n}\right) \to \lambda_n(\upsilon_A) = n^2\pi^2 + a_n + O\left(\frac{1}{n}\right),\ k \to \infty,
\end{equation}
and it also holds that
\begin{equation}\label{equ-ank-to-an}
a_n^k = -\int_0^1 \cos(2n\pi x)q_k(x)\mathrm{d}x \to -\int_0^1 \cos(2n\pi x)\mathrm{d}\upsilon_A(x) = a_n, \ k \to \infty.
\end{equation}
Clearly, $\Omega_1 := \{q_k : k \geq 1\}$ is bounded in $L^1[0,1]$ with bound $M(\Omega_1)$. This implies
\begin{equation}\label{equ-Ok-bound}
\left|O_k\left(\frac{1}{n}\right) \right|\leq \frac{M(\Omega_1)}{n}, \ \forall\ k\geq 1,
\end{equation}
and $\{a_n^k : n \geq 1\}$ is uniformly bounded for all $k \geq 1$. Therefore, we choose sufficiently large $N>0$ such that
\begin{equation}\label{equ-lamdN1-qk}
\lambda_{N}(q_k) = N^2\pi^2 + a_N^k + O_k\left(\frac{1}{N}\right) \leq N^2\pi^2 + a_N^k + \frac{M(\Omega_1)}{N} < (N+1)^2\pi^2 + a_{N+1}^k
\end{equation}
holds by \eqref{equ-Ok-bound},
\begin{equation}\label{equ-ank-an1k}
n^2\pi^2 + a_n^k < (n+1)^2\pi^2 + a_{n+1}^{k}, \ \forall\ n > N
\end{equation}
holds by the uniform boundedness of $\{a_n^k : n \geq 1\}$,
and for fixed $r>0$,
\begin{equation}\label{equ-Okn-r}
\sum_{n > N} \left|O_k\left(\frac{1}{n}\right)\right|^2 < r^2, \ \forall\ k \geq 1,
\end{equation}
is satisfied.
Together with $q_k \in E$ and $\{a_n^k : n \geq 1\} \in \ell^2$, \eqref{equ-lamdN1-qk} and \eqref{equ-ank-an1k}  imply that the sequence
$$
(\lambda_1(q_k),\ \ldots,\ \lambda_N(q_k),\ (N+1)^2\pi^2 + a_{N+1}^k,\ \ldots,\ n^2\pi^2 + a_n^k,\ n \geq N+2)
$$
is a spectral sequence in $S$ for every $k \geq 1$. By the onto property of the spectral mapping $T$ defined in \eqref{equ-def-spec-map} (\cite[Theorem~6.2]{PT1987}), there exists $p_k \in E$ such that
\begin{equation}\label{equ-sigm-pk}
\lambda_n(p_k) = \lambda_n(q_k), \ 1\leq n \leq N; \ \lambda_n(p_k) = n^2\pi^2 + a_n^k,\ n>N.
\end{equation}
Moreover,
\begin{equation}\label{equ-sig-pk-qk-r}
\|\sigma(p_k) - \sigma(q_k)\|_{\ell^2}^2 = \sum_{n > N} \left|O_k\left(\frac{1}{n}\right)\right|^2 < r^2, \ k \geq 1.
\end{equation}
By Theorem \ref{con-thm-unif-bound-unboul2}, $\{q_k-p_k\}$ is bounded in $L^2[0,1]$, and
$\{p_k\}$ is bounded in $L^1[0,1]$.

Subsequently, we will use the spectral shifting Theorem \ref{thm-gene-spect-shift} to shift $\sigma(p_k)$ to
\begin{equation}\label{equ-sigak}
\sigma^k = \{n^2\pi^2 + a_n^k : n \geq 1\}.
\end{equation}
Note that as $k \to \infty$, $\lambda_n^k: = n^2\pi^2 + a_n^k \to n^2\pi^2 + a_n$ and
\begin{equation}\label{equ-lamdqk-to}
\lambda_{N+1}(p_k) \to  (N+1)^2\pi^2 + a_{N+1},
\end{equation}
by \eqref{equ-lamd-qk-upsilon} and \eqref{equ-ank-to-an}.
Then by \eqref{equ-an-an1} and the boundedness of $\{a_n^k : n \geq 1\}$, there exists $\delta_0>0$ such that
\begin{equation}
\lambda_{n+1}^k - \lambda_n^k \geq \delta_0, \ 1 \leq n \leq N, \ \lambda_N^k \leq \lambda_{N+1}(p_k) - \delta_0
\end{equation}
for all sufficiently large $k$, say, for all $k \geq 1$ for the sake of simplicity.
And $$\lambda_{1}^k=\pi^2 -\int_0^1 \cos(2\pi x)q_k(x)\mathrm{d}x\geq-\|q_k\|_{L^1}\geq-M(\Omega_1)$$ is bounded.
Now, for every $k \geq 1$, applying Theorem \ref{thm-gene-spect-shift} to $\Omega_2 = \{p_k : k \geq 1\}$ and
$$
\lambda_1^k < \lambda_2^k < \ldots < \lambda_N^k,
$$
there exist $L = L(\Omega_2, \delta_0,N,M(\Omega_1)) > 0$ and $h_k \in E$ such that
\begin{equation}\label{equ-hk-pk-inft-bound}
\sigma(h_k) = \sigma^k, \ \|h_k - p_k\|_{\infty} \leq L \sum_{n=1}^N \left| n^2\pi^2 + a_n^k- \lambda_n(p_k)  \right| \leq M(\Omega_2)
\end{equation}
by \eqref{equ-sigak} and Lemma \ref{lem-bound-bel-above} $(i)$.
Since
$\{p_k\}$ is bounded in \(L^1[0,1]\), $\{\|h_k\|_{L^1} : k \geq 1\}$ is bounded. Therefore, by Lemma \ref{lem-bana-alo}, we may assume that $\mu_{h_k}$ converges weakly$^*$ to some $\widetilde{\mu}_A \in \mathcal{M}^e$ as $k \to \infty$. As a result, by Lemma \ref{lem-mde-eigen-pro} $(ii)$, for all $n \geq 1$
\begin{equation}
\lambda_n(\widetilde{\mu}_A) = \lim_{k \to \infty} \lambda_n(h_k) = \lim_{k \to \infty} (n^2\pi^2 + a_n^k) = n^2\pi^2 + a_n.
\end{equation}
This proves that
\begin{equation}\label{equ-sigma-muA}
\sigma(\widetilde{\mu}_A) = \{n^2\pi^2 + a_n : n \geq 1\}.
\end{equation}

We prove that $(\widetilde{\mu}_A - \upsilon_A)' \in E$.
From the $L^2$-boundedness of $\{q_k-p_k\}$ and \eqref{equ-hk-pk-inft-bound}, the sequence $\{h_k - q_k\}$ is bounded in $E$.
By the Banach-Alaoglu theorem, there exists a subsequence converging weakly to some function $f \in E$. For simplicity, we still denote this subsequence by $\{h_k - q_k\}$, i.e.,
$$
h_k - q_k \rightharpoonup f \ \text{in } E, \ k \to \infty.
$$
On the other hand, since $\mu_{h_k} \xrightarrow{w^*} \widetilde{\mu}_A$ and $\mu_{q_k} \xrightarrow{w^*} \upsilon_A$, for any continuous function $g \in C[0,1]$, we have
$$
\int_0^1 g(x) \mathrm{d}(\widetilde{\mu}_A - \upsilon_A)(x) = \lim_{k \to \infty} \int_0^1 g(x) (h_k(x) - q_k(x)) \mathrm{d}x=\int_0^1 g(x) f(x) \mathrm{d}x.
$$
By the Riesz representation theorem, this implies $(\widetilde{\mu}_A - \upsilon_A)' = f \in E$.

For a given constant \(c \in \mathbb{R}\), let
$$
\mu_A := \widetilde{\mu}_A + c\ell.
$$
Then $\mu_A \in \mathcal{M}^e$ and
$$
\sigma(\mu_A) = \{c + n^2\pi^2 + a_n : n \geq 1\}.
$$
By Lemma \ref{lem-asym-eigenpair} and \eqref{equ-sigma-muA}, we have
\begin{equation}\label{equa-aym-form-lamdan-widemuA}
\begin{aligned}
\lambda_n(\widetilde{\mu}_A)
&= n^2\pi^2 +\int_0^1 \mathrm{d}\widetilde{\mu}_A - \int_0^1 \cos(2n\pi x) \mathrm{d}\widetilde{\mu}_A + O\left(\frac{1}{n}\right) \\
&= n^2\pi^2 -\int_0^1 \cos(2n\pi x) \mathrm{d}\upsilon_A,
\end{aligned}
\end{equation}
where $\left|O\left(\frac{1}{n}\right)\right| \leq \frac{M(\|\widetilde{\mu}_A\|_{\bf V})}{n}$.
Since $(\widetilde{\mu}_A - \upsilon_A)' = f \in E$, subtracting \eqref{equ-sigma-muA} from \eqref{equa-aym-form-lamdan-widemuA} and letting $n\to \infty$, we have $\int_0^1{\rm d}\widetilde{\mu}_A=0$,
hence $\int_0^1{\rm d}\mu_A=c$. Furthermore, we also have $(\mu_A - \upsilon_A)' = f+c \in E$.

Conversely, assume that $\{c + n^2\pi^2 + a_n: n \ge 1\}$ is a spectral sequence in the measure space. That is, there exists $\mu \in \mathcal{M}$ such that
\begin{equation}\label{eq-lamd-muA}
\lambda_n(\mu) = n^2\pi^2 + c + a_n, \ n \geq 1.
\end{equation}
By Lemma \ref{lem-asym-eigenpair}, for sufficiently large $n>N$, we have
$$
\lambda_n(\mu) = n^2\pi^2 + \int_0^1 \mathrm{d}\mu - \int_0^1 \cos(2n\pi x) \,\mathrm{d}\mu(x) + \alpha_n,
$$
where $\alpha_n=O\left(\frac{1}{n}\right).$ Comparing this with \eqref{eq-lamd-muA}, we deduce that
\begin{equation}\label{equ-an-cosmu-alphn}
a_n = \left(\int_0^1 \mathrm{d}\mu - c\right) -\int_0^1 \cos(2n\pi x) \,\mathrm{d}\mu(x) + \alpha_n,
\end{equation}
where $\{\alpha_n\} \in \ell^2$.
Let $\mu_{\text{sym}} := \frac{1}{2}(\mu + R\mu)$ be the symmetrization of $\mu$ about $1/2$, where $R$ is defined in Definition \ref{def-ref-R}. Then
$$-\int_0^1 \cos(2n\pi x) \,\mathrm{d}\mu_{\text{sym}}(x) = -\int_0^1 \cos(2n\pi x) \,\mathrm{d}\mu(x).$$
Next, let
$$
\mu_A = \mu_{\text{sym}} + \frac{c - \int_0^1 \mathrm{d}\mu}{2}(\Delta_0 + \Delta_1).
$$
Clearly, $\mu_A \in \mathcal{M}^e$, $\int_0^1 \mathrm{d}\mu_A = c$, and
$$a_n(\mu_A) := -\int_0^1 \cos(2n\pi x) \,\mathrm{d}\mu_A(x) =\left(\int_0^1 \mathrm{d}\mu - c\right) -\int_0^1 \cos(2n\pi x) \,\mathrm{d}\mu(x).$$
Hence $a_n = a_n(\mu_A) + \alpha_n$ for $n>N$ by \eqref{equ-an-cosmu-alphn}. Since $\{\alpha_n\} \in \ell^2$,
$$
f_1(x) = 2\sum_{n=1}^{N} (a_n-a_n(\mu_A)) \cos(2n\pi x) \in E\ \text{and}\ f_2(x) = 2\sum_{n=N+1}^{\infty} \alpha_n \cos(2n\pi x) \in E
$$
are well-defined. Let $\upsilon_A := \mu_A - \mu_{f_1}-\mu_{f_2}$ with $\mu_{f_1}'=f_1$ and $\mu_{f_2}'=f_2$. Then $\upsilon_A \in \mathcal{M}^e$ and $A = \widetilde{\mathfrak{F}}[\upsilon_A] \in \mathbb{A}$. This completes the proof of the converse direction.

\end{proof}

\begin{rem}
When the measure is restricted to the even subspace $E$ of $L^2[0,1]$, Theorem \ref{thm-exist} coincides with \cite[Theorem~6.2]{PT1987}. Indeed, a number sequence $A := \{a_n : n \geq 1\}$ makes \eqref{equ-sigama} a spectral sequence of \eqref{pro-poten-p} if and only if $A \in \mathbb{A}_{\text{adm}}^e$, where
\begin{align*}
\mathbb{A}^e &:= \{A : \exists\ f \in E,\ A = \widetilde{\mathfrak{F}}[f]\}, \\
\mathbb{A}_{\text{adm}}^e &:= \{A \in \mathbb{A}^e : n^2\pi^2 + a_n < (n+1)^2\pi^2 + a_{n+1}, \ n \geq 1\}.
\end{align*}
\end{rem}

\begin{thm}\label{thm-bij}
Define the mapping $\mathcal{F}: \mathcal{M}^e \to \mathbb{R} \times \mathbb{A}$ by
$$
\mathcal{F}(\mu) := \left( c(\mu), \widetilde{\mathfrak{F}}[\mu] \right) = \left( \int_0^1 \mathrm{d}\mu, \ -\int_0^1 \cos(2n\pi x)\mathrm{d}\mu(x):n \ge 1 \right).
$$
Then $\mathcal{F}$ is a bijection.
\end{thm}
\begin{proof}
Let $(c, A) \in \mathbb{R} \times \mathbb{A}$. By the definition of the space $\mathbb{A}$, there exists an even measure $\mu_0 \in \mathcal{M}^e$ such that $A = \widetilde{\mathfrak{F}}[\mu_0]$, i.e., $-\int_0^1 \cos(2n\pi x)\mathrm{d}\mu_0(x) = a_n$ for all $n \ge 1$. Let $m = \int_0^1 \mathrm{d}\mu_0$.
If $m \neq c$, define
$
\widetilde{\mu}_0 := \mu_0 + (c - m)\ell.
$
Then $\widetilde{\mu}_0 \in \mathcal{M}^e$, $\int_0^1 \mathrm{d}\widetilde{\mu}_0 = m + (c - m) = c$, and
$$
-\int_0^1 \cos(2n\pi x)\mathrm{d}\widetilde{\mu}_0(x) = a_n, \ n \ge 1.
$$
Thus, $\mathcal{F}(\widetilde{\mu}_0) = (c, A)$, which proves the surjectivity.

Suppose $\mathcal{F}(\mu_1) = \mathcal{F}(\mu_2)$ for $\mu_1, \mu_2 \in \mathcal{M}^e$. Then $c(\mu_1) = c(\mu_2)$ and $a_n(\mu_1) = a_n(\mu_2)$ for all $n \ge 1$. Let $\mu = \mu_1 - \mu_2$. We have $\int_0^1 \mathrm{d}\mu = 0$ and $\int_0^1 \cos(2n\pi x)\mathrm{d}\mu(x) = 0$ for all $n \ge 1$. Since $\mu$ is an even measure, its sine F-S coefficients also vanish. Thus, all F-S coefficients of $\mu$ are zero.
By the uniqueness theorem for F-S transforms on the circle and $\mu(\{0\}) = \mu(\{1\})$,
we have $\mu = 0$, and hence $\mu_1 = \mu_2$.

\end{proof}

\begin{rem}\label{rem-bije-fail-m0e}
If one restricts the domain to $\mathcal{M}_0^e$, then by Theorem \ref{thm-uni}, the spectral mapping $\mu \mapsto \sigma(\mu)$ is injective. However, in this setting, the mapping $\mathcal{F}(\mu) = (c(\mu), \widetilde{\mathfrak{F}}[\mu])$ is injective but not surjective onto $\mathbb{R} \times \mathbb{A}$.
For instance, let $A = (1, 1, 1, \dots)$ and $c = 0$.
Construct the measure $\mu_* = \ell - \frac{1}{2}(\Delta_0 + \Delta_1) \in \mathcal{M}^e$. It satisfies $c(\mu_*) = 0$ and $-\int_0^1 \cos(2n\pi x)\mathrm{d}\mu_* = 1$, so $\widetilde{\mathfrak{F}}[\mu_*] = A$. Thus, $\mathcal{F}(\mu_*) = (0, A)$. By Theorem \ref{thm-bij},
$\mu_*$ is the unique preimage of $(0, A)$.
However, $\mu_*(\{0\}) = \mu_*(\{1\}) = -1/2$ means $\mu_* \notin \mathcal{M}_0^e$. Therefore, there is no measure in $\mathcal{M}_0^e$ that can map to $(0, A)$.

\end{rem}

\bigskip

\bigskip

\section{The criterion for Fourier-Stieltjes coefficients}\label{sec:FS-coeff}
\medskip

By Theorem \ref{thm-exist}, a spectral component sequence is characterized as a negative partial F-S coefficient sequence satisfying a monotonicity condition. Consequently, this section focuses on the criteria for F-S coefficients.
This section is organized as follows. The first part develops the F-S theory for measures on the circle $\mathbb{T}$, including the definition
and basic properties of F-S coefficients and the Herglotz theorem.
The second part introduces the related measure subspaces $\mathcal{M}^e(\mathbb{T})$ and $\mathcal{M}_0^e(\mathbb{T})$, and discusses their algebraic structure.
In particular, it shows that $\mathcal{M}_0^e(\mathbb{T})$ is not a convolution algebra and that the $\ell^\infty$-norm is strictly weaker than
the total variation norm.
The third part gives necessary and sufficient conditions for a sequence to be the F-S coefficients of a measure in $\mathcal{M}^e(\mathbb{T})$ and $\mathcal{M}_0^e(\mathbb{T})$, based purely on the intrinsic algebraic properties of the sequence, as stated in Theorem \ref{thm:finite-signed-measure-criterion} and Theorem \ref{thm:M0e-criterion}.

We first introduce the F-S coefficients of measures on the circle, beginning with their definition and basic properties.
Before proceeding, we address the endpoint issue arising when gluing the interval to the circle.

Let $\mathscr{Q} : [0,1] \to \mathbb{T}$ be the quotient map $\mathscr{Q}(x) = x \pmod 1$, so that $\mathscr{Q}(0)=\mathscr{Q}(1)=0_{\mathbb{T}}$.
Here $\mathbb{T}=\mathbb{R}/\mathbb{Z}$ denotes the circle group. The map $\mathscr{Q}$ glues the endpoints $0$ and $1$ of $[0,1]$ together, yielding $\mathbb{T}$.
For $\mu \in \mathcal{M}$, it may happen that $\mu(\{0\})\neq 0$ or $\mu(\{1\}) \neq 0$. In this case
\begin{equation}\label{equ-def-pushforward-mea}
(\mathscr{Q}_{\#}\mu)(\{0_{\mathbb{T}}\}) = \mu(\{0,1\}),
\end{equation}
where $\mathscr{Q}_{\#}$ denotes the pushforward measure, i.e., $\mathscr{Q}_{\#}\mu=\mu\circ\mathscr{Q}^{-1}$.
Therefore, we define
$$
\mathcal{M}_0(\mathbb{T}) := \{\eta \in \mathcal{M}(\mathbb{T}) : \eta(\{0_{\mathbb{T}}\}) = 0\}.
$$
Here $\mathcal{M}(\mathbb{T})$ denotes the space of all finite real-valued signed Radon measures on $\mathbb{T}$, equipped with the total variation norm
$$
\|\eta\|_{\mathrm{TV}} := |\eta|(\mathbb{T}),
$$
where $|\eta|$ is the total variation measure of $\eta$ and $|\eta|(\mathbb{T})$ denotes its total mass. With this norm, $\mathcal{M}(\mathbb{T})$ is a Banach space.
If we represent $\eta \in \mathcal{M}_0(\mathbb{T})$ using the real interval $[0,1]$, we can regard it as a measure concentrated on $(0,1)$, and its cumulative function $F_{\eta}(x) = \eta((0,x])$ satisfies $F_{\eta}(0)=0$ and has no extra jump at $x=1$. Similarly, we have the closed direct sum decomposition
\begin{equation}\label{equ-dire-sum-des-MT}
\mathcal{M}(\mathbb{T}) = \mathcal{M}_0(\mathbb{T}) \oplus \mathbb{R}\Delta_{0_{\mathbb{T}}},
\end{equation}
where \(\Delta_{0_{\mathbb{T}}}\) is the Dirac measure concentrated at \(0_{\mathbb{T}}\).

\begin{prop}\label{prop:fourier-stieltjes-properties}
For $\eta \in \mathcal{M}(\mathbb{T})$, its F-S coefficients are defined by
\begin{equation}\label{eq:fourier-stieltjes-coeff}
\widehat{\eta}(n):=\int_{\mathbb{T}} \mathrm{e}^{-2\pi i n x} \,\mathrm{d}\eta(x),
\ n \in \mathbb{Z}.
\end{equation}
These coefficients have the following properties:

\smallskip
\noindent
$(i)$ $|\widehat{\eta}(n)| \leq \|\eta\|_{\mathrm{TV}}$, hence $\widehat{\eta} \in \ell^{\infty}(\mathbb{Z})$ (cf. \cite[Theorem~1.3.3(a)]{Rudin1962}). Here $\ell^{\infty}(\mathbb{Z})$ denotes the Banach space of all bounded complex sequences.

\smallskip
\noindent
$(ii)$ $\widehat{\eta}(-n) = \overline{\widehat{\eta}(n)}$ (cf. \cite[Theorem~1.3.3(c)]{Rudin1962}).

\smallskip
\noindent
$(iii)$ $\widehat{R\eta}(n) = \widehat{\eta}(-n)$ (cf. \cite[Theorem~1.3.3(c)]{Rudin1962}), where $R$ is defined in Definition \ref{def-ref-R}.

\smallskip
\noindent
$(iv)$ The F-S transform is injective on $\mathcal{M}(\mathbb{T})$ (cf. \cite[Theorem~1.3.6]{Rudin1962}).

\smallskip
\noindent
$(v)$ (Riemann-Lebesgue Lemma) If ${\rm d}\eta = f \,\mathrm{d}x$ with $f \in L^{1}(\mathbb{T})$, then $\widehat{\eta}(n) \to 0$.

\end{prop}

\begin{rem}\label{rem-dirac-riem-lebe-lem}
The Riemann-Lebesgue Lemma fails for general finite measures. For $a \in \mathbb{T}$,
$$
\widehat{\Delta}_{a}(n) = \mathrm{e}^{-2\pi \mathrm{i} n a}.
$$
In particular, $\widehat{\Delta}_{1/2}(n) = (-1)^{n}$, whose modulus is identically $1$.
\end{rem}

The following theorem characterizes the relationship between even measures and real even F-S sequences.

\begin{thm}\label{thm:even-measure-real-even-seq}
Let $\eta \in \mathcal{M}(\mathbb{T})$. Here $R$ is the reflection operator defined in Definition \ref{def-ref-R}.

\smallskip
\noindent
$(i)$ $R\eta = \eta$ if and only if $\widehat{\eta}(n)$ is real for all $n$. In this case, $\widehat{\eta}(-n) = \widehat{\eta}(n)$.

\smallskip
\noindent
$(ii)$ $R\eta = -\eta$ if and only if $\widehat{\eta}(n)$ is purely imaginary and $\widehat{\eta}(-n) = -\widehat{\eta}(n)$.

\end{thm}

\begin{proof}
Assume first that $R\eta = \eta$. Then, by Proposition \ref{prop:fourier-stieltjes-properties} $(ii)$ and $(iii)$, we have
$$\widehat{\eta}(n)=\widehat{R\eta}(n)=\widehat{\eta}(-n)=\overline{\widehat{\eta}(n)},$$
so \(\widehat{\eta}(n)\in\mathbb{R}\) for every \(n\). Conversely, if all coefficients are real, then again by Proposition \ref{prop:fourier-stieltjes-properties} $(ii)$ and $(iii)$, it holds
$$\widehat{\eta}(n)=\overline{\widehat{\eta}(n)}=\widehat{\eta}(-n)=\widehat{R\eta}(n).$$
The injectivity of the F-S transform (Proposition \ref{prop:fourier-stieltjes-properties} $(iv)$) yields $R\eta = \eta$. The case of odd measures is completely analogous.
\end{proof}

Then, we introduce the Herglotz Theorem.

\begin{defn}\label{def-posi-defi}(cf. \cite[Section~1.4.1]{Rudin1962})
A complex sequence $g = (g_n)_{n\in\mathbb{Z}}$ is called {\bf positive-definite} if for any $N \ge 0$ and any $c_0,\dots,c_N \in \mathbb{C}$,
\begin{equation}
\sum_{j,k=0}^N g_{j-k} c_j \overline{c_k} \ge 0.
\end{equation}
Equivalently, every finite Toeplitz matrix $T_N(g) = (g_{j-k})_{j,k=0}^N$ is positive semi-definite Hermitian.
\end{defn}

\begin{thm}[Herglotz Theorem]\label{thm-Herglotz}(cf. \cite[Section~1.4.3]{Rudin1962})
A sequence $g = (g_n)_{n\in\mathbb{Z}}$ is positive-definite if and only if there exists a unique finite non-negative measure $\eta \in \mathcal{M}(\mathbb{T})$ such that
\begin{equation}
g_n = \widehat{\eta}(n), \ n \in \mathbb{Z}.
\end{equation}
In this case, $g_0 = \eta(\mathbb{T})$, and $|g_n| \le g_0$.
\end{thm}

\smallskip

We now introduce related measure subspaces and their algebraic structure.
Define
\begin{equation}
\mathcal{M}^{e}(\mathbb{T}) := \{\eta \in \mathcal{M}(\mathbb{T}) : R\eta = \eta\},
\end{equation}
\begin{equation}
\mathcal{M}_{0}^{e}(\mathbb{T}) := \{\eta \in \mathcal{M}(\mathbb{T}) : R\eta = \eta,\ \eta(\{0_{\mathbb{T}}\}) = 0\}.
\end{equation}
Both spaces are closed linear subspaces of \(\mathcal{M}(\mathbb{T})\) with respect to the total variation norm, and hence are Banach spaces.

Denote
\begin{gather*}
B(\mathbb{Z}):= \left\{\widehat{\eta} : \eta \in \mathcal{M}(\mathbb{T}) \right\}, \
\|\widehat{\eta}\|_{B(\mathbb{Z})} := \|\eta\|_{\mathrm{TV}}.
\end{gather*}
Correspondingly,
$$
A(\mathbb{Z}) := \{\widehat{f} : f \in L^{1}(\mathbb{T})\}
$$
is the Fourier algebra. Since absolutely continuous measures have no point mass, we have
$$
A(\mathbb{Z}) \subset \widehat{\mathcal{M}}_{0}(\mathbb{T}) \subset B(\mathbb{Z}),
$$
where $\widehat{\mathcal M}_0(\mathbb T)
:=\{\widehat{\eta}:\eta\in\mathcal M_0(\mathbb T)\},$ and both inclusions are strict by Remark \ref{rem-dirac-riem-lebe-lem} and \eqref{equ-dire-sum-des-MT}, respectively.

Then, we discuss their topological and algebraic properties.

\begin{prop}\label{prop:which-are-algebras}
\smallskip
\noindent
$(i)$ $\mathcal{M}(\mathbb{T})$ is a commutative Banach algebra under convolution and the total variation norm.
$\mathcal{M}^e(\mathbb{T})$ is a convolution subalgebra.
However, $\mathcal{M}_{0}(\mathbb{T})$ and $\mathcal{M}_{0}^e(\mathbb{T})$ are not convolution algebras.

\smallskip
\noindent
$(ii)$ The sup-norm of F-S coefficients is strictly weaker than the total variation norm.

\end{prop}

\begin{proof}
For any $\mu,\nu \in \mathcal{M}^e(\mathbb{T})$, we have $R\mu = \mu$ and $R\nu = \nu$, so
$$
R(\mu * \nu) = (R\mu) * (R\nu) = \mu * \nu.
$$
Thus the convolution of even measures is again even, and $\mathcal{M}^e(\mathbb{T})$ is a convolution subalgebra.

On the other hand, $\Delta_{1/2} \in \mathcal{M}_{0}^e(\mathbb{T})$, but
$$
\Delta_{1/2} * \Delta_{1/2} = \Delta_{0_{\mathbb{T}}} \notin \mathcal{M}_{0}(\mathbb{T}).
$$
Its F-S coefficient satisfies $(-1)^n(-1)^n = 1$.
The condition of no point mass at the origin is a linear constraint, but it is destroyed under the bilinear operation of convolution.
Hence it cannot form an algebra.
Since $\mathcal{M}_{0}(\mathbb{T})$ and $\mathcal{M}_{0}^{e}(\mathbb{T})$ are not closed under convolution, they fail to be convolution algebras.

For $(ii)$, let
$$
D_N(x) = \sum_{|k| \le N} \mathrm{e}^{2\pi \mathrm{i} k x}, \quad
\mathrm{d}\eta_N(x) = D_N(x) \,\mathrm{d}x.
$$
Then $\eta_N$ is a real even measure with no point mass at the origin, $\|\widehat{\eta}_N\|_{\ell^{\infty}} = 1$, while the classical estimate gives (cf. \cite[(12.1)]{Zygmund2002})
\begin{equation}\label{equ-def-asymp}
\|\eta_N\|_{\mathrm{TV}} = \|D_N\|_{L^{1}(\mathbb{T})} \asymp \log(N+1).
\end{equation}
Here, the notation $\|D_N\|_{L^{1}(\mathbb{T})} \asymp \log(N+1)$ means that there exist constants $c_1, c_2 > 0$ such that $c_1 \log(N+1) \le \|D_N\|_{L^{1}(\mathbb{T})} \le c_2 \log(N+1)$ for sufficiently large $N$.
Therefore, there is no uniform constant $C$ satisfying
$
\|\eta\|_{\mathrm{TV}} \le C \|\widehat{\eta}\|_{\infty}.
$

\end{proof}

\smallskip

In the remainder of this section, we turn to necessary and sufficient conditions of F-S coefficient sequences in $\mathcal{M}^e(\mathbb{T})$ and $\mathcal{M}_0^e(\mathbb{T})$.
First, according to Theorem \ref{thm:even-measure-real-even-seq}, we have the following lemma.
\begin{lem}\label{thm:freq-image-M0e}
Let $\eta \in \mathcal{M}_{0}^e(\mathbb{T})$. Then its F-S transform
$\widehat{\eta}(n)$ forms a real even sequence $\{b_n\}_{n \in \mathbb{Z}}$
with $b_n = b_{-n} \in \mathbb{R}$. Moreover, the measure $\eta$ itself
can be formally expanded as a purely cosine series
\begin{equation}\label{eq:cosine-expansion}
\eta \sim b_0 + 2 \sum_{n=1}^\infty b_n \cos(2\pi n x).
\end{equation}
\end{lem}
Conversely, given a real sequence $\{b_n\}_{n\in\mathbb{Z}}$ satisfying
$b_{-n}=b_n$, we ask: when is $\{b_n\}$ the F-S coefficient sequence of some
$\eta\in \mathcal{M}_{0}^e(\mathbb{T})$? That is,
\begin{equation}\label{eq:fourier-condition}
b_n = \widehat{\eta}(n) = \int_{\mathbb{T}} e^{-2\pi i n x}\,\mathrm{d}\eta(x),
\ n\in\mathbb{Z}.
\end{equation}
The condition $\eta\in \mathcal{M}_{0}^e(\mathbb{T})$ involves two independent constraints:
\begin{itemize}
\item \textbf{Constraint A (finite measure):} $\eta$ is a finite
signed measure on $\mathbb{T}$ with $\eta(\{0_{\mathbb{T}}\})=0$.

\item \textbf{Constraint B (evenness):} $\eta$ is even about $1/2$, that is,
$R\eta = \eta$.
\end{itemize}
A sequence is the F-S coefficient sequence of some $\eta \in \mathcal{M}_0^e(\mathbb{T})$ if and only if it satisfies both constraints. As the following lemma demonstrates, for real sequences, the evenness condition is automatic. Consequently, to characterize the Fourier image of $\mathcal{M}_0^e(\mathbb{T})$, we only need to consider Constraint $A$.
\begin{lem}\label{prop:real-seq-auto-even}
Suppose $\{b_n\}$ is a real sequence arising as the F-S coefficient sequence of some $\eta\in \mathcal{M}_{0}(\mathbb{T})$, so that Constraint A holds. Then $\eta$ must be an even
measure, that is, Constraint B is automatically satisfied.
\end{lem}

\begin{proof}
If $\widehat{\eta}(n)=b_n\in\mathbb{R}$, then by Proposition \ref{prop:fourier-stieltjes-properties} (ii), it holds
$$
\widehat{\eta}(-n)=\overline{\widehat{\eta}(n)}=b_n=\widehat{\eta}(n).
$$
By Theorem~\ref{thm:even-measure-real-even-seq},
$\eta$ is an even measure.
\end{proof}

The following theorem establishes a criterion for a real even sequence to be the F-S coefficients of a finite real-valued signed even measure.
\begin{thm}\label{thm:finite-signed-measure-criterion}
Let $b=(b_n)_{n\in\mathbb{Z}}$ be a real even sequence, that is,
$b_{-n}=b_n\in\mathbb{R}$. The following statements are equivalent:

\smallskip
\noindent
$(i)$ There exists a unique $\eta\in\mathcal{M}^e(\mathbb{T})$ such that
$$
b_n=\widehat{\eta}(n),\ n\in\mathbb{Z}.
$$

\smallskip
\noindent
$(ii)$ There exist two real even positive-definite sequences $p=(p_n)$ and $q=(q_n)$ such that
$$
b_n=p_n-q_n,\ n\in\mathbb{Z}.
$$

\smallskip
\noindent
$(iii)$ The linear functional $L_b$ defined on real cosine polynomials by
$$
L_b\Bigl(c_0+\sum_{n=1}^N c_n\cos(2\pi nx)\Bigr)
:=c_0b_0+\sum_{n=1}^N c_n b_n
$$
is bounded with respect to the uniform norm, i.e., there exists $C<\infty$ such that
$$
\Bigl|c_0b_0+\sum_{n=1}^N c_n b_n\Bigr|
\le C\Bigl\|c_0+\sum_{n=1}^N c_n\cos(2\pi n\cdot)\Bigr\|_\infty
$$
for all $N$ and all real coefficients $(c_0,\dots,c_N)$.

\smallskip
\noindent
$(iv)$ The Toeplitz matrices $T_N(b)=(b_{j-k})_{j,k=0}^N$ can be written uniformly as
$$
T_N(b)=T_N(p)-T_N(q),\ N\ge 0,
$$
where $p,q$ are two real even positive-definite sequences independent of $N$.

Moreover, if the above conditions hold, then
\begin{equation}\label{equ-equ-eta-TV}
\|\eta\|_{\mathrm{TV}}
=\inf\{p_0+q_0: b=p-q,\ p,q\ \text{are positive-definite sequences}\}.
\end{equation}
\end{thm}

\begin{proof}

\medskip
\noindent\textbf{$(i)$ $\Rightarrow$ $(ii)$.}
Applying the Jordan decomposition
$\eta=\eta^+-\eta^-$ (cf.~\cite[Theorem~3.4]{Fol1999}), and noting that $\eta$ is even,
we see that the uniqueness of the Jordan decomposition, together with the positivity of the reflection operator $R$,
forces both $\eta^+$ and $\eta^-$ to be even. Let
$$
p=\widehat{\eta^+},\ q=\widehat{\eta^-}.
$$
By the Herglotz Theorem (Theorem \ref{thm-Herglotz}),
the sequences $p$ and $q$ are real even positive-definite. Then
$$
b_n=\widehat{\eta}(n)=\widehat{\eta^+}(n)-\widehat{\eta^-}(n)=p_n-q_n,
$$
so $(ii)$ holds.

\medskip
\noindent\textbf{$(ii)$ $\Rightarrow$ $(i)$.}
By Theorem \ref{thm-Herglotz} and Theorem \ref{thm:even-measure-real-even-seq}, there exist unique finite
non-negative even measures $\sigma,\tau$ such that
$$
p_n=\widehat{\sigma}(n),\ q_n=\widehat{\tau}(n).
$$
Set $\eta=\sigma-\tau$. Then $\eta\in\mathcal{M}^e(\mathbb{T})$ and
$$
\widehat{\eta}(n)=p_n-q_n=b_n,
$$
so $(i)$ holds. The uniqueness of $\eta$ follows from the injectivity of the
F-S transform, i.e., Proposition \ref{prop:fourier-stieltjes-properties} $(iv)$.

\medskip
\noindent\textbf{$(ii)$ $\Leftrightarrow$ $(iv)$.}
The equivalence of $(ii)$ and $(iv)$ follows directly from Definition \ref{def-posi-defi}.

\medskip
\noindent\textbf{$(i)$ $\Rightarrow$ $(iii)$.}
For any real cosine polynomial
$P(x)=c_0+\sum_{n=1}^N c_n\cos(2\pi nx)$, since
$$
\int_{\mathbb{T}} \cos(2\pi n x) \,\mathrm{d}\eta(x) = \mathrm{Re}\,\widehat{\eta}(n) = b_n,
$$
and
$$
\int_{\mathbb{T}} 1 \,\mathrm{d}\eta(x) = \eta(\mathbb{T}) = \widehat{\eta}(0) = b_0,
$$
it follows from Proposition \ref{prop:fourier-stieltjes-properties} $(i)$ that
$$
|L_b(P)|
=\Bigl|\int_{\mathbb{T}}P\,\mathrm{d}\eta\Bigr|
\le \|\eta\|_{\mathrm{TV}}\|P\|_\infty.
$$
Thus $(iii)$ holds with $C=\|\eta\|_{\mathrm{TV}}$.

\medskip
\noindent\textbf{$(iii)$ $\Rightarrow$ $(i)$.}
By Stone-Weierstrass Theorem (cf. \cite[Theorem~7.26]{Rudin1976}), the set of real cosine polynomials is uniformly dense in
$$
C^e(\mathbb{T}):=\{f\in C(\mathbb{T}): Rf=f\},
$$
the space of continuous even functions on $\mathbb{T}$.
Therefore $L_b$ extends uniquely to a bounded linear functional on
$C^e(\mathbb{T})$. Define a functional $L$ on $C(\mathbb{T})$ by
$$
L(f):=L_b\Bigl(\frac{f+Rf}{2}\Bigr),\ f\in C(\mathbb{T}).
$$
Then $L$ is a bounded linear functional on $C(\mathbb{T})$. By the
Riesz representation theorem, there exists a unique finite signed
measure $\eta\in\mathcal{M}(\mathbb{T})$ such that
$$
L(f)=\int_{\mathbb{T}} f\,\mathrm{d}\eta.
$$
The symmetrization in the definition of $L$ ensures that $R\eta=\eta$, i.e.,
$\eta\in\mathcal{M}^e(\mathbb{T})$.
To evaluate the F-S coefficients,
we extend the functional $L$ to a complex linear functional on $C(\mathbb{T})$ by defining $L(f + ig) = L(f) + iL(g)$ for real-valued functions $f, g \in C(\mathbb{T})$.
Then, for every $n$, we have
$$
\widehat{\eta} (n) = \int_{\mathbb{T}} e^{-2\pi i n x} \mathrm{d}\eta(x) = L(\cos(2\pi n \cdot) - i\sin(2\pi n \cdot))= L(\cos(2\pi n \cdot)) = b_{n}.
$$
Thus $(i)$ holds. Uniqueness follows again from Proposition \ref{prop:fourier-stieltjes-properties} $(iv)$.

\medskip
Finally, to prove \eqref{equ-equ-eta-TV}, suppose the equivalent conditions hold. If $b=p-q$ with $p,q$
positive-definite, then by the Herglotz Theorem there exist finite
non-negative measures $\sigma,\tau$ with $p=\widehat{\sigma}$,
$q=\widehat{\tau}$, so $\eta=\sigma-\tau$ and
$$
\|\eta\|_{\mathrm{TV}}
\le \|\sigma\|_{\mathrm{TV}}+\|\tau\|_{\mathrm{TV}}
=\sigma(\mathbb{T})+\tau(\mathbb{T})
=p_0+q_0.
$$
Taking the infimum over all such decompositions gives
$$
\|\eta\|_{\mathrm{TV}}
\le \inf\{p_0+q_0: b=p-q\}.
$$
Conversely, the Jordan decomposition $\eta=\eta^+-\eta^-$ gives a
decomposition $b=\widehat{\eta^+}-\widehat{\eta^-}$ with
$\widehat{\eta^+}$ and $\widehat{\eta^-}$ positive-definite, and
$$
\|\eta\|_{\mathrm{TV}}
=\eta^+(\mathbb{T})+\eta^-(\mathbb{T})
=\widehat{\eta^+}(0)+\widehat{\eta^-}(0).
$$
Hence the equality holds in \eqref{equ-equ-eta-TV}.
\end{proof}

The previous theorem does not exclude the measure $\Delta_{0_{\mathbb{T}}}$.
This additional restriction can be expressed entirely in terms of F-S
coefficients. To this end, we first give a Fourier detection formula for a single point mass. Then, as a direct consequence, the exact criterion for $\mathcal{M}_{0}^e(\mathbb{T})$, i.e., Theorem \ref{thm:M0e-criterion}, is also provided.

\begin{lem}\label{lem:fourier-atom}
Let $\eta\in\mathcal{M}(\mathbb{T})$. Then for every
$x\in\mathbb{T}$,
\begin{equation}\label{eq:atom-detection}
\eta(\{x\}) = \lim_{N\to\infty}\frac{1}{2N+1}\sum_{n=-N}^{N}
\widehat{\eta}(n)e^{2\pi i n x}.
\end{equation}
\end{lem}

\begin{proof}
Define the kernel
$$
K_N(t) := \frac{1}{2N+1}\sum_{n=-N}^{N} e^{-2\pi i n t}.
$$
Then $|K_N(t)|\le 1$ for all $t$, $K_N(0)=1$, and for $t\neq 0_{\mathbb{T}}$,
$K_N(t)\to 0$ as $N\to\infty$.
Substituting
$\widehat{\eta}(n)=\int_{\mathbb{T}} e^{-2\pi i n y}\,\mathrm{d}\eta(y)$
into the right-hand side of \eqref{eq:atom-detection}, we obtain
$$
\frac{1}{2N+1}\sum_{n=-N}^{N}\widehat{\eta}(n)e^{2\pi i n x}
=
\int_{\mathbb{T}}
\left(
\frac{1}{2N+1}\sum_{n=-N}^{N} e^{-2\pi i n(y-x)}
\right)
\mathrm{d}\eta(y)
=
\int_{\mathbb{T}} K_N(y-x)\,\mathrm{d}\eta(y).
$$
Letting $N\to\infty$, for each fixed $y$, the kernel satisfies
$$
K_N(y-x) \to
\begin{cases}
1, & y=x,\\
0, & y\neq x.
\end{cases}
$$
Since $|K_N(y-x)|\le 1$ for all $y$ and $\eta$ is a finite measure, by the Lebesgue dominated convergence theorem, we have
$$
\lim_{N\to\infty}
\int_{\mathbb{T}} K_N(y-x)\,\mathrm{d}\eta(y)
=
\int_{\mathbb{T}} \mathbf{1}_{\{x\}}(y)\,\mathrm{d}\eta(y)
=
\eta(\{x\}).
$$
This completes the proof of \eqref{eq:atom-detection}.
\end{proof}

\begin{thm}\label{thm:M0e-criterion}
A real even sequence $b=(b_n)_{n\in\mathbb{Z}}$ is the F-S
coefficient sequence of some $\eta\in\mathcal{M}_{0}^e(\mathbb{T})$ if and
only if the following conditions hold:

\smallskip
\noindent
$(i)$ $b$ satisfies any one of the equivalent conditions in
Theorem \ref{thm:finite-signed-measure-criterion};

\smallskip
\noindent
$(ii)$ it also satisfies
\begin{equation}\label{eq:cesaro-condition}
\lim_{N\to\infty}\frac{b_0+2\sum_{n=1}^{N}b_n}{2N+1}=0.
\end{equation}

\end{thm}

\begin{rem}

The necessity of the extra condition \eqref{eq:cesaro-condition} is illustrated by the constant sequence.
Let $b_n \equiv 1$. This is a real, even, positive-definite sequence,
and thus it satisfies the equivalent conditions in Theorem \ref{thm:finite-signed-measure-criterion}.
Its unique representing measure is $\Delta_{0_{\mathbb{T}}}$.
However, the limit in \eqref{eq:cesaro-condition} evaluates to $1$.
Consequently, this sequence does not belong to the Fourier image of $\mathcal{M}_{0}^e(\mathbb{T})$.

\end{rem}

\bigskip

\bigskip

\section{Recovery of measure potentials by the inverse Fourier-Stieltjes transform}\label{sec:recov}
\medskip

Let $\mu \in \mathcal{M}_0^e$ be defined as in \eqref{def-mathM0E}, and
\begin{equation}\label{equ-recover-an}
b_n := \widehat{\mu}(n) = \int_0^1 e^{-2\pi i n x} \, \mathrm{d}\mu(x), \ n \in \mathbb{Z},
\end{equation}
be its F-S coefficients. Since $\mu$ is real and even, we have $b_n \in \mathbb{R}$ and $b_{-n} = b_n$. The right-continuous cumulative function is given by
$$
F(x) := \mu((0,x]), \ 0 \le x \le 1,
$$
and the mean value cumulative function is defined as
\begin{equation}\label{equ-median-rep}
F^{\sharp}(x)
:=\mu((0,x))+\frac12\mu(\{x\})
=\frac{F(x^-)+F(x)}2,\ 0<x<1.
\end{equation}

In this section, we have two goals. First, using the sequence $\{b_n: n\geq 0\}$ (where $n \geq 1$ corresponds to the negative spectral component sequence in Theorem \ref{thm-exist}), we recover the Fourier representation measure $\mu\in \mathcal{M}_0^e$ and its cumulative function $F$ via the Poisson kernel (Theorem \ref{thm:reconstruction} (iv)). Second, we establish the relationship between $\mu\in \mathcal{M}^e$ and the spectral realization measure $\mu_A$ of \eqref{equ-mde-eigenva} from Theorem \ref{thm-exist}. Crucially, these two measures are generally not equal, but differ by an absolutely continuous measure whose density lies in the even subspace of $L^2[0,1]$ (Theorem \ref{thm-recovery-muA-diff}).
This relationship further allows us to determine the spectral realization measure $\mu_A$ modulo an even $L^2$ density via Theorem \ref{thm-recove-muA}. Furthermore, with the total mass fixed, the normalized realization itself is unique.

The following proposition, immediate from the definition,  establishes the symmetry of the mean value cumulative function for even measures without point masses at the endpoints, while the example below shows that the symmetry of the cumulative function may fail at jump points.

\begin{prop}
Let $\mu \in \mathcal{M}_0^e$. Then
$$
F^{\sharp}(1-x) =  \int_0^1{\rm d}\mu - F^{\sharp}(x),\ 0 < x < 1.
$$
Hence $F^{\sharp}-\frac{1}{2}\int_0^1{\rm d}\mu$ is an odd function with respect to \(1/2\). Moreover, if $\mu(\{x\}) = 0$, then $F^{\sharp}(x) = F(x)$, and therefore
\begin{equation}\label{equ-point-equa}
F(1-x) =  \int_0^1{\rm d}\mu- F(x)
\end{equation}
holds at points where both $x$ and $1-x$ are continuity points of $\mu$.
\end{prop}
\begin{eg}
For the cumulative function, \eqref{equ-point-equa} cannot hold at jump points. Consider $H_{1/2}$ with $DH_{1/2}=\delta_{1/2}$, see Example \ref{eg-dens-dis}. Since $H_{1/2}(1/2)=1$, the equality
$$
H_{1/2}(1-x)=1-H_{1/2}(x)
$$
does not hold at $x=1/2$. It only holds almost everywhere. However, the mean value version
$$
H_{1/2}^{\sharp}(1/2)=1/2
$$
satisfies the exact symmetry relation.
\end{eg}

For $0 < r < 1$, the Poisson kernel on $[0,1]$ is defined by
\begin{equation}\label{eq:poisson-kernel}
P_r(x) := 1 + 2\sum_{n=1}^{\infty} r^n \cos(2\pi n x)
= \frac{1-r^2}{1-2r\cos(2\pi x)+r^2}.
\end{equation}
Let
$$
\rho_r(x) := (P_r * \mu)(x) =\int_0^1 P_r(x-y)\,\mathrm{d}\mu(y).
$$
Then $\rho_r$ is a smooth, real and even function, and its F-S cosine expansion is
\begin{equation}\label{eq:ur-series}
\rho_r(x) = b_0 + 2 \sum_{n=1}^{\infty} b_n r^n \cos(2\pi n x).
\end{equation}

\begin{thm}\label{thm:reconstruction}
Let $\mu \in \mathcal{M}_0^e$. Then:

\smallskip
\noindent
$(i)$ \begin{equation}\label{equ-mur-mu-weak-con}
\mu_{\rho_r} \xrightarrow{w^*} \mu,\ r\to 1^-;
\end{equation}

\smallskip
\noindent
$(ii)$ for every $0<x<1$,
$\lim\limits_{r \to 1^-} F_r(x) = F^{\sharp}(x)$, where
$$F_r(x) := \int_0^x \rho_r(s)\,\mathrm{d}s= b_0 x + \sum_{n=1}^{\infty}\frac{b_n r^n}{n\pi}\sin(2\pi n x).$$
  In particular, at every continuity point of $F$, the limit equals $F(x)$;

\smallskip
\noindent
$(iii)$ for every $1 \le p < \infty$, we have
    $
    F_r \longrightarrow F \ \text{in } L^p(0,1);
    $

\smallskip
\noindent
$(iv)$ the series
\begin{equation}\label{eq:reconstruction-formula}
    b_0 x + \sum_{n=1}^{\infty} \frac{b_n}{\pi n} \sin(2\pi n x)
\end{equation}\label{eq:reconstruct-fourier-meas}
converges in $L^2(0,1)$ and almost everywhere converges to $F$. At a jump point, it converges to the average of the left and right limits, i.e., to $F^{\sharp}(x)$, and not necessarily to $F(x)$.
\end{thm}

\begin{proof}

$(i)$
Since $P_r\ge 0$ and $\mu$ is a finite measure, applying Fubini's theorem, for any $f\in C[0,1]$, we obtain
$$
\int_0^1 f(x)\rho_r(x)\,\mathrm{d}x
= \int_0^1 f(x)\left(\int_0^1 P_r(x-y)\,\mathrm{d}\mu(y)\right)\mathrm{d}x
= \int_0^1 \left(\int_0^1 f(x)P_r(x-y)\,\mathrm{d}x\right)\mathrm{d}\mu(y).
$$
Using the evenness $P_r(x-y)=P_r(y-x)$ of the Poisson kernel, we immediately obtain
$$
\int_0^1 f(x)\rho_r(x)\,\mathrm{d}x
= \int_0^1 (P_r * f)(y)\,\mathrm{d}\mu(y).
$$
Since $f$ is continuous on $[0,1]$, we have the pointwise convergence
$$
 \lim_{r\to 1^-} (P_r * f)(y) = f(y),\ \forall\ y \in (0,1).
$$
Because $\mu(\{0\}) = \mu(\{1\}) = 0$, the failure of pointwise convergence at the endpoints does not affect the integral.
Moreover, since $P_r \ge 0$ and $\int_0^1 P_r(x)\mathrm{d}x = 1$,
we have $|(P_r * f)(y)| \le \|f\|_\infty$ for all $y \in [0,1]$ and $r \in (0,1)$.
Thus, by the Lebesgue dominated convergence theorem, we conclude that
$$
\lim_{r\to 1^-} \int_{0}^{1}(P_{r}*f)(y)\mathrm{d}\mu (y) = \int_{0}^{1}f(y)\mathrm{d}\mu (y).
$$
Hence, for all $f \in C[0,1]$,
$$
\lim_{r\to 1^-} \int_{0}^{1}f(x)\rho_{r}(x)\mathrm{d}x = \int_{0}^{1}f(y)\mathrm{d}\mu (y),
$$
which means
\begin{equation}\label{equ-mur-mu-weak-con}
\mu_{\rho_{r}} \xrightarrow{w^*} \mu ,\ r\to 1^{-}.
\end{equation}

$(ii)$
Since $\mu\in \mathcal{M}_0^e$, its F-S coefficients satisfy $|b_n|\le M$ for all \(n\), where $M:=\|\mu\|_{\bf V}$. Hence
$$
\left|b_n r^n \cos(2\pi n s)\right| \le M r^n.
$$
Because $0<r<1$, the geometric series $\sum_{n=1}^\infty M r^n$ converges. By the Weierstrass M-test, the series
$
\sum_{n=1}^{\infty} b_n r^n \cos(2\pi n s)
$
converges uniformly on $[0,1]$. Therefore, we may interchange summation and integration to obtain
\begin{equation}\label{eq:abel-integrated}
F_r(x)=\int_0^x\rho_r(s){\rm d}s
= b_0 x + 2\sum_{n=1}^{\infty} b_n r^n \int_0^x \cos(2\pi n s)\,\mathrm{d}s
= b_0 x + \sum_{n=1}^{\infty}\frac{b_n r^n}{n\pi}\sin(2\pi n x).
\end{equation}

Since $P_r \ge 0$ and $\int_0^1 P_r(s)\mathrm{d}s = 1$, the function $J_{r,x}(y):= \int_0^x P_r(s - y)\mathrm{d}s$ satisfies $0 \le J_{r,x}(y) \le 1$ for all $y \in [0,1]$. Consequently, the integral of $J_{r,x}$ with respect to the total variation measure $|\mu|$ is bounded, i.e.,
$$
\int_0^1 |J_{r,x}(y)| \, \mathrm{d}|\mu|(y) \le  \|\mu\|_{\mathbf{V}} < \infty.
$$
Thus, we can apply Fubini's theorem to interchange the order of integration
\begin{align*}
F_{r}(x) = \int_0^x \left( \int_0^1 P_r(s - y) \mathrm{d}\mu(y) \right) \mathrm{d}s = \int_0^1 \left( \int_0^x P_r(s - y) \mathrm{d}s \right) \mathrm{d}\mu(y) = \int_0^1 J_{r,x}(y) \mathrm{d}\mu(y).
\end{align*}
As $r \to 1^-$, $J_{r,x}(y) \to 1$ for $y \in (0,x)$,
$J_{r,x}(y) \to 0$ for $y \in (x,1)$, and
$J_{r,x}(y) \to 1/2$ for  $y\in\{0,x,1\}$.
Because $\mu(\{0\})=\mu(\{1\})=0$, the Lebesgue dominated convergence theorem 
gives
$$
\lim_{r \to 1^-} F_r(x) = \int_{(0,x)} 1 \,\mathrm{d}\mu(y) + \int_{\{0,x,1\}} \frac{1}{2} \,\mathrm{d}\mu(y) + \int_{(x,1)} 0 \,\mathrm{d}\mu(y)= \mu((0,x)) + \frac{1}{2}\mu(\{x\}) = F^{\sharp}(x).
$$

$(iii)$ Since $\mu$ is a finite measure, it has at most countably many point masses, so the set of point masses has Lebesgue measure zero. Hence $F^{\sharp}=F$ almost everywhere.
Since $$|F_r(x)| \leq \int_0^1 |\rho_r(s)|{\rm d}s\leq \|\mu\|_{\bf V},$$
together with $(ii)$, the Lebesgue dominated convergence theorem yields $F_r \to F$ in $L^p(0,1)$.

$(iv)$
Since
$$
\sum_{n=1}^{\infty} \left| \frac{b_n}{n} \right|^2
\le \|\mu\|_{\bf V}^2 \sum_{n=1}^{\infty} \frac{1}{n^2} < \infty,
$$
by the Riesz-Fischer Theorem, the trigonometric series
$
\sum_{n=1}^{\infty} \frac{b_n}{\pi n} \sin(2\pi n x)
$
converges in $L^2(0,1)$ to some function. Since we already know that $F_r \to F$ in $L^2(0,1)$ by $(iii)$, the limit of the series must coincide with $F-b_0x$. Therefore the full series \eqref{eq:reconstruction-formula} converges to $F$ in $L^2(0,1)$.

Then, we establish the almost everywhere convergence and the behaviour at jump points. Define
$$
G(x) := F(x) - b_0 x.
$$
Because $\mu(\{0\})=\mu(\{1\})=0$, the mean value cumulative function $F^{\sharp} - b_0 x$ is odd. Hence $G$ is odd almost everywhere, and it is a function of bounded variation on $[0,1]$. Its Fourier series is exactly
$$
G(x) \sim \sum_{n=1}^{\infty} \frac{b_n}{\pi n} \sin(2\pi n x).
$$
By the Dirichlet--Jordan Theorem (cf. \cite[Theorem 8.1, Page 57]{Zygmund2002}), the Fourier series of a bounded variation function converges at every point to the average of the left and right limits of the function. Thus
$$
\sum_{n=1}^{\infty} \frac{b_n}{\pi n} \sin(2\pi n x)
\longrightarrow \frac{G(x^-) + G(x^+)}{2}
$$
for every $x$. Adding the linear term $b_0 x$ yields
$$
b_0 x + \sum_{n=1}^{\infty} \frac{b_n}{\pi n} \sin(2\pi n x)
\longrightarrow \frac{F(x^-) + F(x^+)}{2} = F^{\sharp}(x).
$$
At a continuity point of $F$, we have $F^{\sharp}(x) = F(x)$, so the series converges to $F(x)$. At a jump point, the series converges to the average of the left and right limits, which is $F^{\sharp}(x)$, not necessarily $F(x)$. Since $F^{\sharp} = F$ almost everywhere, the series converges to $F$ almost everywhere.

\end{proof}

\begin{rem}\label{rem:right-continuous}
To recover the right-continuous cumulative function, one can take the right limit after obtaining $F^{\sharp}$:
$$
F(x) = \lim_{h \to 0^+} F^{\sharp}(x+h), \ 0 \le x < 1.
$$
\end{rem}
\begin{rem} We can verify the key properties of $\mu$.

\smallskip
\noindent
$(i)$ Setting $x=0$ in \eqref{eq:reconstruction-formula} yields
    $$
    F(0) = b_0\cdot 0 + \sum_{n=1}^{\infty}\frac{b_n}{n\pi}\sin(0) = 0,
    $$
    which satisfies the normalization of $\mathcal{M}$.

\smallskip
\noindent
$(ii)$ Setting $x=1$ in \eqref{eq:reconstruction-formula} yields
    $$
    F(1) = b_0\cdot 1 + \sum_{n=1}^{\infty}\frac{b_n}{n\pi}\sin(2\pi n) = b_0,
    $$
which is precisely the total mass of $\mu$ over the whole space.

\smallskip
\noindent
$(iii)$ Term-by-term distributional differentiation of \eqref{eq:reconstruction-formula} gives
    $$
    F'(x)=b_0+2\sum_{n\ge 1}b_n\cos(2\pi n x),
    $$
    which is exactly the cosine expansion of $F'$.

\smallskip
\noindent
$(iv)$ Define $g^{\sharp}(x):=F^{\sharp}(x)-b_0 x$. Then
    $$
    g^{\sharp}(x)=\sum_{n=1}^{\infty}\frac{b_n}{n\pi}\sin(2\pi n x).
    $$
    Using $\sin(2\pi n (1-x))=-\sin(2\pi n x)$, we have
    $$
    g^{\sharp}(1-x)=\sum_{n=1}^{\infty}\frac{b_n}{n\pi}\sin(2\pi n (1-x))
    =-\sum_{n=1}^{\infty}\frac{b_n}{n\pi}\sin(2\pi n x)
    =-g^{\sharp}(x).
    $$
    Hence $g^{\sharp}$ is an odd function with respect to \(1/2\).

\end{rem}

\begin{eg}
Let $\rho = \delta_{1/2}$, the Dirac delta function concentrated at $x = 1/2$. Its F-S coefficients are
$$
b_n = \int_0^1 e^{-2\pi i n x} \, \mathrm{d}H_{1/2}(x)
= e^{-\pi i n} = (-1)^n, \ n \in \mathbb{Z},
$$
and in particular $b_0 = 1$. Substituting $\{b_n\}$ into \eqref{eq:reconstruction-formula}, we obtain
\begin{equation}\label{eq:dirac-series}
F^{\sharp}(x) = x + \sum_{n=1}^{\infty} \frac{(-1)^n}{\pi n} \sin(2\pi n x).
\end{equation}
To evaluate this series, recall the classical trigonometric identity
\begin{equation}\label{eq:sawtooth}
\sum_{n=1}^{\infty} \frac{(-1)^n}{n} \sin(n\theta) = -\frac{\theta}{2}, \quad \theta \in (-\pi, \pi).
\end{equation}
Setting $\theta = 2\pi x$, we proceed as follows.
For $0 < x < 1/2$, we have $2\pi x \in (0,\pi)$. Applying \eqref{eq:sawtooth} directly yields
$$
\sum_{n=1}^{\infty} \frac{(-1)^n}{\pi n} \sin(2\pi n x)
= \frac{1}{\pi} \left( -\frac{2\pi x}{2} \right) = -x.
$$
For $1/2 < x < 1$, let $y = 1 - x \in (0, 1/2)$. Applying \eqref{eq:sawtooth} again yields
$$
\sum_{n=1}^{\infty} \frac{(-1)^n}{\pi n} \sin(2\pi n x)
= -\sum_{n=1}^{\infty} \frac{(-1)^n}{\pi n} \sin(2\pi n y)=-( -y ) = y = 1-x.
$$
Combining both results, we arrive at
\begin{equation}\label{eq:dirac-piecewise}
\sum_{n=1}^{\infty} \frac{(-1)^n}{\pi n} \sin(2\pi n x) =
\begin{cases}
-x, & 0 < x < \frac{1}{2}, \\[4pt]
1-x, & \frac{1}{2} < x < 1.
\end{cases}
\end{equation}
At $x = 1/2$, by Dirichlet-Jordan Theorem, the series converges to $0$. Substituting \eqref{eq:dirac-piecewise} into \eqref{eq:dirac-series} yields
\begin{equation}\label{eq:dirac-cumulative}
F^{\sharp}(x) =
\begin{cases}
0, & 0 < x < \frac{1}{2}, \\[4pt]
\frac{1}{2}, & x = \frac{1}{2}, \\[4pt]
1, & \frac{1}{2} < x < 1.
\end{cases}
\end{equation}
This is precisely the mean value cumulative function of $\Delta_{1/2}$.

According to Remark \ref{rem:right-continuous}, taking the right limit,
$$
F(x) = \lim_{h \to 0^+} F^{\sharp}(x+h),
$$
recovers the right-continuous Heaviside function
$$
F(x) = H_{1/2}(x) =
\begin{cases}
0, & 0 \le x < \frac{1}{2}, \\[2pt]
1, & \frac{1}{2} \le x \le 1,
\end{cases}
$$
whose distributional derivative is $\delta_{1/2}$. Thus the reconstruction is self-consistent.

\end{eg}

Next, we discuss the relationship between Fourier representation measure and the spectral realization measure $\mu_A$ of \eqref{equ-mde-eigenva} from Theorem \ref{thm-exist}.

\begin{thm}\label{thm-recovery-muA-diff}
Let $\mu \in \mathcal{M}^e$ and define
$$
a_{n}:= -\widehat{\mu}(n) = -\int_{0}^{1}e^{-2\pi inx}\mathrm{d}\mu(x), \ n\geq 1.
$$
If the sequence $\{a_n\}$ satisfies \eqref{equ-an-an1} and $c\in \mathbb{R}$ is fixed, then there exists $\mu_{A} \in \mathcal{M}^e$ as the measure potential of \eqref{equ-mde-eigenva} such that
\begin{equation}\label{equ-singmuA}
\sigma(\mu_{A}) = \left\{n^{2}\pi^{2} + c + a_{n} : n\geq 1\right\},
\end{equation}
and $(\mu_{A} - \mu)' \in E$. More precisely, there exists a function $f \in E$ such that $\mu_A - \mu = \mu_f$ and ${\rm d}\mu_f=f{\rm d}x$, and its $L^2$-norm satisfies a {\bf Parseval-type identity} as follows:
\begin{equation}\label{equ-norm-decomp}
\quad\quad   \|f\|_{L^2}^2 = \left(\int_0^1 \mathrm{d}\mu_A - \int_0^1 \mathrm{d}\mu\right)^2 + 2\sum_{n=1}^{\infty} \beta_n^2 < \infty,
\end{equation}
where $\beta_n = \int_0^1 \cos(2n\pi x)\mathrm{d}(\mu_A - \mu)(x)=O\left(\frac{1}{n}\right)$.
\end{thm}

\begin{proof}
By Theorem \ref{thm-exist}, we already know that $(\mu_A - \mu)' \in E$ and $c=\int_0^1 \mathrm{d}\mu_A$.
By \eqref{equ-singmuA} and Lemma \ref{lem-asym-eigenpair}, for sufficiently large $n>N$, we have
\begin{align*}\label{equ-lamdan-muA-mu}
\lambda_n(\mu_A) - \lambda_n(\mu) &= \left(n^2\pi^2 + \int_0^1 \mathrm{d}\mu_A+ a_n\right) - \left(n^2\pi^2 + \int_0^1 [1-\cos(2n\pi x)]\mathrm{d}\mu(x) + O\left(\frac{1}{n}\right)\right) \\
&= \int_0^1 \mathrm{d}\mu_A - \int_0^1 \mathrm{d}\mu+ O\left(\frac{1}{n}\right),\ n>N.
\end{align*}
On the other hand,  applying Lemma \ref{lem-asym-eigenpair} to $\mu_A$, we also have
\begin{equation}\label{equ-sect8-lamdamuA}
\lambda_n(\mu_A) = n^2\pi^2 + \int_0^1 \mathrm{d}\mu_A - \int_0^1 \cos(2n\pi x)\mathrm{d}\mu_A(x) + O\left(\frac{1}{n}\right).
\end{equation}
Comparing \eqref{equ-singmuA} and \eqref{equ-sect8-lamdamuA}, we obtain
$$
\int_0^1 \cos(2n\pi x)\mathrm{d}(\mu_A - \mu)(x) = O\left(\frac{1}{n}\right),\ n>N,
$$
i.e., $\{\beta_n\} \in \ell^2$.
Then
$$
f(x) := \left(\int_0^1 \mathrm{d}\mu_A - \int_0^1 \mathrm{d}\mu\right) + 2\sum_{n=1}^{\infty} \beta_n \cos(2n\pi x)\in E
$$
is well-defined, and
$$
\|f\|_{L^2}^2 = \left(\int_0^1 \mathrm{d}\mu_A - \int_0^1 \mathrm{d}\mu\right)^2 + 2\sum_{n=1}^{\infty} \beta_n^2 < \infty.
$$
Now consider the measure $\widetilde{\mu} = \mu_A - \mu - \mu_f$ with $\mu_f'=f$. For any $n \ge 1$,
$$
\int_0^1 \cos(2n\pi x)\mathrm{d}\widetilde{\mu}(x) = \beta_n - \int_0^1 \cos(2n\pi x)f(x)\mathrm{d}x = \beta_n - \beta_n = 0.
$$
Moreover, $\int_0^1 \mathrm{d}\widetilde{\mu} = (\int_0^1 \mathrm{d}\mu_A - \int_0^1 \mathrm{d}\mu) - \int_0^1 f(x)\mathrm{d}x = 0$. Since $\mu_A$ and $\mu$ are both even measures, $\widetilde{\mu}$ is also even, which implies all its sine F-S coefficients vanish. Therefore, all F-S coefficients of $\widetilde{\mu}$ on the circle are zero.
By Lemma \ref{lem:fourier-atom} and the evenness of $\widetilde{\mu}$, we immediately obtain $\widetilde{\mu}(\{0\}) = \widetilde{\mu}(\{1\}) = 0$.
Furthermore, by Proposition \ref{prop:fourier-stieltjes-properties} $(iv)$, we directly conclude that $\widetilde{\mu} = 0$, i.e., $\mu_A - \mu = \mu_f$.

\end{proof}

Finally, we recover the spectral realization measure {\bf $\mu_A$ modulo an even $L^2$ density}, and show that with the total mass fixed, the realization measure is unique.

\begin{thm}\label{thm-recove-muA}
Let $\{b_n: n \in \mathbb{Z}\}$ be a real even sequence satisfying one of the equivalent conditions in Theorem \ref{thm:finite-signed-measure-criterion}, and let $\{a_n=-b_n: n\geq 1\}$ satisfy \eqref{equ-an-an1}. Fix $c\in \mathbb{R}$. Then, there exists a unique measure potential $\mu_A \in \mathcal{M}^e$ of \eqref{equ-mde-eigenva} with total mass $\int_0^1 {\rm d}\mu_A = c$ and spectrum
\begin{equation}
\sigma(\mu_A) = \left\{n^{2}\pi^{2} + c + a_{n} : n\geq 1\right\}.
\end{equation}
Furthermore, $[\mu_A] = [\mu]$ in the algebraic quotient $\mathcal{M}^e / \mathcal{M}^e_2$, where $\mu\in\mathcal{M}^e$ satisfying $b_n= \widehat{\mu}(n)$ $(n\in\BZ)$, $[\mu]$ denotes its equivalence class, and $\mathcal{M}^e_2 = \{\mu_f: {\rm d}\mu_f=f{\rm d}x,\ f \in E\}$. That is, ${\rm d}(\mu_A - \mu)=f{\rm d}x$ for some $f\in E$.
\end{thm}

\begin{proof}
Due to Theorem \ref{thm:finite-signed-measure-criterion}, there exists a measure $\eta \in \mathcal{M}^e(\mathbb{T})$ whose F-S coefficients are $\{b_n: n\in \mathbb{Z}\}$.  
Let $\mu$ be the measure on the interval $[0,1]$ obtained by pulling back $\eta$ via the quotient map $\mathscr{Q} : [0,1] \to \mathbb{T}$ (as defined in Section~\ref{sec:FS-coeff}).
Since $\eta$ is even, $\mu$ is also even, and its F-S coefficients satisfy $\int_0^1 e^{-2\pi i n x} \mathrm{d}\mu(x) = b_n$ for all $n \in \mathbb{Z}$. 

Then, $A:=\{a_n: n\geq 1\} \in \mathbb{A}_{\text{adm}}.$ 
Theorem \ref{thm-exist} guarantee the existence of $\mu_A\in \mathcal{M}^e$ with total mass $\int_0^1 \mathrm{d}\mu_A = c$ as well as the desired spectrum.  And Theorem \ref{thm-recovery-muA-diff} ensures that there exists $f\in E$ such that $\mu_A - \mu=\mu_f$.

To explicitly recover the equivalence class $[\mu_A]$, we proceed as follows without requiring the explicit form of $f$.
By Lemma \ref{lem:fourier-atom}, we have
$$
(\mathscr{Q}_{\#}\mu)(\{0_{\mathbb{T}}\})=  \mu(\{0\}) + \mu(\{1\})  = \lim_{N\to\infty} \frac{b_0 + 2\sum_{n=1}^N b_n}{2N+1}=:a,
$$
where $\mathscr{Q}_{\#}$ is given in \eqref{equ-def-pushforward-mea}.
Since $\mu$ is even, $d := \mu(\{0\}) = \mu(\{1\}) = a/2$.
Define
$$
\tilde{\mu} := \mu - d(\Delta_0 + \Delta_1), \ \tilde{b}_n := b_n - a, \ n \in \mathbb{Z}.
$$
Then $\tilde{\mu} \in \mathcal{M}_0^e$, and its F-S coefficients are exactly $\tilde{b}_n$. Now, we first apply Theorem \ref{thm:reconstruction} to recover $\tilde{\mu}$ by $\{\tilde{b}_n: n \in \mathbb{Z}\}$. In other words, via the Poisson kernel $\rho_r(x) = \tilde{b}_0 + 2\sum_{n\ge1} \tilde{b}_n r^n \cos(2n\pi x)$, we obtain $\mu_{\rho_r} \xrightarrow{w^*} \tilde{\mu}$ as $r \to 1^-$, where $\mu_{\rho_r}'=\rho_r$. 
Then $\mu$ is reconstructed by $\mu = \tilde{\mu} + d(\Delta_0 + \Delta_1).$
Consequently, the spectral realization modulo the $L^2$ density is uniquely determined as $[\mu_A] = [\mu]$.

To prove the uniqueness, suppose that $\mu_1, \mu_2 \in \mathcal{M}^e$ satisfy $ \int_0^1 \mathrm{d}\mu_1= \int_0^1 \mathrm{d}\mu_2=c$ and $\sigma(\mu_1)=\sigma(\mu_2) $. Let $d_i := \mu_i(\{0\}) = \mu_i(\{1\})$ for $i=1,2$.
Define
$$
\tilde{\mu}_i := \mu_i - d_i(\Delta_0 + \Delta_1), \ i=1,2.
$$
Then $\tilde{\mu}_1, \tilde{\mu}_2 \in \mathcal{M}_0^e$. By Theorem \ref{thm-uni}, we deduce that $\tilde{\mu}_1 = \tilde{\mu}_2$. Hence,
$$
c - 2d_1 = \int_0^1 \mathrm{d}\tilde{\mu}_1 = \int_0^1 \mathrm{d}\tilde{\mu}_2 = c - 2d_2,
$$
which implies $d_1 = d_2$. Therefore, $\mu_1 = \tilde{\mu}_1 + d_1(\Delta_0 + \Delta_1) = \tilde{\mu}_2 + d_2(\Delta_0 + \Delta_1) = \mu_2$.

In fact, the uniqueness above can also be obtained from Theorem~\ref{thm-bij}, but we provide a self-contained proof here for completeness.
\end{proof}

\bigskip

\bigskip

\section{Open Questions}\label{sec:oq}
\medskip

It is known that for $q_0 \in L^2[0,1]$, the unique potential in the isospectral set defined as in \eqref{equ-isospe-set}
with the smallest $L^2$-norm is the even function $q_e$ (see \cite[Corollary~4.1]{PT1987}). Now, if $\mu_0 \in \mathcal{M}_0^e \backslash L^2[0,1]$, Theorem \ref{thm-uni} indicates that the isospectral set
$$
\mathcal{I}_e(\mu_0) := \{\mu \in \mathcal{M}_0^e : \sigma(\mu) = \sigma(\mu_0)\}
$$
contains a unique even measure $\mu_e$.
Thus, restricted to the isospectral set $\mathcal{I}_e(\mu_0)$, any functional (including the total variation norm) trivially attains its minimum at $\mu_0$.

To pose a non-trivial and meaningful open question, we must extend the definition to allow non-even measures. Define the generalized isospectral set
\begin{equation}\label{equ-def-isos-set}
\mathcal{I}(\mu_0) := \{\mu \in \mathcal{M}_0 : \sigma(\mu) = \sigma(\mu_0)\},
\end{equation}
where $\mathcal{M}_0$ is defined as in \eqref{def-mathM0}.

\begin{prop}\label{cor:even-representative}
For $\mu_0 \in \mathcal{M}_0$, there exists a unique measure $\mu_e \in \mathcal{M}_0^e$ such that $\sigma(\mu_e) = \sigma(\mu_0)$.
\end{prop}

\begin{proof}
Let
$$
a_n = \lambda_n(\mu_0) - \int_0^1 \mathrm{d}\mu_0 - n^2\pi^2,\ \varepsilon_n = a_n + \int_0^1 \cos(2n\pi x) \mathrm{d}\mu_0(x), \ n \ge 1.
$$
By Lemma \ref{lem-asym-eigenpair}, as $n \to \infty$, we have $\varepsilon_n = O(1/n)$. Thus $\{\varepsilon_n\} \in \ell^2$.

Let $\mu_s := \frac{1}{2}(\mu_0 + R\mu_0)$ be the symmetrization of $\mu_0$, where $R$ is defined in Definition \ref{def-ref-R}. Since $\mu_s$ is even, its cosine F-S coefficients coincide with those of $\mu_0$. Define
$$
g(x) = 2\sum_{n=1}^{\infty} \varepsilon_n \cos(2n\pi x) \in E, \ \nu := \mu_s - \mu_g,\ {\rm d}\mu_g=g{\rm d}x.
$$
Then $\nu \in \mathcal{M}_0$ and $-\int_0^1 \cos(2n\pi x) \,\mathrm{d}\nu(x) = a_n$ for all $n \ge 1$. Therefore, $A := \{a_n\} \in \mathbb{A}$. The strict monotonicity of $\lambda_n(\mu_0)$ implies $A \in \mathbb{A}_{\text{adm}}$.

Applying Theorem \ref{thm-exist}, there exists a measure $\mu_e \in \mathcal{M}^e$ such that $\sigma(\mu_e) = \sigma(\mu_0)$ and $(\mu_e - \nu )'\in E$. Since $\nu \in \mathcal{M}_0$, we have $\mu_e \in \mathcal{M}_0^e$. The uniqueness follows directly from Theorem \ref{thm-uni}.
\end{proof}

As shown in Proposition \ref{cor:even-representative}, for any $\mu_0 \in \mathcal{M}_0$, the generalized isospectral set $\mathcal{I}(\mu_0)$ always contains a unique even measure $\mu_e$. {\bf One might naturally ask whether this unique even measure minimizes the total variation norm.
The answer is negative in general.} To illustrate this, we construct a counterexample.

Let $\mu_0 = \Delta_{1/3} \in \mathcal{M}_0$. Its symmetrization is $\mu_s = \frac{1}{2}(\mu_0 + R\mu_0) = \frac{1}{2}\Delta_{1/3} + \frac{1}{2}\Delta_{2/3}$. By Proposition \ref{cor:even-representative}, there exists a unique even measure $\mu_e \in \mathcal{M}_0^e$ such that $\sigma(\mu_e) = \sigma(\mu_0)$.
According to the constructive proof of Proposition \ref{cor:even-representative}, we have $\mu_e = \mu_s + \mu_f$ for some $f \in E$ with ${\rm d}\mu_f=f{\rm d}x$ and $\int_0^1 f(x){\rm d}x = 0$.
Since $\mu_s$ is a purely atomic measure and $\mu_f$ is an absolutely continuous measure, they are mutually singular. Therefore, the total variation norm satisfies
$$
\|\mu_e\|_{\mathbf{V}} = \|\mu_s\|_{\mathbf{V}} + \|\mu_f\|_{L^1} = 1 + \|f\|_{L^1}.
$$
It remains to show that $f \neq 0$. We argue by contradiction. If $f = 0$, then $\mu_e = \mu_s$, which implies $\sigma(\mu_s) = \sigma(\mu_0)$. However, direct computation of the characteristic functions shows that this is false. For the potentials $\mu_0$ and $\mu_s$, let $y_0(x,k)$ and $y_s(x,k)$ be the solutions to the initial value problem $y(0)=0, \ y^{\bullet}(0)=1$ with spectral parameter $\lambda = k^2$. We define $\Phi_0(k) := y_0(1,k)$ and $\Phi_s(k) := y_s(1,k)$. One finds that
$$
\Phi_0(k) = \frac{\sin k}{k} + \frac{\sin(k/3)\sin(2k/3)}{k^2}, \quad \Phi_s(k) = \Phi_0(k) + \frac{\sin^3(k/3)}{4k^3}.
$$
Since $\Phi_0(\pi) = \frac{3}{4\pi^2} > 0$ and $\Phi_0(3\pi/2) = -\frac{2}{3\pi} < 0$, by the intermediate value theorem, there exists $\kappa \in (\pi, 3\pi/2)$ such that $\Phi_0(\kappa) = 0$. Thus $\kappa^2 \in \sigma(\mu_0)$. However, since $\sin(\kappa/3) > 0$, we have $\Phi_s(\kappa) = \frac{\sin^3(\kappa/3)}{4\kappa^3} > 0$, which implies $\kappa^2 \notin \sigma(\mu_s)$. Therefore, $\sigma(\mu_s) \neq \sigma(\mu_0)$, leading to $f \neq 0$.
Consequently, $\|\mu_e\|_{\mathbf{V}} = 1 + \|f\|_{L^1} > 1 = \|\mu_0\|_{\mathbf{V}}$. This shows that the unique even representative in an isospectral set need not minimize the total variation norm.

Based on this observation, a natural and more profound question arises.

\noindent
{\bf $(i)$ Although the unique even representative $\mu_e$ does not minimize the total variation norm, does there exist any measure in the isospectral set $\mathcal{I}(\mu_0)$ that minimizes the total variation norm? If such a minimizer exists, what is its structural characterization, and is it unique?}

In fact, take a minimizing sequence with bounded total variation, and extract a weakly$^*$ convergent subsequence. Using Lemma~\ref{lem-mde-eigen-pro}(ii), preserve the eigenvalues one by one, then remove the atoms of the limit at the two endpoints, obtaining an isospectral measure still in $\mathcal{M}_0$. The weak$^*$ lower semicontinuity of the total variation and the fact that removing atoms does not increase the total variation could yield the minimum.

Moreover, $\Delta_{1/3}$ and $\Delta_{2/3}$ are Dirichlet isospectral due to reflection. By Lemma~\ref{lem-asym-eigenpair}, taking the Ces\'aro average of $\lambda_n-n^2\pi^2$ recovers the total mass in $\mathcal{M}_0$ (the remainder averages to zero, and the cosine averages at interior points also tend to zero). The total mass of this isospectral set is always $1$, so both of the reflection measures could attain the lower bound $1$ for the total variation.

\medskip

\medskip

Furthermore, Theorem \ref{thm-two-spec-poten} establishes that two spectral sets, namely the Dirichlet spectrum and the Neumann-Dirichlet spectrum, uniquely determine the measure potential of the equation in \eqref{equ-mde-eigenva}. This motivates us to consider the general separated boundary value problem:
$$
- {\rm d}y^{\bullet} + y\,\mathrm{d}\mu = \lambda y\,\mathrm{d}x, \ y(0) = h y'(0), \ y(1) = H y'(1),\ h,\ H\in \mathbb{R},\ \mu\in\mathcal{M}_0.
$$
Let $\sigma_{h,H}(\mu)$ denote its spectral set. A natural question is whether the measure can be uniquely determined by two spectra generated by two distinct, non-degenerate boundary conditions $(h_1,H_1)$ and $(h_2,H_2)$.
Unfortunately, the answer is negative in general.

To illustrate this, let $\mu_1 = \Delta_{1/3}$ and $\mu_2 =\Delta_{2/3}$. Consider the Robin boundary conditions
$$
y(0) = h y'(0), \ y(1) = -h y'(1), \ h \neq 0.
$$
If $y(x)$ is an eigenfunction of the problem with potential $\mu_1$, then $z(x) = y(1-x)$ is an eigenfunction of the problem with potential $\mu_2$, and it corresponds to the exact same eigenvalue because
$$
z(0) = y(1) = -h y'(1) = h z'(0), \ z(1) = y(0) = h y'(0) = -h z'(1).
$$
Thus, for any $h \neq 0$, we have $\sigma_{h,-h}(\mu_1) = \sigma_{h,-h}(\mu_2)$. By choosing two distinct boundary condition pairs, e.g., $(h_1, H_1) = (1, -1)$ and $(h_2, H_2) = (2, -2)$, both pairs produce identical spectra for $\mu_1$ and $\mu_2$, yet $\mu_1 \neq \mu_2$.

Suppose we fix the boundary condition at one endpoint while varying only the boundary condition at the other endpoint (e.g., \(h_1 = h_2\) but \(H_1 \neq H_2\)). In this context, \cite{SS2005} shows that the two-spectrum data uniquely determine the potential \(q \in W_2^{-1}[0,\pi]\). Furthermore, \cite[Theorem~4.4 and Corollary~4.6]{EGNT2013} considers rather general differential expressions and establishes the corresponding uniqueness results under such mixed boundary conditions.

Since the uniqueness of a single measure potential under mixed boundary conditions has been well established in these classical frameworks, a natural and more profound generalization is to investigate the case involving two independent measures.
Therefore, the following open question arises.

\noindent
{\bf $(ii)$ We consider the generalized separated boundary value problem
$$
- {\rm d}y^{\bullet} + y\,\mathrm{d}\mu = \lambda y\,\mathrm{d}W, \ y(0) = h y'(0), \ y(1) = H y'(1), \ h, H \in \mathbb{R}, \ \mu, W \in \mathcal{M}.
$$
We first restrict our attention to the fundamental framework where the weight measure $W$ is non-degenerate and positive. Assuming $W$ is fixed (or considering the Liouville equivalence class), what restricted conditions are necessary for $\mu$ (or the pair $(\mu, W)$) to be uniquely determined by spectral data? Furthermore, which specific spectral data (such as two spectra, or one spectrum combined with norming constants) are required to ensure this uniqueness? }

\medskip

\medskip

Further still, define the spectral mapping
$$
\mathcal{S}_{\mathcal{M}_0^e}(\mu) := \left(s(\mu), \{\tilde{\lambda}_n(\mu)\}_{n \ge 1}\right), \ \forall\ \mu \in \mathcal{M}_0^e,
$$
where
$$
\tilde{\lambda}_n(\mu) := \lambda_n(\mu) - n^2\pi^2 - s(\mu), \ n \ge 1,\ s(\mu) = \int_0^1 \mathrm{d}\mu.
$$
By Lemma \ref{lem-asym-eigenpair}, the sequence $\{\tilde{\lambda}_n(\mu)\}_{n\ge 1}$ belongs to $\ell^\infty$, where $\ell^{\infty}$ is the space of all bounded real sequences.
By Lemma \ref{lem-mde-eigen-pro} $(ii)$, it is well known that $\mu_k \xrightarrow{w^*} \mu$ implies
$$
\lambda_n(\mu_k) \to \lambda_n(\mu), \ k \to \infty, \ \forall\ n \geq 1.
$$
However, this does not imply
$$
\sup \{|\lambda_n(\mu_k) - \lambda_n(\mu)| : n \geq 1\} \to 0, \ k \to \infty.
$$
Thus, we should put $\mathcal{S}_{\mathcal{M}_0^e}(\mu)$ into a metric space with a suitable topology. To this end, we choose the sequence space
$$
S_{\infty} := \mathbb{R} \times \ell^{\infty}.
$$
A natural question is whether Theorem \ref{thm-unif-bound-unboul2} can be generalized to the measure space $\mathcal{M}_0^e$. More precisely, can we prove that the inverse of the spectral mapping $\mathcal{S}_{\mathcal{M}_0^e}:\mathcal{M}_0^e\to \mathbb{R} \times \ell^{\infty}$ is continuous?
Let $\Omega \subset \mathcal{M}_0^e$ be bounded in $\mathcal{M}_0^e$, that is, $\{\|\mu\|_{\bf V} : \mu \in \Omega\}$ is bounded. Let \(\Delta s = s(\mu_2) - s(\mu_1)\) and \(\Delta \lambda_n = \lambda_n(\mu_2) - \lambda_n(\mu_1)\). Does there exist $L = L(\Omega) > 0$ such that
\begin{equation}\label{equ-inver-lips-linfty}
\|\mu_2 - \mu_1\|_{\bf V} \leq L \|\mathcal{S}_{\mathcal{M}_0^e}(\mu_2) - \mathcal{S}_{\mathcal{M}_0^e}(\mu_1)\|_{S_{\infty}} = L \left( |\Delta s| + \sup_{n\ge 1}\{|\Delta \lambda_n - \Delta s|\} \right)
\end{equation}
for all $\mu_1,\ \mu_2 \in \Omega$?
If $s(\mu_1) = s(\mu_2) = 0$, then $\Delta s = 0$, and the expression in \eqref{equ-inver-lips-linfty} simplifies to
$$
\|\mu_2 - \mu_1\|_{\bf V} \leq L \sup_{n \ge 1} |\lambda_n(\mu_1) - \lambda_n(\mu_2)|.
$$
The following counterexample shows that the answer to this continuity question is negative even in this simplified zero mean setting.

\begin{prop}\label{prop:instability}

There exists a sequence of even measures $\{\mu_N\}_{N\ge 1} \subset \mathcal{M}_0^e$ such that
$$
\sup_{n \geq 1} |\lambda_n(\mu_N) - n^2\pi^2| \longrightarrow 0 \quad \text{as } N \to \infty, \ \int_0^1 {\rm d}\mu_N = 0, \ \|\mu_N\|_{\mathbf{V}} = 1.
$$
Consequently, the inverse spectral mapping is not continuous at the zero potential with respect to the total variation norm, and inequality \eqref{equ-inver-lips-linfty} fails to hold.

\end{prop}

\begin{proof}
Let $D_N(x)$ be the periodized Dirichlet kernel
$$
D_N(x) = 1 + 2\sum_{k=1}^N \cos(2\pi kx), \quad L_N = \|D_N - 1\|_{L^1[0,1]}.
$$
It is well known that $L_N \asymp \log(N+1)$, see \eqref{equ-def-asymp}. Hence $L_N \to \infty$ as $N \to \infty$. Define
$$
q_N(x) = \frac{D_N(x) - 1}{L_N}.
$$
Clearly, $q_N \in E \cap C^\infty[0,1]$,
$
\int_0^1 q_N(x)\mathrm{d}x = 0, \ \|q_N\|_{L^1[0,1]} = 1,
$
and its Fourier coefficients satisfy
\begin{equation}\label{equ-qN-cos}
\int_0^1 q_N(x)\cos(2\pi n x)\mathrm{d}x = \begin{cases}
L_N^{-1}, & 1 \le n \le N, \\
0, & n > N.
\end{cases}
\end{equation}
To prove $\mu_{q_N} \xrightarrow{w^*} 0$, let $f \in C[0,1]$ be arbitrary. Since $q_N$ is even, we can replace $f$ by its even symmetrization $f_e(x) = (f(x) + f(1-x))/2$ without changing the integral $\int_0^1 f q_N \mathrm{d}x$.
Since cosine polynomials are uniformly dense in the space of continuous even functions on $[0,1]$, given $\epsilon > 0$, there exists a cosine polynomial $P(x) = c_0 + \sum_{j=1}^J c_j \cos(2\pi jx)$ such that $\|f_e - P\|_\infty < \epsilon$. Hence,
\begin{equation}\label{equ-int-fqN}
 \left| \int_0^1 f q_N \mathrm{d}x \right| \le \epsilon \|q_N\|_{L^1} + \left| \int_0^1 P q_N \mathrm{d}x \right|=\epsilon  + \left| \int_0^1 P q_N \mathrm{d}x \right|.
\end{equation}
For $N \ge J$, we have $\int_0^1 P q_N \mathrm{d}x = L_N^{-1} \sum_{j=1}^J c_j$. Since $L_N \to \infty$, this second term tends to zero as $N \to \infty$. Therefore, letting $N \to \infty$ in \eqref{equ-int-fqN} yields an upper bound $\epsilon$. Since $\epsilon > 0$ is arbitrary, we conclude that $\int_0^1 f q_N \mathrm{d}x \to 0$, i.e., $\mu_{q_N} \xrightarrow{w^*} 0$ as $N \to \infty$.

Next, we analyze the spectral data. For any fixed $n$, as $N \to \infty$, we have $\lambda_n(q_N) \to \lambda_n(0) = n^2\pi^2$ by Lemma \ref{lem-mde-eigen-pro} $(ii)$.
By the asymptotic formula in Lemma \ref{lem-asym-eigenpair}, there exists a constant $C > 0$ independent of $N$ such that for sufficiently large $K$ and $n \ge K$,
$$
\left|\lambda_n(q_N) - n^2\pi^2 + \int_0^1 q_N(x)\cos(2n\pi x)\mathrm{d}x\right| \leq \frac{C}{n}.
$$
Thus, we obtain
$$
\sup_{n\geq K}|\lambda_n(q_N) - n^2\pi^2| \leq L_N^{-1} + \frac{C}{K}.
$$
Letting $N \to \infty$ and noting $L_N^{-1} \to 0$, we conclude that
\begin{equation}\label{equ-tail-limsup}
\limsup_{N\to\infty} \sup_{n\geq K}|\lambda_n(q_N) - n^2\pi^2| \leq \frac{C}{K}.
\end{equation}
On the other hand, for any fixed $K$, the pointwise convergence implies
$$
\lim_{N\to\infty} \sup_{1\leq n < K}|\lambda_n(q_N) - n^2\pi^2| = 0.
$$
Combining these facts, we now prove the full spectrum uniform convergence. Given any $\epsilon > 0$, we first choose $K$ sufficiently large such that $C/K < \epsilon/2$ in \eqref{equ-tail-limsup}. By the definition of the limit superior, there exists $N_1$ such that for all $N > N_1$,
$$
\sup_{n\geq K}|\lambda_n(q_N) - n^2\pi^2| < \frac{C}{K} + \frac{\epsilon}{4} < \frac{3\epsilon}{4}.
$$
With this $K$ fixed, there exists $N_2$ such that for all $N > N_2$,
$$
\sup_{1\leq n < K}|\lambda_n(q_N) - n^2\pi^2| < \frac{\epsilon}{4}.
$$
Let $N_0 = \max\{N_1, N_2\}$. Then for all $N > N_0$, we have
$$
\sup_{n\geq 1}|\lambda_n(q_N) - n^2\pi^2| \leq \sup_{1\leq n < K}|\lambda_n(q_N) - n^2\pi^2| + \sup_{n\geq K}|\lambda_n(q_N) - n^2\pi^2| < \frac{\epsilon}{4} + \frac{3\epsilon}{4} = \epsilon.
$$
Therefore,
$$
\lim_{N\to\infty} \sup_{n\geq 1}|\lambda_n(q_N) - n^2\pi^2| = 0.
$$
This means that the spectra $\sigma(q_N)$ converge to $\sigma(0)$ in the $\ell^{\infty}$-norm.

However, since
$$
\|q_N - 0\|_{L^1} = 1, \ \forall\ N,
$$
$q_N$ does not converge to $0$ in the $L^1$-norm, i.e., $\mu_{q_N}$ does not converge to $0$ in the ${\bf V}$-norm. This proves that the inverse mapping is discontinuous at the zero potential with respect to the total variation norm.

\end{proof}

Proposition \ref{prop:instability} shows that the stability result Theorem \ref{thm-unif-bound-unboul2} cannot be extended to the $\mathbb{R} \times\ell^\infty$-norm.
This naturally leads to the following question.

\noindent
{\bf $(iii)$ What topology on the spectral space $\sigma(\mu)$ is suitable for Theorem \ref{thm-unif-bound-unboul2} to hold on the measure space $\mathcal{M}_0^e$?}

\medskip

\medskip

Finally, many classical results have provided reconstruction formulas for the potential \cite{GL1951, Zhikov1967}. Notably,
\cite[Theorem~6.3]{PT1987} gives an explicit reconstruction formula in $L^2$ from its Dirichlet spectral data. However, its proof relies crucially on properties that are specific to $L^2$, including the existence of an orthonormal basis and the Fredholm determinant theory. In the measure space, none of these structures are available. Theorem \ref{thm-recove-muA} establishes a constructive recovery procedure via F-S coefficients, which determines the spectral realization measure modulo an even $L^2$ density and ensures the uniqueness of the normalized realization itself. However, constructing an explicit closed-form reconstruction formula (analogous to the classical Fredholm determinant approach) directly for the normalized measure potential remains an open problem.

\noindent
{\bf $(iv)$ How can one derive an explicit closed-form reconstruction formula for the measure potential in $\mathcal{M}_0^e$ of \eqref{equ-mde-eigenva}?}

In our previous works \cite{ZQC2025, ZQC2026}, we explicitly and uniquely reconstructed the potential for regular and singular S-L problems using the first eigenvalues of a family of perturbation problems, where the unknown integrable potential interacts with $\delta$-function potentials.

\bigskip

\section*{Acknowledgement}
\smallskip

This research was partially supported by the National Natural Science Foundation of China [Grant numbers 12271299 and 12071254]  and Shandong Provincial Fund [ZR2024MA005]. The authors would like to thank Mr. Guishan Gao for his kind assistance.

\bigskip

\section{Appendix: Sobolev kernel function and its properties}
\medskip

In this appendix, we introduce the Sobolev kernel and summarize its properties, which come from \cite[Sections~2.28-2.29]{AF2003}.
If $H(\cdot,t)$ satisfies the following conditions:
\begin{enumerate}
\item[(i)] Infinitely differentiable with compact support: $H(\cdot,t) \in C_0^{\infty}(\mathbb{R})$, $\operatorname{supp} H(\cdot,t) \subset [-t, t]$, $t > 0$;
\item[(ii)] Non-negative: $H(x,t) \geq 0$, $\forall\ (x, t) \in \mathbb{R} \times (0, \infty)$;
\item[(iii)] Normalized: $\int_{\mathbb{R}} H(x,t)\,\mathrm{d}x = 1$, $\forall\ t > 0$;
\item[(iv)] Symmetric: $H(x,t) = H(|x|,t)$, $\forall\ (x, t) \in \mathbb{R} \times (0, \infty)$,
\end{enumerate}
then $H(x,t)$ is called a Sobolev kernel or mollifier. For example, the standard Sobolev kernel on $[-1,1]$ is defined by
\begin{equation}\label{equ-stand-sobo-kern}
H(x,t) = \frac{C}{t}
\begin{cases}
\exp\left(\frac{x^2}{x^2-t^2}\right), & |x|<t,\\
0, & |x|\ge t,
\end{cases} \quad C^{-1} = 2\int_0^1 \exp\left(\frac{x^2}{x^2 - 1}\right)\,\mathrm{d}x.
\end{equation}

The convolution of $H(x,t)$ and $f\in L^1(\mathbb{R})$ is defined as
$$
(H * f)(x,t) = \int_{\mathbb{R}} H(x - s,t) f(s)\,\mathrm{d}s.
$$
In the following discussion, we assume that $t \in (0,1)$. Then for a Sobolev kernel $H(x,t)$,
$$
H(x,t) \equiv 0, \ |x| \geq 1
$$
and for a function $f$ on $(-1,1)$,
$$
(H * f)(x,t) = \int_{\mathbb{R}} H(x - s,t) f(s)\,\mathrm{d}s = \int_{-1}^1 H(x - s,t) f(s)\,\mathrm{d}s.
$$
Clearly, the convolution $H * f$ satisfies
\begin{equation}
(H * f)(x,t) = \int_{-1}^1 H(s,t) f(x - s)\,\mathrm{d}s = \int_{-1}^1 H(s,t) f(x + s)\,\mathrm{d}s,
\end{equation}
\begin{equation}
\int_{-1}^1 (H * f)(x,t) g(x)\,\mathrm{d}x = \int_{-1}^1 (H * g)(x,t) f(x)\,\mathrm{d}x,\ \forall\ g\in L^1[-1,1].
\end{equation}

For a measure $\mu\in\mathcal{M}([0,1])$ defined as in \eqref{equ-meaas-spce}, we define its
\emph{zero extension} $\mu_{\mathrm{ext}}$ to $\mathbb R$ by
$$
\mu_{\mathrm{ext}}(A):=\mu(A\cap[0,1])\ \text{for every Borel set}
\ A\subset\mathbb R.
$$
Then $\mu_{\mathrm{ext}}$ is a finite Borel measure on $\mathbb R$
with $\operatorname{supp}\mu_{\mathrm{ext}}\subset[0,1]$, and
$
\|\mu_{\mathrm{ext}}\|_{\bf V}=\|\mu\|_{\bf V}.
$
Moreover, if $\mu_k\xrightarrow{w^*}\mu_0$ in
$\mathcal{M}([0,1])$, then $(\mu_k)_{\mathrm{ext}}\xrightarrow{w^*}
(\mu_0)_{\mathrm{ext}}$ in $\mathcal M(\mathbb R)$.
With this extension, the convolution of the Sobolev kernel $H$
with $\mu$ is defined by
$$
(H*\mu)(x,t):=(H*\mu_{\mathrm{ext}})(x,t)
=\int_{\mathbb R}H(x-y,t)\,{\rm d}\mu_{\mathrm{ext}}(y),
\ x\in\mathbb R.
$$
Equivalently, since $\operatorname{supp}\mu_{\mathrm{ext}}\subset[0,1]$,
$$
(H*\mu)(x,t)=\int_0^1 H(x-y,t)\,{\rm d}\mu(y).
$$
If $\mu$ has Radon-Nikodym derivative $f\in L^1$, then $(H * \mu)(x,t) = (H * f)(x,t)$. Thus, measure convolution is the natural generalization of convolution for absolutely continuous measures.

\subsection*{Properties:}

\smallskip
\noindent
$(i)$ (cf. \cite[Sections~2.29]{AF2003})
For any $f \in L^1(\mathbb{R})$, the function $(H * f)(\cdot,t)$ belongs to $C^\infty(\mathbb{R})$. Moreover, for any $f \in L^p(\mathbb{R})$, $1 \le p < \infty$, we have
\[
\lim_{t \to 0^+} \|H * f - f\|_{L^p(\mathbb{R})} = 0.
\]

\smallskip
\noindent
$(ii)$ (cf. \cite[Exercise~8.40]{Fol1999}) Let $\mu$ be a Radon measure on $\mathbb{R}$ with compact support. Then $(H * \mu)(\cdot,t) \in C^\infty(\mathbb{R})$, and as $t \to 0^+$, the measure $\mu_{H * \mu}$ converges weakly$^*$ to $\mu$, where ${\rm d}\mu_{H * \mu}=H * \mu{\rm d}x$. That is, for every $f \in C(\mathbb{R})$,
$$
\lim_{t \to 0^+} \int_{\mathbb{R}} f(x) (H * \mu)(x,t) {\rm d}x = \int_{\mathbb{R}} f(x) {\rm d}\mu(x).
$$
Indeed, by Fubini's theorem,
$$
\int_{\mathbb{R}} f(x) (H * \mu)(x,t) \,\mathrm{d}x
= \int_{\mathbb{R}} (H * f)(y,t) \,\mathrm{d}\mu(y).
$$
Hence
$$
\int_{\mathbb{R}} f(x) (H * \mu)(x,t) \,\mathrm{d}x
- \int_{\mathbb{R}} f(y) \,\mathrm{d}\mu(y)
= \int_{\mathbb{R}} \bigl[(H * f)(y,t)-f(y)\bigr] \,\mathrm{d}\mu(y).
$$
For any compact neighborhood $K'$ of $\operatorname{supp}\mu$, the function $f$ is uniformly continuous on $K'$, so that
$$
\|H * f - f\|_{C(K')} \to 0,\ t \to 0^+.
$$
Moreover, for sufficiently small $t$, the support of $(H * \mu)(\cdot,t)$ is contained in $K'$. Therefore,
$$
\left| \int_{\mathbb{R}} f(x) (H * \mu)(x,t){\rm d}x
- \int_{\mathbb{R}} f \,\mathrm{d}\mu \right|
\le \|H * f - f\|_{C(K')} \|\mu\|_{\bf V} \to 0.
$$

\smallskip
\noindent
$(iii)$
For any $\mu \in \mathcal{M}([-1,1])$ with $\mu \geq 0$, we have $H * \mu \geq 0$. If $\mu \in \mathcal{M}^e([-1,1])$, then $H * \mu$ is an even function on $[-1,1]$, where $\mathcal{M}^e([-1,1])=\{\mu\in\mathcal{M}([-1,1]): \mu \text{ is even on } [-1,1] \text{ with respect to } 0\}$.

\smallskip
\noindent
$(iv)$ If $f \in L^2[-1,1]$, then $H * f \to f$ in $L^2[-1,1]$ as $t \to 0^+$. The proof is as follows. Define $f(x) = 0$ for $x \notin [-1,1]$. Since
$$
(H * f)(x,t) = \int_{-t}^t H(s,t) f(x - s)\,\mathrm{d}s, \ \int_{-t}^t H(s,t)\,\mathrm{d}s = 1,
$$
it follows from Cauchy-Schwarz inequality that
\begin{equation}\label{equ-101}
\begin{split}
|(H * f)(x,t) - f(x)|^2
&= \left|\int_{-t}^t (f(x - s) - f(x)) H(s,t)\,\mathrm{d}s\right|^2 \\
&\leq \int_{-t}^t |f(x - s) - f(x)|^2 H(s,t)\,\mathrm{d}s
   \int_{-t}^t H(s,t)\,\mathrm{d}s \\
&= \int_{-t}^t |f(x - s) - f(x)|^2 H(s,t)\,\mathrm{d}s.
\end{split}
\end{equation}
Integrating inequality \eqref{equ-101} on $[-1,1]$, we obtain
\begin{equation}
\begin{split}
&\int_{-1}^1 |(H * f)(x,t) - f(x)|^2\,\mathrm{d}x
\leq \int_{-1}^1 \int_{-t}^t |f(x - s) - f(x)|^2 H(s,t)\,\mathrm{d}s\,\mathrm{d}x\\
&= \int_{-t}^t H(s,t)\,\mathrm{d}s \int_{-1}^1 |f(x - s) - f(x)|^2\,\mathrm{d}x = \int_{-t}^t H(s,t) F(s)\,\mathrm{d}s,
\end{split}
\end{equation}
where
$$
F(s) = \int_{-1}^1 |f(x - s) - f(x)|^2\,\mathrm{d}x, \ s \in (-t, t).
$$
It follows from the continuity of translations in $L^2$ that $F(s) \to 0$ as $|s| \to 0$, and hence $H * f \to f$ in $L^2[-1,1]$ as $t \to 0^+$.

\smallskip
\noindent
$(v)$
Let $H(x,t) = t^{-1}h(x/t)$ be the standard rescaled Sobolev kernel, e.g., \eqref{equ-stand-sobo-kern}, where $h$ is a fixed smooth function, and let $\mu$ be a finite Borel measure on $\mathbb{R}$ with compact support. Then the map
$$
(x,t)\longmapsto (H*\mu)(x,t):=\int_{\mathbb{R}}H(x-y,t)\,\mathrm{d}\mu(y)
$$
is jointly continuous on $[0,1]\times(0,\infty)$. To prove this, fix $(x_0,t_0)\in [0,1]\times(0,\infty)$ and choose a compact neighborhood
$K=[0,1]\times[t_0/2,2t_0]$ of $(x_0,t_0)$. On $K\times\mathbb{R}$, the Sobolev kernel $H(x-y,t)$ is jointly continuous in $(x,t,y)$. Moreover, since $H(x-y,t)=0$ for $|x-y|\ge 2t_0$, there exists a constant $C=C(t_0)>0$ such that
\begin{equation}\label{equ-hxyt-C}
|H(x-y,t)|\le C,\ \forall\ (x,t)\in K,\ \forall\ y\in\mathbb{R}.
\end{equation}
Let $(x_k,t_k)$ be a sequence in $K$ converging to $(x_0,t_0)$. For each fixed $y$, the joint continuity of $H$ yields
$$
H(x_k-y,t_k)\to H(x_0-y,t_0),\ k\to\infty.
$$
By \eqref{equ-hxyt-C}, the Lebesgue dominated convergence theorem gives
$$
(H*\mu)(x_k,t_k)
=\int_{\mathbb{R}}H(x_k-y,t_k)\,\mathrm{d}\mu(y)
\longrightarrow
\int_{\mathbb{R}}H(x_0-y,t_0)\,\mathrm{d}\mu(y)
=(H*\mu)(x_0,t_0).
$$
Hence $(x,t)\mapsto(H*\mu)(x,t)$ is jointly continuous on $[0,1]\times(0,\infty)$.

\begin{rem}

For a function $f$ defined on $[0,1]$, we map it to $[-1,1]$ via the affine transformation $u = 2x - 1$ and define its extension by $\tilde{f}(u) := f\left(\frac{u+1}{2}\right)$ for $u \in [-1,1]$.
If $f$ is symmetric about $x = 1/2$, then $\tilde{f}$ is naturally an even function on $[-1,1]$. However, for a general function $f$ that is not symmetric, $\tilde{f}$ is not necessarily even.
In all cases, we extend the function to the real line by zero outside $[-1,1]$. This choice not only preserves the compact support required for the convolution approximation but also naturally maintains the evenness when the original function is symmetric.

Correspondingly, for $t \in (0, 1/2]$, the kernel is rescaled as
$$
\tilde{H}(u,t) := \frac{1}{2}H\left(\frac{u}{2},t\right).
$$
Since $\operatorname{supp} H(\cdot,t) \subset [-t, t] \subset [-1/2, 1/2]$, the total mass on $[-1,1]$ is preserved, i.e.,
$$
\int_{-1}^1 \tilde{H}(u,t)\,\mathrm{d}u = \int_{-1/2}^{1/2} H(v,t)\,\mathrm{d}v = 1.
$$
With this scaling, convolution on $[-1,1]$ corresponds to convolution on $[0,1]$, and the Jacobian of the change of variables $u=2x-1$ is automatically taken into account. Under this simultaneous translation and rescaling of both the kernel and the function, the properties listed above remain valid.

\end{rem}

\end{document}